\pdfoutput=1
\documentclass[11pt,reqno,a4paper]{amsart}

\usepackage[T1]{fontenc}
\usepackage[utf8]{inputenc}
\usepackage{lmodern}
\usepackage[top=29mm,bottom=29mm,left=34mm,right=34mm]{geometry}
\usepackage{microtype}

\usepackage{amsmath,amssymb,amsthm,mathtools,mathrsfs,bm}
\usepackage{booktabs,tabularx,array}
\usepackage{setspace}
\usepackage[shortlabels]{enumitem}
\usepackage{needspace}
\usepackage[many]{tcolorbox}
\usepackage[all,arc]{xy}
\usepackage[dvipsnames]{xcolor}

\usepackage[
  colorlinks = true,
  linkcolor  = NavyBlue,
  citecolor  = ForestGreen,
  urlcolor   = NavyBlue,
  unicode,
]{hyperref}
\usepackage{bookmark}

\makeatletter
\renewcommand{\section}{\@startsection{section}{1}%
  \z@{1.8\baselineskip \@plus .5\baselineskip \@minus .2\baselineskip}%
  {0.7\baselineskip \@plus .1\baselineskip}%
  {\Needspace{6\baselineskip}\normalfont\large\bfseries\centering}}
\makeatother

\AtBeginDocument{%
  \setlength{\abovedisplayskip}{12pt plus 3pt minus 2pt}%
  \setlength{\belowdisplayskip}{12pt plus 3pt minus 2pt}%
  \setlength{\abovedisplayshortskip}{8pt plus 2pt}%
  \setlength{\belowdisplayshortskip}{10pt plus 2pt}%
}

\makeatletter
\def\l@subsection{\@tocline{2}{0pt}{2.2pc}{5pc}{}}
\makeatother
\newtheoremstyle{hoshiplain}
  {13pt plus 3pt minus 2pt}
  {13pt plus 3pt minus 2pt}
  {\itshape}
  {\parindent}
  {\bfseries}
  {.}
  {0.65em}
  {\thmname{#1}\thmnumber{ #2}\thmnote{ \normalfont(#3)}}

\newtheoremstyle{hoshidef}
  {13pt plus 3pt minus 2pt}
  {13pt plus 3pt minus 2pt}
  {\normalfont}
  {\parindent}
  {\bfseries}
  {.}
  {0.65em}
  {\thmname{#1}\thmnumber{ #2}\thmnote{ \normalfont(#3)}}

\newtheoremstyle{hoshiremark}
  {12pt plus 3pt minus 2pt}
  {12pt plus 3pt minus 2pt}
  {\normalfont}
  {\parindent}
  {\bfseries}
  {.}
  {0.65em}
  {\thmname{#1}\thmnumber{ #2}\thmnote{ \normalfont(#3)}}

\theoremstyle{hoshiplain}
\newtheorem{theorem}{Theorem}[section]
\newtheorem{proposition}[theorem]{Proposition}
\newtheorem{lemma}[theorem]{Lemma}
\newtheorem{corollary}[theorem]{Corollary}

\newtheorem{introthm}{Theorem}

\theoremstyle{hoshidef}
\newtheorem{definition}[theorem]{Definition}

\theoremstyle{hoshiremark}
\newtheorem{remark}[theorem]{Remark}

\tcolorboxenvironment{theorem}{blanker, breakable=true, lines before break=4, before skip=13pt, after skip=13pt}
\tcolorboxenvironment{proposition}{blanker, breakable=true, lines before break=4, before skip=13pt, after skip=13pt}
\tcolorboxenvironment{lemma}{blanker, breakable=true, lines before break=4, before skip=13pt, after skip=13pt}
\tcolorboxenvironment{corollary}{blanker, breakable=true, lines before break=4, before skip=13pt, after skip=13pt}
\tcolorboxenvironment{definition}{blanker, breakable=true, lines before break=4, before skip=13pt, after skip=13pt}
\tcolorboxenvironment{introthm}{blanker, breakable=true, lines before break=4, before skip=13pt, after skip=13pt}

\numberwithin{equation}{section}

\setlist[enumerate]{
  itemsep=6pt plus 2pt minus 1pt,
  topsep=6pt plus 2pt minus 1pt,
  parsep=3pt plus 1pt,
  partopsep=0pt,
  leftmargin=2.4em,
  labelsep=0.55em
}
\setlist[itemize]{
  itemsep=5pt plus 2pt minus 1pt,
  topsep=6pt plus 2pt minus 1pt,
  parsep=2pt plus 1pt,
  partopsep=0pt,
  leftmargin=2.2em,
  labelsep=0.5em
}

\title[Mono-Reconstruction of Number Fields via $L$-series]{Mono-Reconstruction of Number Fields via $L$-series}

\author{Zeren Zheng}
\date{December 1, 2026}


\begin{document}

\begin{abstract}
Let $\mathbb{K}$ be a number field and let $S_{\mathbb{K}}$ be any set of finite primes of $\mathbb{K}$ of Dirichlet density $1$, without assuming conjugate-stability or the presence of dyadic or rationally ramified primes. From a single abstract abelian $L$-pair $(A, \mathcal{L}_S)$ of $(S, L_S)$-type (or $(A, \mathcal{L})$ of $(S, L)$-type), we establish a canonical, Kummer-free mono-anabelian reconstruction of its canonical $S$-abelian $L$-envelope $(A, \mathcal{L}_S, \mathbb{K}^\dagger, S_{\mathbb{K}^\dagger}, \alpha^\dagger)$ (respectively, $(A, \mathcal{L}, \mathbb{K}^\dagger, S_{\mathbb{K}^\dagger}, \alpha^\dagger)$, together with $\mathcal{O}_{\mathbb{K}^\dagger}$ and $\mathcal{O}_{\mathbb{K}^\dagger, S_{\mathbb{K}^\dagger}}$). The construction extracts the $S$-id\`ele reciprocity package and totally positive $S$-units via Euler measures and Kummer--Chebotarev--Sah descent, and recovers the field inside a \L{}o\'s-type additive container. By functoriality, this yields a canonical bijection between field isomorphisms $(\mathbb{K}, S_{\mathbb{K}}) \xrightarrow{\sim} (\mathbb{L}, S_{\mathbb{L}})$ and $L$-isomorphisms $G_{\mathbb{K}, S_{\mathbb{K}}}^{\mathrm{ab}} \xrightarrow{\sim} G_{\mathbb{L}, S_{\mathbb{L}}}^{\mathrm{ab}}$, an $L$-series-free reciprocity rigidity theorem, and a four-way equivalence theorem. Finally, lifting the construction across the abelian layers of the metabelian quotient $G_{\mathbb{K}, S_{\mathbb{K}}}^{\mathrm{metab}}$ via a compatible envelope tower, we reconstruct $\mathbb{K}_{S_{\mathbb{K}}}^{\mathrm{ab}}$ together with its continuous Galois action and prove strict uniqueness under layerwise envelope compatibility.
\end{abstract}

\maketitle

\tableofcontents

\Needspace{10\baselineskip}
\section{Introduction}\label{sec:intro}
\Needspace{5\baselineskip}
\subsection{Historical Context and the Mono-Anabelian Problem}

Following Kronecker's programme \cite{Kro80} of characterizing an algebraic number field and its extensions solely from prime-ideal data, a central theme in algebraic number theory and anabelian geometry is to determine how much Galois-theoretic or analytic information suffices to reconstruct a number field $\mathbb{K}$---not merely up to abstract isomorphism (\emph{bi-anabelian} rigidity), but explicitly and functorially out of a single abstract input object (\emph{mono-anabelian} reconstruction). At the purely analytic and local extremes, Ga\ss{}mann \cite{Gas26} and Perlis \cite{Per77} showed that the Dedekind zeta function $\zeta_{\mathbb{K}}(s)$ (arithmetic equivalence; see also Klingen \cite{Kli98}) fails to determine $\mathbb{K}$ up to isomorphism, and Komatsu \cite{Kom76,Kom84} demonstrated that even the full ad\`ele ring $\mathbb{A}_{\mathbb{K}}$ does not suffice. By contrast, at the non-abelian Galois-theoretic extreme, the Neukirch--Uchida theorem \cite{Neu69,Uch76,Uch77} (see also \cite[Ch.~XII, \S2]{NSW08}) proved that the full absolute Galois group $G_{\mathbb{K}} \coloneqq \mathrm{Gal}(\overline{\mathbb{Q}}/\mathbb{K})$ determines $\mathbb{K}$ functorially, identifying $\mathrm{Isom}(\mathbb{K}, \mathbb{L})$ with $\mathrm{OutIsom}(G_{\mathbb{K}}, G_{\mathbb{L}})$. Yet the internal structure of $G_{\mathbb{K}}$ remains largely elusive even for $\mathbb{K} = \mathbb{Q}$. Passing to its maximal abelian quotient $G_{\mathbb{K}}^{\mathrm{ab}}$ restores an internal description via class field theory, but again sacrifices rigidity: Kubota \cite{Kub57} classified $G_{\mathbb{K}}^{\mathrm{ab}}$, and Onabe \cite{Ona76} together with Angelakis and Stevenhagen \cite{AS13} exhibited abundant families of non-isomorphic imaginary quadratic fields with isomorphic abelianized absolute Galois groups.

Bridging the abelian and analytic realms---originally motivated by Bost--Connes quantum statistical mechanical systems \cite{BC95} and topological dynamical systems attached to $G_{\mathbb{K}}^{\mathrm{ab}}$ \cite{CM14,CLMS19}---Cornelissen, de~Smit, Li, Marcolli, and Smit \cite{CDLMS19} proved via purely algebraic number theory that two number fields $\mathbb{K}$ and $\mathbb{L}$ are isomorphic if and only if there exists a topological group isomorphism $\psi : G_{\mathbb{K}}^{\mathrm{ab}} \xrightarrow{\sim} G_{\mathbb{L}}^{\mathrm{ab}}$ whose Pontryagin dual $\breve{\psi}(\chi) \coloneqq \chi \circ \psi^{-1}$ preserves all Dirichlet $L$-series, $L_{\mathbb{K}}(\chi) = L_{\mathbb{L}}(\breve{\psi}(\chi))$ (in sharp contrast to fixed-Galois-group Artin $L$-series bijections \cite{Fun80}). Subsequently, Smit \cite{Smi21a} upgraded this existence theorem to a functorial bijection $\mathrm{Isom}(\mathbb{K}, \mathbb{L}) \xrightarrow{\sim} \mathrm{Isom}_{L\text{-series}}(\breve{G}_{\mathbb{K}}[\ell], \breve{G}_{\mathbb{L}}[\ell])$ for any prime $\ell$ via Grunwald--Wang character separation \cite[Ch.~X]{AT08} and Chebotarev density, ruling out density-zero sets of exceptional primes on $\breve{G}_{\mathbb{K}}[\ell]$ and later extending the correspondence to field homomorphisms for sufficiently large primes $\ell$ \cite{Smi21b}. In the companion dynamical study \cite{CLMS19}, Cornelissen, Li, Marcolli, and Smit explicitly posed the absolute analogue of this programme in the spirit of Mochizuki's absolute anabelian geometry \cite{Moc04}: how to reconstruct a number field \emph{intrinsically} from its associated abelian $L$-series or dynamical datum, rather than comparing two given fields bi-anabelianly.

On the mono-anabelian side, Hoshi \cite{Hos14,Hos19,Hos22} established functorial group-theoretic algorithms reconstructing a number field from its absolute (or pro-solvable) Galois group via local-global cyclotomic synchronization and Kummer containers $\mathcal{H}^\times(G) \subseteq H^1(G, \Lambda(G))$. Under restricted ramification outside a prime set $S_{\mathbb{K}} \subseteq \mathcal{P}_{\mathbb{K}}$, Shimizu \cite{Shi22,Shi23} proved non-abelian bi-anabelian rigidity for $G_{\mathbb{K}, S_{\mathbb{K}}} \coloneqq \mathrm{Gal}(\mathbb{K}_{S_{\mathbb{K}}}/\mathbb{K})$ under positive-density hypotheses, and Mao and Wang \cite{MW25} extended Hoshi's Kummer-container reconstruction to $G_{\mathbb{K}, S_{\mathbb{K}}}$ when $S_{\mathbb{K}}$ has natural density $1$, contains all dyadic and rationally ramified primes, and is conjugate-stable. Combining abelianization with restricted ramification, however, introduces two structural obstructions: continuous abelian Kummer cohomology $H^1(G_{\mathbb{K}, S_{\mathbb{K}}}^{\mathrm{ab}}, \mathbb{Z}_\ell(1))$ collapses to finite cyclic torsion (Remark~\ref{rem:abelian-kummer-collapse}), precluding Hoshi--Mao--Wang Kummer containers, while omitting an arbitrary density-zero complement $\mathcal{P}_{\mathbb{K}} \setminus S_{\mathbb{K}}$ removes unrestricted Grunwald--Wang freedom outside $S_{\mathbb{K}}$ and entangles global $S$-units with the profinite closure of totally positive units inside the $S$-id\`ele reciprocity kernel.

The objective of this paper is to resolve the mono-anabelian reconstruction problem of \cite{CLMS19} directly in the restricted-ramification setting. We establish a canonical, Kummer-free \emph{mono-anabelian} reconstruction of the $S$-abelian $L$-envelope $(A, \mathcal{L}_S, \mathbb{K}, S_{\mathbb{K}}, \alpha)$ (together with $\mathcal{O}_{\mathbb{K}}$ and $\mathcal{O}_{\mathbb{K}, S_{\mathbb{K}}}$) from $(A, \mathcal{L}_S)$ or $(A, \mathcal{L})$ under the sole hypothesis that $S_{\mathbb{K}}$ has Dirichlet density $\delta(S_{\mathbb{K}}) = 1$---with no conjugate-stability, no dyadic or rationally ramified primes, no Kummer cohomology---and we further lift this reconstruction one commutator step to the metabelian quotient $G_{\mathbb{K}, S_{\mathbb{K}}}^{\mathrm{metab}}$ to recover $\mathbb{K}_{S_{\mathbb{K}}}^{\mathrm{ab}}$ equivariantly and uniquely.

At the technical core, replacing Kummer containers with Euler-measure stripping on $K_0(A)$ and global $\ell$-cyclotomic Frobenius synchronization allows us to recover the $S$-id\`ele reciprocity package and finite residue fields purely intrinsically, while a two-stage Kummer--Chebotarev--Sah descent strips all profinite unit twists inside $\mathcal{K}_S^\dagger$. Assembling the reconstructed number field inside a canonical relative zero-density reduced product $\mathcal{R}^\dagger$ yields a strictly functorial $5$-tuple envelope, which in turn collapses the abelian $A$-torsor ambiguity upon passing to the metabelian layer.

\clearpage
\Needspace{5\baselineskip}
\subsection{Overview of Main Results}

Throughout this paper, $\mathbb{K}$ and $\mathbb{L}$ denote algebraic number fields, and $S_{\mathbb{K}} \subseteq \mathcal{P}_{\mathbb{K}}$ and $S_{\mathbb{L}} \subseteq \mathcal{P}_{\mathbb{L}}$ denote sets of non-archimedean prime ideals of Dirichlet density $\delta(S_{\mathbb{K}}) = \delta(S_{\mathbb{L}}) = 1$. Write $G_{\mathbb{K}, S_{\mathbb{K}}}^{\mathrm{ab}}$ for the maximal abelian restricted-ramification Galois group, $\breve{G}_{\mathbb{K}, S_{\mathbb{K}}}^{\mathrm{ab}}$ for its Pontryagin dual character group, and $L_{\mathbb{K}}(\,\cdot\,, s)$ (respectively, $L_{\mathbb{K}, S_{\mathbb{K}}}(\,\cdot\,, s)$) for the complete (respectively, $S_{\mathbb{K}}$-incomplete) Dirichlet $L$-series datum on the Grothendieck ring $K_0(G_{\mathbb{K}, S_{\mathbb{K}}}^{\mathrm{ab}}) \cong \mathbb{Z}[\breve{G}_{\mathbb{K}, S_{\mathbb{K}}}^{\mathrm{ab}}]$ (Definition~\ref{def:L-series-types}). Our first main theorem establishes a canonical, Kummer-free mono-anabelian reconstruction of the canonical $S$-abelian $L$-envelope $(A, \mathcal{L}_S, \mathbb{K}^\dagger, S_{\mathbb{K}^\dagger}, \alpha^\dagger)$ (respectively, $(A, \mathcal{L}, \mathbb{K}^\dagger, S_{\mathbb{K}^\dagger}, \alpha^\dagger)$, together with $\mathcal{O}_{\mathbb{K}^\dagger}$ and $\mathcal{O}_{\mathbb{K}^\dagger, S_{\mathbb{K}^\dagger}}$) from a single abstract abelian $L$-pair $(A, \mathcal{L}_S)$ of $(S, L_S)$-type or $(A, \mathcal{L})$ of $(S, L)$-type, whose $L$-function datum lives on the Grothendieck ring $K_0(A) \coloneqq K_0(\mathbf{Rep}_{\mathbb{C}}(A))$ (Definition~\ref{def:S-abelian-L-envelope}).

\begin{introthm}[Canonical Mono-Anabelian Reconstruction; Theorem~\ref{thm:mono-anabelian-idele}]\label{thm:intro-A}
There exists a functorial, purely group- and $L$-theoretic reconstruction algorithm
\[\begin{aligned}
(A, \mathcal{L}_S) &\;\longmapsto\; \bigl(A,\, \mathcal{L}_S^\dagger,\, \mathbb{K}^\dagger,\, S_{\mathbb{K}^\dagger},\, \alpha^\dagger\bigr) \\
\bigl(\text{respectively, } (A, \mathcal{L}) &\;\longmapsto\; \bigl(A,\, \mathcal{L}^\dagger,\, \mathbb{K}^\dagger,\, S_{\mathbb{K}^\dagger},\, \alpha^\dagger\bigr)\bigr)
\end{aligned}\]
for constructing, from any abstract pair $(A, \mathcal{L}_S)$ of $(S, L_S)$-type (or $(A, \mathcal{L})$ of $(S, L)$-type), a canonical $S$-abelian $L_S$-envelope (respectively, $L$-envelope) together with its $S$-id\`ele reciprocity sequence, \L{}o\'s-type additive container $\mathcal{R}^\dagger$, $S$-integer ring $\mathcal{O}_{\mathbb{K}^\dagger, S_{\mathbb{K}^\dagger}}$, and ring of integers $\mathcal{O}_{\mathbb{K}^\dagger}$, as follows:
\begin{enumerate}
\item \emph{($S$-id\`ele reciprocity package)} It constructs the intrinsic $S$-id\`ele reciprocity sequence together with the algebraic $S$-unit subgroup $\mathcal{O}_{S, +}^{\times, \dagger} \subseteq \mathcal{K}_S^\dagger$, fitting for any $S$-abelian envelope $(A, \mathcal{L}_S, \mathbb{K}, S_{\mathbb{K}}, \alpha)$ (or with $\mathcal{L}$) into the commutative diagram
\[
\xymatrix@C=2.6em@R=2.0em{
1 \ar[r] & \mathcal{K}_{\mathrm{Art}}(\mathbb{K}, S_{\mathbb{K}}) \ar[r] \ar[d]_{\sim}^{\Psi_\alpha} & \mathbb{A}_{\mathbb{K}, S_{\mathbb{K}}}^* \ar@{->>}[r]^-{\mathrm{rec}_{\mathbb{K}, S_{\mathbb{K}}}} \ar[d]_{\sim}^{\Psi_\alpha} & G_{\mathbb{K}, S_{\mathbb{K}}}^{\mathrm{ab}} \ar[r] \ar[d]_{\sim}^{\alpha} & 1 \\
1 \ar[r] & \mathcal{K}_S^\dagger \ar[r] & \mathcal{I}_S^\dagger \ar@{->>}[r]^-{\mathrm{rec}_S^\dagger} & A \ar[r] & 1;
}
\]
\item \emph{(Reduced-product base field and reciprocity envelope)} Inside the relative zero-density reduced product
\[
\mathcal{R}^\dagger \;\coloneqq\; \Bigl(\prod_{v \in S^\dagger} \underline{\mathcal{U}}_{v, \mathrm{fake}}^\dagger\Bigr) \Big/ \mathscr{U}_1^{\mathrm{spl}},
\qquad
\mathscr{U}_1^{\mathrm{spl}} \;\coloneqq\; \bigl\{T \subseteq S^\dagger : \delta(S^{\dagger, \mathrm{spl}} \setminus T) = 0\bigr\},
\]
it constructs the subring $R^\dagger \coloneqq \mathbb{Z}_{\mathrm{prm}}^\dagger[\Delta^\dagger(\mathcal{O}_{S, +}^{\times, \dagger})]$, the number field $\mathbb{K}^\dagger$, the $S$-integer ring $\mathcal{O}_{\mathbb{K}^\dagger, S_{\mathbb{K}^\dagger}}$, the ring of integers $\mathcal{O}_{\mathbb{K}^\dagger}$, prime set $S_{\mathbb{K}^\dagger}$, and reciprocity isomorphism $\alpha^\dagger$:
\[\begin{aligned}
\mathbb{K}^\dagger &\coloneqq \mathbb{Q}_{\mathrm{prm}}^\dagger\bigl[\Delta^\dagger(\mathcal{O}_{S, +}^{\times, \dagger})\bigr], &
\mathcal{O}_{\mathbb{K}^\dagger, S_{\mathbb{K}^\dagger}} &\coloneqq \bigl\{x \in \mathbb{K}^\dagger : 2^\dagger x^n \in R^\dagger \;\;\forall\, n \ge 1\bigr\}, \\
S_{\mathbb{K}^\dagger} &\coloneqq \bigl\{\mathfrak{p}_v^\dagger : v \in S^\dagger\bigr\}, &
\alpha^\dagger &: \mathrm{Gal}\bigl(\mathbb{K}_{S_{\mathbb{K}^\dagger}}^{\dagger, \mathrm{ab}}/\mathbb{K}^\dagger\bigr) \;\xrightarrow{\;\sim\;}\; A,
\end{aligned}\]
assembling into the canonical $5$-tuple envelope
\[
\bigl(A,\, \mathcal{L}_S^\dagger,\, \mathbb{K}^\dagger,\, S_{\mathbb{K}^\dagger},\, \alpha^\dagger\bigr)
\qquad
\bigl(\text{respectively, } \bigl(A,\, \mathcal{L}^\dagger,\, \mathbb{K}^\dagger,\, S_{\mathbb{K}^\dagger},\, \alpha^\dagger\bigr)\bigr).
\]
\item \emph{(Envelope comparison and $A$-equivariant extension torsor)} For any $S$-abelian $L_S$-envelope $(A, \mathcal{L}_S, \mathbb{K}, S_{\mathbb{K}}, \alpha)$ (or $L$-envelope), $\alpha$ determines a canonical isomorphism of $S$-abelian envelopes over $\mathrm{id}_A$,
\[
(\mathrm{id}_A, \sigma_\alpha) \;:\; \bigl(A,\, \mathcal{L}_S,\, \mathbb{K},\, S_{\mathbb{K}},\, \alpha\bigr) \;\xrightarrow{\;\sim\;}\; \bigl(A,\, \mathcal{L}_S^\dagger,\, \mathbb{K}^\dagger,\, S_{\mathbb{K}^\dagger},\, \alpha^\dagger\bigr)
\]
(respectively, with $\mathcal{L}$ and $\mathcal{L}^\dagger$, satisfying $\mathcal{L}_S^\dagger = \mathcal{L}_S = L_{\mathbb{K}^\dagger, S_{\mathbb{K}^\dagger}} \circ (\alpha^\dagger)^*$ and $\alpha^\dagger \circ (\sigma_\alpha)_* = \alpha$), and the set of $A$-equivariant field extensions
\[
\mathrm{Isom}_A\bigl(\mathbb{K}_{S_{\mathbb{K}}}^{\mathrm{ab}},\, \mathbb{K}_{S_{\mathbb{K}^\dagger}}^{\dagger, \mathrm{ab}}\bigr)
\]
forms a non-empty $A$-torsor, every element of which restricts on $A$-invariants to the canonical field isomorphism $\sigma_\alpha : (\mathbb{K}, S_{\mathbb{K}}) \xrightarrow{\sim} (\mathbb{K}^\dagger, S_{\mathbb{K}^\dagger})$ (optimal on purely abelian input since $Z(A) = A$).
\item \emph{(Functoriality)} The algorithm is functorial in $L$-data-preserving isomorphisms $\psi : (A_1, \mathcal{L}_{S, 1}) \xrightarrow{\sim} (A_2, \mathcal{L}_{S, 2})$ (respectively, $(A_1, \mathcal{L}_1) \xrightarrow{\sim} (A_2, \mathcal{L}_2)$), inducing canonical envelope isomorphisms
\[
(\psi, \psi^\dagger) \;:\; \bigl(A_1,\, \mathcal{L}_{S, 1}^\dagger,\, \mathbb{K}^\dagger,\, S_{\mathbb{K}^\dagger},\, \alpha_1^\dagger\bigr) \;\xrightarrow{\;\sim\;}\; \bigl(A_2,\, \mathcal{L}_{S, 2}^\dagger,\, \mathbb{E}^\dagger,\, S_{\mathbb{E}^\dagger},\, \alpha_2^\dagger\bigr),
\]
as well as in isomorphisms of $S$-unit NF-data equipped with $(A, \{F_v\})$.
\end{enumerate}
\end{introthm}

From the functoriality of Theorem~\ref{thm:intro-A} and local density of $S$-units (including an $L$-series-free shortcut via Corollary~\ref{cor:direct-reciprocity-shortcut}), we obtain the restricted-ramification counterpart of Smit's functorial bijection \cite{Smi21a} and the four-way Main Equivalence Theorem extending \cite{CDLMS19,CLMS19} to arbitrary density-$1$ prime sets.

\begin{introthm}[Functorial Rigidity and Main Equivalence; Theorems~\ref{thm:density1-hoshi} and~\ref{thm:main-equiv}]\label{thm:intro-B}
Let $(\mathbb{K}, S_{\mathbb{K}})$ and $(\mathbb{L}, S_{\mathbb{L}})$ be number fields with prime sets of Dirichlet density $1$.
\begin{enumerate}
\item \emph{(Functorial bijection)} Sending $\sigma$ to $\sigma_*$ induces canonical bijections
\[
\mathrm{Isom}\bigl((\mathbb{K}, S_{\mathbb{K}}),\, (\mathbb{L}, S_{\mathbb{L}})\bigr)
\;\xrightarrow{\;\sim\;}\;
\mathrm{Isom}_{L_S}\bigl(G_{\mathbb{K}, S_{\mathbb{K}}}^{\mathrm{ab}},\, G_{\mathbb{L}, S_{\mathbb{L}}}^{\mathrm{ab}}\bigr)
\;=\;
\mathrm{Isom}_L\bigl(G_{\mathbb{K}, S_{\mathbb{K}}}^{\mathrm{ab}},\, G_{\mathbb{L}, S_{\mathbb{L}}}^{\mathrm{ab}}\bigr).
\]
\item \emph{(Four-way equivalence)} In particular, the following four conditions are equivalent:
\begin{enumerate}
\item[\textup{(i)}] there exists a field isomorphism $\sigma : \mathbb{K} \xrightarrow{\sim} \mathbb{L}$ satisfying $\sigma(S_{\mathbb{K}}) = S_{\mathbb{L}}$;
\item[\textup{(ii)}] there exist a monoid isomorphism $\varphi : I_{\mathbb{K}} \xrightarrow{\sim} I_{\mathbb{L}}$ (or $\varphi_S : I_{\mathbb{K}, S_{\mathbb{K}}} \xrightarrow{\sim} I_{\mathbb{L}, S_{\mathbb{L}}}$), a topological group isomorphism $\psi : G_{\mathbb{K}, S_{\mathbb{K}}}^{\mathrm{ab}} \xrightarrow{\sim} G_{\mathbb{L}, S_{\mathbb{L}}}^{\mathrm{ab}}$, and single-place support splits $s_{\mathbb{K}}, s_{\mathbb{L}}$ satisfying~\eqref{eq:S-reciprocity-compat};
\item[\textup{(iii)}] there exist a norm-preserving monoid isomorphism $\varphi : I_{\mathbb{K}} \xrightarrow{\sim} I_{\mathbb{L}}$ (or $\varphi_S : I_{\mathbb{K}, S_{\mathbb{K}}} \xrightarrow{\sim} I_{\mathbb{L}, S_{\mathbb{L}}}$) and $\psi : G_{\mathbb{K}, S_{\mathbb{K}}}^{\mathrm{ab}} \xrightarrow{\sim} G_{\mathbb{L}, S_{\mathbb{L}}}^{\mathrm{ab}}$ such that in every finite abelian $S$-ramified extension (unramified outside $S_{\mathbb{K}}$ and $\infty$), $\varphi$ (respectively, $\varphi_S$) bijects unramified primes onto unramified primes and sends $\mathrm{Frob}_{\mathfrak{p}}$ to $\mathrm{Frob}_{\varphi(\mathfrak{p})}$ (respectively, $\mathrm{Frob}_{\varphi_S(\mathfrak{p})}$);
\item[\textup{(iv)}] there exists a complete $L$-isomorphism or $S$-incomplete $L_S$-isomorphism $\psi : G_{\mathbb{K}, S_{\mathbb{K}}}^{\mathrm{ab}} \xrightarrow{\sim} G_{\mathbb{L}, S_{\mathbb{L}}}^{\mathrm{ab}}$.
\end{enumerate}
\end{enumerate}
\end{introthm}

Finally, lifting one commutator step to the metabelian quotient $(G_{\mathbb{K}, S_{\mathbb{K}}}^{\mathrm{metab}}, \mathcal{L}_S)$ equipped with Artin $L$-data---still under $\delta(S_{\mathbb{K}}) = 1$ alone---eliminates the abelian center $A$-torsor ambiguity in Theorem~\ref{thm:intro-A} and achieves Hoshi-type equivariant reconstruction of $\mathbb{K}_{S_{\mathbb{K}}}^{\mathrm{ab}}$ together with its continuous Galois action.

\begin{introthm}[Hoshi-Type Metabelian Reconstruction of $\mathbb{K}_{S_{\mathbb{K}}}^{\mathrm{ab}}$; Theorem~\ref{thm:hoshi-extension-reconstruction}]\label{thm:intro-C}
There exists a functorial, purely group- and $L$-theoretic algorithm
\[
(\mathcal{G}, \mathcal{L}_S) \;\longmapsto\; \Bigl(A \;\curvearrowright\; E^\dagger(\mathcal{G}),\; \mathbb{K}^\dagger(\mathcal{G}) = E^\dagger(\mathcal{G})^A\Bigr)
\]
(and likewise for $(\mathcal{G}, \mathcal{L})$) for constructing, from any abstract metabelian $L$-pair $(\mathcal{G}, \mathcal{L}_S)$ (respectively, $(\mathcal{G}, \mathcal{L})$) isomorphic to $(G_{\mathbb{K}, S_{\mathbb{K}}}^{\mathrm{metab}}, L_{\mathbb{K}, S_{\mathbb{K}}})$ (respectively, $(G_{\mathbb{K}, S_{\mathbb{K}}}^{\mathrm{metab}}, L_{\mathbb{K}})$) for some number field $\mathbb{K}$ and density-$1$ prime set $S_{\mathbb{K}} \subseteq \mathcal{P}_{\mathbb{K}}$---writing $A \coloneqq \mathcal{G}^{\mathrm{ab}}$---a field $E^\dagger(\mathcal{G}) \coloneqq \varinjlim_{H \in \mathcal{U}_{\mathrm{ab}}(\mathcal{G})} \mathbb{K}^\dagger(H)$ equipped with a continuous action of $A$ such that the $A$-invariant subfield $\mathbb{K}^\dagger(\mathcal{G}) \coloneqq E^\dagger(\mathcal{G})^A$ is a number field and the action of $A$ on $E^\dagger(\mathcal{G})$ determines a topological isomorphism
\[
A \;\xrightarrow{\;\sim\;}\; \mathrm{Gal}\bigl(E^\dagger(\mathcal{G})/\mathbb{K}^\dagger(\mathcal{G})\bigr).
\]
Moreover, bypassing $S$-Kummer containers $\mathcal{H}^\times$ and Shimizu gluing, for any metabelian envelope $(\mathcal{G}, \mathcal{L}_S, \mathbb{K}, S_{\mathbb{K}}, \alpha)$ (i.e., a topological isomorphism $\alpha : G_{\mathbb{K}, S_{\mathbb{K}}}^{\mathrm{metab}} \xrightarrow{\sim} \mathcal{G}$ transporting the Artin $L$-data), there exists a \textbf{unique} $A$-equivariant, layer- and envelope-compatible field isomorphism
\[
\widetilde{\sigma}_\alpha \;:\; \mathbb{K}_{S_{\mathbb{K}}}^{\mathrm{ab}} \;\xrightarrow{\;\sim\;}\; E^\dagger(\mathcal{G})
\]
(preserving the layer subfields $L_{H_0} \mapsto \mathbb{K}^\dagger(H)$ for $H_0 \coloneqq \alpha^{-1}(H)$ and compatible with the layerwise envelopes $\alpha_H^\dagger$ across all $H \in \mathcal{U}_{\mathrm{ab}}(\mathcal{G})$), which restricts on $A$-invariants to the canonical isomorphism of $S$-abelian envelopes
\[
(\mathrm{id}_A, \sigma_\alpha) \;:\; \bigl(A,\, \mathcal{L}_S,\, \mathbb{K},\, S_{\mathbb{K}},\, \alpha_{\mathcal{G}}\bigr) \;\xrightarrow{\;\sim\;}\; \bigl(A,\, \mathcal{L}_S^\dagger,\, \mathbb{K}^\dagger(\mathcal{G}),\, S_{\mathbb{K}^\dagger}(\mathcal{G}),\, \alpha_{\mathcal{G}}^\dagger\bigr).
\]
\end{introthm}

\Needspace{5\baselineskip}
\subsection{Proof Strategy and Organization of the Paper}

Restricting ramification to a density-$1$ subset $S_{\mathbb{K}} \subseteq \mathcal{P}_{\mathbb{K}}$ creates an intricate interplay between the totally positive global unit closure $\overline{\mathcal{O}_{\mathbb{K}, +}^*}$ and the complement unit group $U_{\mathcal{P}_{\mathbb{K}} \setminus S_{\mathbb{K}}} = \prod_{\mathfrak{q} \notin S_{\mathbb{K}}} \mathcal{O}_{\mathfrak{q}}^*$. The paper is organized in three progressive stages:

\begin{enumerate}
\item \emph{Stage~I (Sections~\ref{sec:prelim}--\ref{sec:chevalley}: Arithmetic foundations and $S$-id\`ele reciprocity).} We establish a unified density-$1$ Chevalley congruence theorem (Proposition~\ref{prop:chevalley-closure}), proving that $\overline{\mathcal{O}_{\mathbb{K}, +}^*}^{(S_{\mathbb{K}})} \xrightarrow{\sim} (\mathcal{O}_{\mathbb{K}, +}^*)^\wedge \cong \widehat{\mathbb{Z}}^r \times \mu_+(\mathbb{K})$ and determining the exact $S$-id\`ele reciprocity kernel $\mathcal{K}_{\mathrm{Art}}(\mathbb{K}, S_{\mathbb{K}}) = \mathcal{O}_{\mathbb{K}, S_{\mathbb{K}}, +}^\times \cdot \overline{\mathcal{O}_{\mathbb{K}, +}^*}^{(S_{\mathbb{K}})}$. Local unit injectivity $\mathcal{O}_{\mathfrak{p}}^* \xrightarrow{\sim} N_{\mathfrak{p}, S_{\mathbb{K}}}$ (Lemma~\ref{lem:local-injectivity}) follows in two lines by passing to $S_{\mathbb{K}} \setminus \{\mathfrak{p}\}$, while Remark~\ref{rem:abelian-kummer-collapse} explains why continuous abelian Kummer cohomology $H^1(G_{\mathbb{K}, S_{\mathbb{K}}}^{\mathrm{ab}}, \mathbb{Z}_\ell(1))$ collapses to finite cyclic torsion.

\item \emph{Stage~II (Sections~\ref{sec:envelopes}--\ref{sec:global}: Canonical mono-anabelian reconstruction and main equivalence).} Following Hoshi's strict separation between arithmetic prototype objects and intrinsically reconstructed `$\dagger$'-objects, we prove Theorems~\ref{thm:intro-A} and~\ref{thm:intro-B} in three sub-steps:
\begin{itemize}
\item \emph{From $L$-data to $S$-unit NF-data (Sections~\ref{sec:envelopes}--\ref{sec:extraction}):} Section~\ref{sec:envelopes} uses $S$-abelian $L$-envelopes---whose $L$-function datum is a homomorphism on $K_0(A)$---to extract $(\mathcal{I}_S^\dagger, \mathcal{K}_S^\dagger)$ together with the reconstructed Euler measures and Dirichlet $L$-series $(\mathscr{L}_{S, p}^\dagger, \mathscr{L}_p^\dagger, \mathcal{L}_S^\dagger, \mathcal{L}^\dagger)$ via Euler-factor stripping and Fourier inversion on $A$ (Definition~\ref{def:choice-free-idele-package}(5), Lemma~\ref{lem:choice-free-idele-package}(1),(4), and Proposition~\ref{prop:choice-free-idele-package}, built on Lemma~\ref{lem:restricted-odd-gw}). Section~\ref{sec:nf-data} encapsulates these into $S$-unit NF-data and defines the Frobenius-synchronized addition $\boxplus_v^{\mathrm{Frob}}$ uniformly on all $v \in S^\dagger$ via global $\ell$-cyclotomic quotients $\Gamma_\ell^\dagger$, showing it produces genuine residue fields on the positive-density completely split locus $S^{\dagger, \mathrm{spl}}$ (Proposition~\ref{prop:rational-prime-sync}). Section~\ref{sec:extraction} forms the relative zero-density \L{}o\'s-type additive container $\mathcal{R}^\dagger$, its prime ring/field $\mathbb{Z}_{\mathrm{prm}}^\dagger \subset \mathbb{Q}_{\mathrm{prm}}^\dagger \subset \mathcal{R}^\dagger$ (with $1^\dagger$ and $2^\dagger \coloneqq 1^\dagger + 1^\dagger$), and the diagonal reduction $\Delta^\dagger : \mathcal{K}_S^\dagger \to (\mathcal{R}^\dagger)^\times$, extracting $\mathcal{O}_{S, +}^{\times, \dagger}$ as the $\mathbb{Q}_{\mathrm{prm}}^\dagger$-algebraic locus in $\mathcal{R}^\dagger$ via reduced-product equation transfer and Kummer--Chebotarev--Sah descent (Lemma~\ref{lem:profinite-unit-rigidity} and Proposition~\ref{prop:algebraic-unit-extraction}).
\item \emph{From $S$-unit NF-data to the reconstructed $S$-abelian envelope (Section~\ref{sec:global}):} Inside the same reduced ring $\mathcal{R}^\dagger$, Proposition~\ref{prop:base-field-idele-reconstruction} recovers the subring $R^\dagger \coloneqq \mathbb{Z}_{\mathrm{prm}}^\dagger[\Delta^\dagger(\mathcal{O}_{S, +}^{\times, \dagger})]$, the number field $\mathbb{K}^\dagger \coloneqq \mathbb{Q}_{\mathrm{prm}}^\dagger(R^\dagger) \subset \mathcal{R}^\dagger$, and the $S$-integer ring $\mathcal{O}_{\mathbb{K}^\dagger, S_{\mathbb{K}^\dagger}} \coloneqq \{x \in \mathbb{K}^\dagger : 2^\dagger x^n \in R^\dagger \;\forall\, n \ge 1\}$. Proposition~\ref{prop:diagonal-embedding-integers} (via Lemma~\ref{lem:local-density-S-units}) then constructs the diagonal embedding $\delta^\dagger : (\mathbb{K}^\dagger)^\times \hookrightarrow \mathcal{I}_S^\dagger$, the $v$-adic valuations $v^\dagger$, the ring of integers $\mathcal{O}_{\mathbb{K}^\dagger} \subset \mathcal{O}_{\mathbb{K}^\dagger, S_{\mathbb{K}^\dagger}}$, and the prime set $S_{\mathbb{K}^\dagger}$.
\item \emph{Canonical envelope and rigidity:} Theorem~\ref{thm:mono-anabelian-idele} produces the canonical reconstructed $S$-abelian envelope $(A, \mathcal{L}_S, \mathbb{K}^\dagger, S_{\mathbb{K}^\dagger}, \alpha^\dagger)$ (respectively, with $\mathcal{L}$), the $A$-torsor $\mathrm{Isom}_A(\mathbb{K}_{S_{\mathbb{K}}}^{\mathrm{ab}}, \mathbb{K}_{S_{\mathbb{K}^\dagger}}^{\dagger, \mathrm{ab}})$, and functoriality, yielding Theorem~\ref{thm:density1-hoshi}, Corollary~\ref{cor:direct-reciprocity-shortcut}, and Theorem~\ref{thm:main-equiv}.
\end{itemize}

\item \emph{Stage~III (Section~\ref{sec:mackey}: Metabelian layer and extension reconstruction).} Theorem~\ref{thm:hoshi-extension-reconstruction} (Theorem~\ref{thm:intro-C}) collapses the $A$-torsor ambiguity across metabelian layers via a layerwise envelope tower, achieving Hoshi-type equivariant reconstruction of $\mathbb{K}_{S_{\mathbb{K}}}^{\mathrm{ab}}$.
\end{enumerate}

\Needspace{6\baselineskip}
\section{Finite Id\`eles, \texorpdfstring{$S$}{S}-Restricted Class Field Theory, and \texorpdfstring{$L$}{L}-Series}\label{sec:prelim}

Fixing an algebraic closure $\overline{\mathbb{Q}}$ containing the number fields $\mathbb{K}$ and $\mathbb{L}$ of Section~\ref{sec:intro}, write $n \coloneqq [\mathbb{K} : \mathbb{Q}]$, $(r_1, r_2)$ for the signature of $\mathbb{K}$, $r \coloneqq r_1 + r_2 - 1$ for its unit rank, and $\mathcal{O}_{\mathbb{K}}$ for its ring of integers. Let $I_{\mathbb{K}} \coloneqq \langle \mathcal{P}_{\mathbb{K}} \rangle$ be the multiplicative monoid of non-zero integral ideals, with absolute norm $N(\mathfrak{p}) \coloneqq \#(\mathcal{O}_{\mathbb{K}}/\mathfrak{p}) = p^{f_{\mathfrak{p}}}$ (where $(p) = \mathfrak{p} \cap \mathbb{Z}$). Following Hoshi \cite[\S0]{Hos19}, for any commutative multiplicative group or monoid $M$ and any field $K$, we set
\[
M^\circledast \;\coloneqq\; M \cup \{*_M\},
\qquad
(K^\times)^\circledast \;\xrightarrow{\;\sim\;}\; K_\times \;\coloneqq\; K^\times \cup \{0\} \quad (*_{K^\times} \mapsto 0),
\]
where $*_M$ denotes an absorbing element ($a \cdot *_M = *_M \cdot a = *_M$).

For each $\mathfrak{p} \in \mathcal{P}_{\mathbb{K}}$, write $\mathbb{K}_{\mathfrak{p}}$ for the completion at $\mathfrak{p}$, $\mathcal{O}_{\mathfrak{p}}$ for its valuation ring, $\mathcal{O}_{\mathfrak{p}}^*$ for its unit group, $\kappa(\mathfrak{p}) \coloneqq \mathcal{O}_{\mathfrak{p}}/\mathfrak{p}\mathcal{O}_{\mathfrak{p}}$ for its residue field, and $v_{\mathfrak{p}}$ for the normalized discrete valuation. Let $\mathbb{A}_{\mathbb{K}}^*$ be the full id\`ele group and $\mathbb{A}_{\mathbb{K}, f}^*$ the group of finite id\`eles, with compact open unit subgroup
\[
\widehat{\mathcal{O}}_{\mathbb{K}}^* \;\coloneqq\; \prod_{\mathfrak{p} \in \mathcal{P}_{\mathbb{K}}} \mathcal{O}_{\mathfrak{p}}^*
\;\subset\;
\widehat{\mathcal{O}}_{\mathbb{K}} \;\coloneqq\; \prod_{\mathfrak{p} \in \mathcal{P}_{\mathbb{K}}} \mathcal{O}_{\mathfrak{p}}.
\]
Embedding $\mathbb{A}_{\mathbb{K}, f}^* \hookrightarrow \mathbb{A}_{\mathbb{K}}^*$ via $x \mapsto (1_\infty, x)$ restricts the global Artin reciprocity map $\mathrm{Art}_{\mathbb{K}} : \mathbb{A}_{\mathbb{K}}^* \twoheadrightarrow G_{\mathbb{K}}^{\mathrm{ab}}$ to a continuous surjection (corresponding to unrestricted archimedean ramification)
\[
\mathrm{rec}_{\mathbb{K}} \;:\; \mathbb{A}_{\mathbb{K}, f}^* \;\twoheadrightarrow\; G_{\mathbb{K}}^{\mathrm{ab}}.
\]
Writing $\mathbb{K}_+^*$ for the totally positive elements of $\mathbb{K}^*$, $\mathcal{O}_{\mathbb{K}, +}^* \coloneqq \mathcal{O}_{\mathbb{K}}^* \cap \mathbb{K}_+^*$, and $\overline{\mathcal{O}_{\mathbb{K}, +}^*}$ for the diagonal closure of $\mathcal{O}_{\mathbb{K}, +}^*$ in $\widehat{\mathcal{O}}_{\mathbb{K}}^*$, global class field theory \cite[Ch.~IX]{AT08} yields
\begin{equation}\label{eq:nf-rec-kernel}
\ker(\mathrm{rec}_{\mathbb{K}}) \;=\; \mathbb{K}_+^* \cdot \overline{\mathcal{O}_{\mathbb{K}, +}^*},
\qquad
\ker(\mathrm{rec}_{\mathbb{K}}) \cap \widehat{\mathcal{O}}_{\mathbb{K}}^* \;=\; \overline{\mathcal{O}_{\mathbb{K}, +}^*}.
\end{equation}

Explicitly, write $\mathbb{K}_\infty^* \coloneqq \prod_{v \mid \infty} \mathbb{K}_v^*$ and let $\mathbb{K}_\infty^+ \coloneqq \prod_{v \text{ real}} \mathbb{R}_{>0} \times \prod_{v \text{ complex}} \mathbb{C}^*$ be its identity component. By weak approximation \cite[Ch.~II, Thm.~3.4]{Neu99} and the existence theorem of global class field theory \cite[Ch.~VI, \S6]{Neu99} (since every open finite-index subgroup $H \le_{\mathrm{op}} \mathbb{A}_{\mathbb{K}}^*$ containing $\mathbb{K}^*$ contains $\mathbb{K}_\infty^+$ and some $V \le_{\mathrm{op}} \widehat{\mathcal{O}}_{\mathbb{K}}^*$, making the ray-class subgroups $\mathbb{K}^* \cdot \mathbb{K}_\infty^+ \cdot V$ cofinal), we have
\[
\mathbb{A}_{\mathbb{K}}^* \;=\; \mathbb{K}^* \cdot \mathbb{K}_\infty^+ \cdot \mathbb{A}_{\mathbb{K}, f}^*,
\qquad
\ker(\mathrm{Art}_{\mathbb{K}}) \;=\; \bigcap_{V \le_{\mathrm{op}} \widehat{\mathcal{O}}_{\mathbb{K}}^*} \bigl(\mathbb{K}^* \cdot \mathbb{K}_\infty^+ \cdot V\bigr),
\]
which in particular makes $\mathrm{rec}_{\mathbb{K}}$ surjective because $\mathbb{K}_\infty^+ \subseteq \ker(\mathrm{Art}_{\mathbb{K}})$.

Intersecting $\mathbb{K}^* \cdot \mathbb{K}_\infty^+ \cdot V$ with $\{1_\infty\} \times \mathbb{A}_{\mathbb{K}, f}^*$ forces the archimedean factor of $\mathbb{K}^*$ into $\mathbb{K}_\infty^+$, yielding
\[
\ker(\mathrm{rec}_{\mathbb{K}}) \;=\; \bigcap_{V \le_{\mathrm{op}} \widehat{\mathcal{O}}_{\mathbb{K}}^*} \bigl(\mathbb{K}_+^* \cdot V\bigr).
\]
Indeed, any $x \in \bigcap_V (\mathbb{K}_+^* \cdot V)$ decomposes first at $V = \widehat{\mathcal{O}}_{\mathbb{K}}^*$ as $x = \alpha u_0$ ($\alpha \in \mathbb{K}_+^*$, $u_0 \in \widehat{\mathcal{O}}_{\mathbb{K}}^*$), and then $x \in \mathbb{K}_+^* \cdot V$ gives $u_0 \in (\mathbb{K}_+^* \cap \widehat{\mathcal{O}}_{\mathbb{K}}^*) \cdot V = \mathcal{O}_{\mathbb{K}, +}^* \cdot V$ for every open neighborhood $V$ of $1$ in $\widehat{\mathcal{O}}_{\mathbb{K}}^*$, placing $u_0 \in \overline{\mathcal{O}_{\mathbb{K}, +}^*}$ (geometrically, $\mathbb{K}_\infty^+$ absorbs the divergent real embeddings along any $\widehat{\mathcal{O}}_{\mathbb{K}}^*$-convergent sequence of totally positive units). Intersecting $\mathbb{K}_+^* \cdot \overline{\mathcal{O}_{\mathbb{K}, +}^*}$ with $\widehat{\mathcal{O}}_{\mathbb{K}}^*$ forces $v_{\mathfrak{p}}(\alpha) = 0$ everywhere and yields the second identity in~\eqref{eq:nf-rec-kernel}. Set $\mu_+(\mathbb{K}) \coloneqq \mu(\mathbb{K}) \cap \mathbb{K}_+^*$ (equal to $\{1\}$ when $r_1 > 0$ and to $\mu(\mathbb{K})$ when $r_1 = 0$).

For any element $a = (a_i)_{i \in I}$ of a direct or restricted direct product $\prod_{i \in I} G_i$ of multiplicative groups, define its \emph{support} by $\mathrm{supp}(a) \coloneqq \{i \in I : a_i \neq 1\}$ (so $\mathrm{supp}(ab) \subseteq \mathrm{supp}(a) \cup \mathrm{supp}(b)$ and $\mathrm{supp}(a) = \emptyset \iff a = 1$). For any subset $S_{\mathbb{K}} \subseteq \mathcal{P}_{\mathbb{K}}$, write
\[
\delta(S_{\mathbb{K}}) \;\coloneqq\; \lim_{s \to 1^+} \frac{\sum_{\mathfrak{p} \in S_{\mathbb{K}}} N(\mathfrak{p})^{-s}}{\log\bigl((s - 1)^{-1}\bigr)}
\]
for its \emph{Dirichlet density} whenever the limit exists, and $\overline{\delta}_{\mathbb{K}}(S_{\mathbb{K}})$ for its \emph{upper Dirichlet density} using $\limsup_{s \to 1^+}$. Let $\mathbb{K}_{S_{\mathbb{K}}} \subseteq \overline{\mathbb{Q}}$ be the maximal Galois extension of $\mathbb{K}$ unramified outside $S_{\mathbb{K}}$ and the archimedean places, with maximal abelian and maximal metabelian subextensions $\mathbb{K}_{S_{\mathbb{K}}}^{\mathrm{ab}} \subseteq \mathbb{K}_{S_{\mathbb{K}}}^{\mathrm{metab}} \subseteq \mathbb{K}_{S_{\mathbb{K}}}$, realizing the restricted-ramification Galois quotients of Section~\ref{sec:intro} as
\[\begin{aligned}
G_{\mathbb{K}, S_{\mathbb{K}}} &\;\coloneqq\; \mathrm{Gal}(\mathbb{K}_{S_{\mathbb{K}}}/\mathbb{K}), \\
G_{\mathbb{K}, S_{\mathbb{K}}}^{\mathrm{ab}} &\;=\; \mathrm{Gal}(\mathbb{K}_{S_{\mathbb{K}}}^{\mathrm{ab}}/\mathbb{K}) \;=\; G_{\mathbb{K}, S_{\mathbb{K}}} / \mathcal{G}_0', \\
G_{\mathbb{K}, S_{\mathbb{K}}}^{\mathrm{metab}} &\;=\; \mathrm{Gal}(\mathbb{K}_{S_{\mathbb{K}}}^{\mathrm{metab}}/\mathbb{K}) \;=\; G_{\mathbb{K}, S_{\mathbb{K}}} / \overline{[\mathcal{G}_0', \mathcal{G}_0']},
\end{aligned}\]
where $\mathcal{G}_0' \coloneqq \overline{[G_{\mathbb{K}, S_{\mathbb{K}}}, G_{\mathbb{K}, S_{\mathbb{K}}}]}$. Put
\[\begin{aligned}
U_{\mathcal{P}_{\mathbb{K}} \setminus S_{\mathbb{K}}} &\;\coloneqq\; \{u \in \widehat{\mathcal{O}}_{\mathbb{K}}^* : \mathrm{supp}(u) \subseteq \mathcal{P}_{\mathbb{K}} \setminus S_{\mathbb{K}}\} \;\cong\; \prod_{\mathfrak{q} \in \mathcal{P}_{\mathbb{K}} \setminus S_{\mathbb{K}}} \mathcal{O}_{\mathfrak{q}}^*, \\
\mathbb{A}_{\mathbb{K}, S_{\mathbb{K}}}^* &\;\coloneqq\; \{a \in \mathbb{A}_{\mathbb{K}, f}^* : \mathrm{supp}(a) \subseteq S_{\mathbb{K}}\} \;\cong\; \sideset{}{'}\prod_{\mathfrak{p} \in S_{\mathbb{K}}} \mathbb{K}_{\mathfrak{p}}^*
\end{aligned}\]
(so $\mathbb{A}_{\mathbb{K}, f}^* = \mathbb{A}_{\mathbb{K}, S_{\mathbb{K}}}^* \times \mathbb{A}_{\mathbb{K}, \mathcal{P}_{\mathbb{K}} \setminus S_{\mathbb{K}}}^*$ and $\mathbb{A}_{\mathbb{K}, S_{\mathbb{K}}}^* \cap U_{\mathcal{P}_{\mathbb{K}} \setminus S_{\mathbb{K}}} = \{1\}$). Global class field theory \cite[Ch.~VI, \S5]{Neu99} identifies
\[
G_{\mathbb{K}, S_{\mathbb{K}}}^{\mathrm{ab}} \;=\; G_{\mathbb{K}}^{\mathrm{ab}} / \mathrm{rec}_{\mathbb{K}}\bigl(U_{\mathcal{P}_{\mathbb{K}} \setminus S_{\mathbb{K}}}\bigr),
\]
so the composite surjection $\mathbb{A}_{\mathbb{K}, f}^* \xrightarrow{\mathrm{rec}_{\mathbb{K}}} G_{\mathbb{K}}^{\mathrm{ab}} \twoheadrightarrow G_{\mathbb{K}, S_{\mathbb{K}}}^{\mathrm{ab}}$ has kernel $\mathbb{K}_+^* \cdot \overline{\mathcal{O}_{\mathbb{K}, +}^*} \cdot U_{\mathcal{P}_{\mathbb{K}} \setminus S_{\mathbb{K}}}$. Restricting this composite map directly to the \emph{$S$-restricted id\`ele group} $\mathbb{A}_{\mathbb{K}, S_{\mathbb{K}}}^*$ defines the \emph{$S$-restricted reciprocity map} and its \emph{$S$-id\`ele reciprocity kernel}:
\[
\mathrm{rec}_{\mathbb{K}, S_{\mathbb{K}}} : \mathbb{A}_{\mathbb{K}, S_{\mathbb{K}}}^* \hookrightarrow \mathbb{A}_{\mathbb{K}, f}^* \xrightarrow{\;\mathrm{rec}_{\mathbb{K}}\;} G_{\mathbb{K}}^{\mathrm{ab}} \twoheadrightarrow G_{\mathbb{K}, S_{\mathbb{K}}}^{\mathrm{ab}}, \qquad \mathcal{K}_{\mathrm{Art}}(\mathbb{K}, S_{\mathbb{K}}) \;\coloneqq\; \ker(\mathrm{rec}_{\mathbb{K}, S_{\mathbb{K}}}).
\]
(Whenever $M_{\mathbb{K}} = I_{\mathbb{K}}$ in Definition~\ref{def:single-place-split} or $N_{\mathfrak{p}, S_{\mathbb{K}}}$ is evaluated at $\mathfrak{p} \in \mathcal{P}_{\mathbb{K}} \setminus S_{\mathbb{K}}$ in Lemma~\ref{lem:local-injectivity}, we view $\mathrm{rec}_{\mathbb{K}, S_{\mathbb{K}}}$ via the composite surjection $\mathbb{A}_{\mathbb{K}, f}^* \xrightarrow{\mathrm{rec}_{\mathbb{K}}} G_{\mathbb{K}}^{\mathrm{ab}} \twoheadrightarrow G_{\mathbb{K}, S_{\mathbb{K}}}^{\mathrm{ab}}$.) Write
\[
\mathcal{O}_{\mathbb{K}, S_{\mathbb{K}}, +}^\times \;\coloneqq\; \mathcal{O}_{\mathbb{K}, S_{\mathbb{K}}}^\times \cap \mathbb{K}_+^*,
\qquad
Z_1(x) \;\coloneqq\; \bigl\{\mathfrak{p} \in S_{\mathbb{K}} : x_{\mathfrak{p}} \in 1 + \mathfrak{p}\mathcal{O}_{\mathfrak{p}}\bigr\}
\]
for the totally positive $S$-units and the local principal-unit locus of any $S$-unit id\`ele $x$ with $v_{\mathfrak{p}}(x) = 0$ on $S_{\mathbb{K}}$.

Finally, setting $\mathbb{T} \coloneqq \{z \in \mathbb{C} : |z| = 1\}$ and $U(\chi) \coloneqq \{\mathfrak{p} \in \mathcal{P}_{\mathbb{K}} : \chi|_{\mathrm{rec}_{\mathbb{K}}(\mathcal{O}_{\mathfrak{p}}^*)} = 1\}$ for $\chi \in \breve{G}_{\mathbb{K}}^{\mathrm{ab}}$, the Pontryagin dual of $G_{\mathbb{K}, S_{\mathbb{K}}}^{\mathrm{ab}}$ identifies inside $\breve{G}_{\mathbb{K}}^{\mathrm{ab}}$ as
\[
\breve{G}_{\mathbb{K}, S_{\mathbb{K}}}^{\mathrm{ab}} \;=\; \mathrm{Hom}_{\mathrm{cont}}\bigl(G_{\mathbb{K}, S_{\mathbb{K}}}^{\mathrm{ab}},\, \mathbb{T}\bigr)
\;=\; \bigl\{\chi \in \breve{G}_{\mathbb{K}}^{\mathrm{ab}} : \mathcal{P}_{\mathbb{K}} \setminus S_{\mathbb{K}} \subseteq U(\chi)\bigr\}.
\]
For each $\chi \in \breve{G}_{\mathbb{K}, S_{\mathbb{K}}}^{\mathrm{ab}}$, set $\chi(\mathfrak{p}) \coloneqq \chi(\mathrm{Frob}_{\mathfrak{p}})$ if $\mathfrak{p} \in U(\chi)$ and $\chi(\mathfrak{p}) \coloneqq 0$ otherwise, extending multiplicatively to $I_{\mathbb{K}}$.

\begin{definition}[Single-Place Support Split and $S$-Reciprocity Compatibility]\label{def:single-place-split}
Let $\mathcal{Q}_{\mathbb{K}} \subseteq \mathcal{P}_{\mathbb{K}}$ be either $\mathcal{P}_{\mathbb{K}}$ or $S_{\mathbb{K}}$, let $M_{\mathbb{K}} \coloneqq \langle \mathcal{Q}_{\mathbb{K}} \rangle \subseteq I_{\mathbb{K}}$ be the submonoid generated by $\mathcal{Q}_{\mathbb{K}}$ (so either $M_{\mathbb{K}} = I_{\mathbb{K}}$ or $M_{\mathbb{K}} = I_{\mathbb{K}, S_{\mathbb{K}}} \coloneqq \langle S_{\mathbb{K}} \rangle$), and define $(\mathcal{Q}_{\mathbb{L}}, M_{\mathbb{L}})$ correspondingly for $(\mathbb{L}, S_{\mathbb{L}})$.
\begin{enumerate}
\item \emph{(Single-place support split)} A \emph{single-place support split} on $M_{\mathbb{K}}$ is a monoid homomorphism
\[
s_{\mathbb{K}} \;:\; M_{\mathbb{K}} \;\longrightarrow\; \mathbb{A}_{\mathbb{K}, f}^* \cap \widehat{\mathcal{O}}_{\mathbb{K}}
\]
satisfying, for every prime $\mathfrak{p} \in \mathcal{Q}_{\mathbb{K}}$,
\[
\mathrm{supp}\bigl(s_{\mathbb{K}}(\mathfrak{p})\bigr) \;=\; \{\mathfrak{p}\},
\qquad
v_{\mathfrak{p}}\bigl(s_{\mathbb{K}}(\mathfrak{p})\bigr) \;=\; 1.
\]
\item \emph{($S$-reciprocity compatibility)} Given a monoid isomorphism $\varphi : M_{\mathbb{K}} \xrightarrow{\sim} M_{\mathbb{L}}$, a topological group isomorphism $\psi : G_{\mathbb{K}, S_{\mathbb{K}}}^{\mathrm{ab}} \xrightarrow{\sim} G_{\mathbb{L}, S_{\mathbb{L}}}^{\mathrm{ab}}$, and single-place support splits $s_{\mathbb{K}}, s_{\mathbb{L}}$ on $M_{\mathbb{K}}, M_{\mathbb{L}}$, we say that $(\varphi, \psi, s_{\mathbb{K}}, s_{\mathbb{L}})$ satisfies \emph{$S$-reciprocity compatibility} if
\begin{equation}\label{eq:S-reciprocity-compat}
\begin{aligned}
\psi\bigl(\mathrm{rec}_{\mathbb{K}, S_{\mathbb{K}}}(\mathcal{O}_{\mathfrak{p}}^*)\bigr) &= \mathrm{rec}_{\mathbb{L}, S_{\mathbb{L}}}(\mathcal{O}_{\varphi(\mathfrak{p})}^*), \\
\psi\bigl(\mathrm{rec}_{\mathbb{K}, S_{\mathbb{K}}}(s_{\mathbb{K}}(\mathfrak{m}))\bigr) &= \mathrm{rec}_{\mathbb{L}, S_{\mathbb{L}}}(s_{\mathbb{L}}(\varphi(\mathfrak{m})))
\end{aligned}
\end{equation}
for all $\mathfrak{p} \in \mathcal{Q}_{\mathbb{K}}$ and all $\mathfrak{m} \in M_{\mathbb{K}}$.
\end{enumerate}
\end{definition}

\begin{definition}[Restricted Dirichlet $L$-Series, $K_0$-Extension, and $L$-Isomorphisms]\label{def:L-series-types}
Let $\mathbb{K}$ and $\mathbb{L}$ be number fields equipped with prime sets $S_{\mathbb{K}} \subseteq \mathcal{P}_{\mathbb{K}}$ and $S_{\mathbb{L}} \subseteq \mathcal{P}_{\mathbb{L}}$.
\begin{enumerate}
\item \emph{(Dirichlet $L$-series and local Euler polynomials)} For every $\chi \in \breve{G}_{\mathbb{K}, S_{\mathbb{K}}}^{\mathrm{ab}}$ and $\mathrm{Re}(s) > 1$, define the \emph{complete Dirichlet $L$-series} and \emph{$S_{\mathbb{K}}$-incomplete Dirichlet $L$-series} by
\[\begin{aligned}
L_{\mathbb{K}}(\chi, s) &\coloneqq \prod_{\mathfrak{p} \in U(\chi)} \bigl(1 - \chi(\mathrm{Frob}_{\mathfrak{p}}) N(\mathfrak{p})^{-s}\bigr)^{-1}, \\
L_{\mathbb{K}, S_{\mathbb{K}}}(\chi, s) &\coloneqq \prod_{\mathfrak{p} \in U(\chi) \cap S_{\mathbb{K}}} \bigl(1 - \chi(\mathrm{Frob}_{\mathfrak{p}}) N(\mathfrak{p})^{-s}\bigr)^{-1},
\end{aligned}\]
with local Euler polynomials in $T = p^{-s}$ given for each rational prime $p$ by
\[\begin{aligned}
L_{\mathbb{K}, p}(\chi, T) &\coloneqq \prod_{\substack{\mathfrak{p} \in U(\chi) \\ \mathfrak{p} \mid p}} \bigl(1 - \chi(\mathrm{Frob}_{\mathfrak{p}}) T^{f_{\mathfrak{p}}}\bigr), \\
L_{\mathbb{K}, S_{\mathbb{K}}, p}(\chi, T) &\coloneqq \prod_{\substack{\mathfrak{p} \in U(\chi) \cap S_{\mathbb{K}} \\ \mathfrak{p} \mid p}} \bigl(1 - \chi(\mathrm{Frob}_{\mathfrak{p}}) T^{f_{\mathfrak{p}}}\bigr).
\end{aligned}\]

\item \emph{(Extension to the Grothendieck ring $K_0$)} On the Grothendieck ring $K_0(G_{\mathbb{K}, S_{\mathbb{K}}}^{\mathrm{ab}}) = K_0(\mathbf{Rep}_{\mathbb{C}}(G_{\mathbb{K}, S_{\mathbb{K}}}^{\mathrm{ab}})) \cong \mathbb{Z}[\breve{G}_{\mathbb{K}, S_{\mathbb{K}}}^{\mathrm{ab}}]$ of Section~\ref{sec:intro}, both $L$-series extend uniquely by additivity on direct sums to group homomorphisms
\[
L_{\mathbb{K}}(\,\cdot\,, s),\; L_{\mathbb{K}, S_{\mathbb{K}}}(\,\cdot\,, s) : \bigl(K_0(G_{\mathbb{K}, S_{\mathbb{K}}}^{\mathrm{ab}}),\, +\bigr) \longrightarrow \prod_p \bigl(1 + p^{-s}\mathbb{C}[[p^{-s}]],\, \times\bigr),
\]
matching the Artin Euler product \cite[Ch.~VII, \S10]{Neu99} $\prod_{\mathfrak{p}} \det\bigl(1 - \mathrm{Frob}_{\mathfrak{p}} N(\mathfrak{p})^{-s} \mid V^{I_{\mathfrak{p}}}\bigr)^{-1}$ on every $[V]$ (taken over $\mathfrak{p} \in \mathcal{P}_{\mathbb{K}}$ or $\mathfrak{p} \in S_{\mathbb{K}}$, respectively).

\item \emph{($L$-isomorphisms and $L_S$-isomorphisms)} Let $\psi : G_{\mathbb{K}, S_{\mathbb{K}}}^{\mathrm{ab}} \xrightarrow{\sim} G_{\mathbb{L}, S_{\mathbb{L}}}^{\mathrm{ab}}$ be a topological group isomorphism, with Pontryagin dual $\breve{\psi}(\chi) \coloneqq \chi \circ \psi^{-1}$ and induced ring isomorphism $\psi_* : K_0(G_{\mathbb{K}, S_{\mathbb{K}}}^{\mathrm{ab}}) \xrightarrow{\sim} K_0(G_{\mathbb{L}, S_{\mathbb{L}}}^{\mathrm{ab}})$. We call $\psi$:
\begin{enumerate}
\item[\textup{(a)}] a \emph{complete $L$-isomorphism} if $L_{\mathbb{K}}(\chi) = L_{\mathbb{L}}(\breve{\psi}(\chi))$ for all $\chi \in \breve{G}_{\mathbb{K}, S_{\mathbb{K}}}^{\mathrm{ab}}$ (equivalently, $L_{\mathbb{K}}(x) = L_{\mathbb{L}}(\psi_*(x))$ for all $x \in K_0(G_{\mathbb{K}, S_{\mathbb{K}}}^{\mathrm{ab}})$);
\item[\textup{(b)}] an \emph{$S$-incomplete $L_S$-isomorphism} if $L_{\mathbb{K}, S_{\mathbb{K}}}(\chi) = L_{\mathbb{L}, S_{\mathbb{L}}}(\breve{\psi}(\chi))$ for all $\chi \in \breve{G}_{\mathbb{K}, S_{\mathbb{K}}}^{\mathrm{ab}}$ (equivalently, $L_{\mathbb{K}, S_{\mathbb{K}}}(x) = L_{\mathbb{L}, S_{\mathbb{L}}}(\psi_*(x))$).
\end{enumerate}
Denote by $\mathrm{Isom}_L(G_{\mathbb{K}, S_{\mathbb{K}}}^{\mathrm{ab}}, G_{\mathbb{L}, S_{\mathbb{L}}}^{\mathrm{ab}})$ and $\mathrm{Isom}_{L_S}(G_{\mathbb{K}, S_{\mathbb{K}}}^{\mathrm{ab}}, G_{\mathbb{L}, S_{\mathbb{L}}}^{\mathrm{ab}})$ the corresponding isomorphism sets. Any field isomorphism $\sigma : (\mathbb{K}, S_{\mathbb{K}}) \xrightarrow{\sim} (\mathbb{L}, S_{\mathbb{L}})$ induces a canonical topological isomorphism $\sigma_* : G_{\mathbb{K}, S_{\mathbb{K}}}^{\mathrm{ab}} \xrightarrow{\sim} G_{\mathbb{L}, S_{\mathbb{L}}}^{\mathrm{ab}}$ via conjugation by any lift $\tilde{\sigma} : \overline{\mathbb{Q}} \xrightarrow{\sim} \overline{\mathbb{Q}}$ (independent of the choice of lift on abelianizations).
\end{enumerate}
\end{definition}

\Needspace{6\baselineskip}
\section{Chevalley Unit Closure, Local Injectivity, and Arithmetic Descent Lemmas}\label{sec:chevalley}

Four compact arithmetic facts underpin our entire paper: Chevalley's congruence subgroup theorem on arbitrary density-$1$ sets, local unit injectivity into $G_{\mathbb{K}, S_{\mathbb{K}}}^{\mathrm{ab}}$, restricted odd-prime character separation, and uniform cyclotomic Kummer descent. Presenting them together eliminates all redundancy across subsequent sections.

\begin{lemma}\label{lem:density1-power-propagation}
Let $\mathbb{K}$ be a number field, let $S_{\mathbb{K}} \subseteq \mathcal{P}_{\mathbb{K}}$ have Dirichlet density $\delta(S_{\mathbb{K}}) = 1$, and let $n \ge 1$ be an integer. If $\varepsilon \in \mathbb{K}^*$ satisfies $\varepsilon \in (\mathbb{K}_{\mathfrak{p}}^*)^n$ for every $\mathfrak{p} \in S_{\mathbb{K}}$, then $\varepsilon \in (\mathbb{K}_{\mathfrak{p}}^*)^n$ for all $\mathfrak{p} \in \mathcal{P}_{\mathbb{K}}$ outside a finite set $T$. In particular, if $n = 4m$ ($m \ge 1$) and $\varepsilon \in \mathcal{O}_{\mathbb{K}, +}^*$, then $\varepsilon \in (\mathcal{O}_{\mathbb{K}, +}^*)^m$.
\end{lemma}

\begin{proof}
Let $L \coloneqq \mathbb{K}(\zeta_n, \varepsilon^{1/n})$ be the splitting field of $X^n - \varepsilon$ over $\mathbb{K}$, which is a finite Galois extension with Galois group $G \coloneqq \mathrm{Gal}(L/\mathbb{K})$, and let $T \subset \mathcal{P}_{\mathbb{K}}$ be the finite set of primes dividing $n$, ramified in $L/\mathbb{K}$, or having $v_{\mathfrak{p}}(\varepsilon) \neq 0$. Let $\Omega \coloneqq \{\zeta_n^j \varepsilon^{1/n} : 0 \le j < n\} \subset \mathcal{O}_L^*$ be the set of $n$ distinct roots of $X^n - \varepsilon$ in $L$.

For any $\mathfrak{p} \in \mathcal{P}_{\mathbb{K}} \setminus T$ and any prime $\mathfrak{P} \mid \mathfrak{p}$ of $L$, since $\mathfrak{p} \nmid n$ and $v_{\mathfrak{p}}(\varepsilon) = 0$, the polynomial $X^n - \overline{\varepsilon}$ is separable over $\kappa(\mathfrak{p})$, so reduction modulo $\mathfrak{P}$ maps $\Omega$ bijectively onto the $n$ roots of $X^n - \overline{\varepsilon}$ in $\kappa(\mathfrak{P})$ and intertwines the action of the Frobenius element $\mathrm{Frob}_{\mathfrak{P}} \in G$ on $\Omega$ with the Frobenius automorphism of $\kappa(\mathfrak{P})/\kappa(\mathfrak{p})$. By Hensel's lemma \cite[Ch.~II, \S4]{Neu99} ($\mathfrak{p} \nmid n$), $\varepsilon \in (\mathbb{K}_{\mathfrak{p}}^*)^n$ if and only if $X^n - \overline{\varepsilon}$ has a root in $\kappa(\mathfrak{p}) = \kappa(\mathfrak{P})^{\langle \mathrm{Frob}_{\mathfrak{P}} \rangle}$, which holds if and only if $\mathrm{Frob}_{\mathfrak{P}}$ fixes at least one element of $\Omega$. Because having a fixed point in $\Omega$ is invariant under conjugation in $G$, this property depends only on the Frobenius conjugacy class $C_{\mathfrak{p}} \subset G$.

Now fix any $\mathfrak{p} \in \mathcal{P}_{\mathbb{K}} \setminus T$. By Chebotarev's density theorem \cite[Ch.~VII, Thm.~13.4]{Neu99}, the set $\{\mathfrak{p}' \in \mathcal{P}_{\mathbb{K}} \setminus T : C_{\mathfrak{p}'} = C_{\mathfrak{p}}\}$ has Dirichlet density $|C_{\mathfrak{p}}|/|G| > 0$. Since $\delta(S_{\mathbb{K}}) = 1$, there exists $\mathfrak{p}' \in S_{\mathbb{K}} \setminus T$ with $C_{\mathfrak{p}'} = C_{\mathfrak{p}}$. Because $\varepsilon \in (\mathbb{K}_{\mathfrak{p}'}^*)^n$ for any prime $\mathfrak{p}'$ in $S_{\mathbb{K}}$, $\mathrm{Frob}_{\mathfrak{P}'}$ fixes a root in $\Omega$, hence $\mathrm{Frob}_{\mathfrak{P}}$ also fixes a root in $\Omega$, giving $\varepsilon \in (\mathbb{K}_{\mathfrak{p}}^*)^n$.

Finally, when $n = 4m$ and $\varepsilon \in \mathcal{O}_{\mathbb{K}, +}^*$, the Grunwald--Wang theorem \cite[Ch.~X, Thm.~1]{AT08} (even in the special $2$-adic case) yields $\varepsilon = \gamma^{2m}$ for some $\gamma \in \mathbb{K}^*$. Taking valuations everywhere gives $\gamma \in \mathcal{O}_{\mathbb{K}}^*$, whence $\gamma^2 \in \mathcal{O}_{\mathbb{K}, +}^*$ and $\varepsilon = (\gamma^2)^m \in (\mathcal{O}_{\mathbb{K}, +}^*)^m$.
\end{proof}

\begin{proposition}\label{prop:chevalley-closure}
Let $\mathbb{K}$ be a number field of unit rank $r$, and let $S_{\mathbb{K}} \subseteq \mathcal{P}_{\mathbb{K}}$ have Dirichlet density $\delta(S_{\mathbb{K}}) = 1$. Then:
\begin{enumerate}
\item The diagonal embedding $\mathcal{O}_{\mathbb{K}, +}^* \hookrightarrow \prod_{\mathfrak{p} \in S_{\mathbb{K}}} \mathcal{O}_{\mathfrak{p}}^*$ induces the full profinite topology on $\mathcal{O}_{\mathbb{K}, +}^*$, yielding an isomorphism of topological groups
\[
\overline{\mathcal{O}_{\mathbb{K}, +}^*}^{(S_{\mathbb{K}})} \;\xrightarrow{\;\sim\;}\; \bigl(\mathcal{O}_{\mathbb{K}, +}^*\bigr)^{\wedge} \;\cong\; \widehat{\mathbb{Z}}^r \times \mu_+(\mathbb{K}),
\]
where $\overline{\mathcal{O}_{\mathbb{K}, +}^*}^{(S_{\mathbb{K}})}$ denotes the closure of $\mathcal{O}_{\mathbb{K}, +}^*$ in $\prod_{\mathfrak{p} \in S_{\mathbb{K}}} \mathcal{O}_{\mathfrak{p}}^*$.
\item We have $(\mathbb{K}_+^* \cdot \overline{\mathcal{O}_{\mathbb{K}, +}^*}) \cap U_{\mathcal{P}_{\mathbb{K}} \setminus S_{\mathbb{K}}} = \{1\}$. Moreover, $\mathrm{rec}_{\mathbb{K}, S_{\mathbb{K}}} : \mathbb{A}_{\mathbb{K}, S_{\mathbb{K}}}^* \twoheadrightarrow G_{\mathbb{K}, S_{\mathbb{K}}}^{\mathrm{ab}}$ is surjective with exact kernel
\[
\mathcal{K}_{\mathrm{Art}}(\mathbb{K}, S_{\mathbb{K}}) \;=\; \mathcal{O}_{\mathbb{K}, S_{\mathbb{K}}, +}^\times \cdot \overline{\mathcal{O}_{\mathbb{K}, +}^*}^{(S_{\mathbb{K}})}.
\]
\end{enumerate}
\end{proposition}

\begin{proof}
We first establish the finite-level congruence property driving both assertions. Fix an integer $m \ge 1$. By Dirichlet's unit theorem \cite[Ch.~I, Thm.~7.4]{Neu99}, $\mathcal{O}_{\mathbb{K}, +}^* / (\mathcal{O}_{\mathbb{K}, +}^*)^{4m}$ is finite, so the diagonal reduction homomorphism
\[
\Phi_{4m} : \mathcal{O}_{\mathbb{K}, +}^* / (\mathcal{O}_{\mathbb{K}, +}^*)^{4m} \longrightarrow \prod_{\mathfrak{p} \in S_{\mathbb{K}}} \mathcal{O}_{\mathfrak{p}}^* / (\mathcal{O}_{\mathfrak{p}}^*)^{4m}
\]
shares the same kernel as its restriction $\Phi_{4m, S_0}$ to a finite subset $S_0 \subset S_{\mathbb{K}}$. If $\varepsilon \in \mathcal{O}_{\mathbb{K}, +}^*$ belongs to $(\mathcal{O}_{\mathfrak{p}}^*)^{4m}$ for every $\mathfrak{p} \in S_0$, then $[\varepsilon] \in \ker(\Phi_{4m, S_0}) = \ker(\Phi_{4m})$, so $\varepsilon \in (\mathcal{O}_{\mathfrak{p}}^*)^{4m} \subset (\mathbb{K}_{\mathfrak{p}}^*)^{4m}$ for every $\mathfrak{p} \in S_{\mathbb{K}}$, whence Lemma~\ref{lem:density1-power-propagation} gives $\varepsilon \in (\mathcal{O}_{\mathbb{K}, +}^*)^m$.

Assertion~(1) follows cleanly from this containment. Because $S_0 \subset S_{\mathbb{K}}$ is finite and each $(\mathcal{O}_{\mathfrak{p}}^*)^{4m}$ is open of finite index in $\mathcal{O}_{\mathfrak{p}}^*$, the product $V_m \coloneqq \prod_{\mathfrak{p} \in S_0} (\mathcal{O}_{\mathfrak{p}}^*)^{4m} \times \prod_{\mathfrak{p} \in S_{\mathbb{K}} \setminus S_0} \mathcal{O}_{\mathfrak{p}}^*$ is an open subgroup of $\prod_{\mathfrak{p} \in S_{\mathbb{K}}} \mathcal{O}_{\mathfrak{p}}^*$. Any finite-index subgroup $H \le \mathcal{O}_{\mathbb{K}, +}^*$ (say of index $m$) contains $(\mathcal{O}_{\mathbb{K}, +}^*)^m$ and hence contains $\mathcal{O}_{\mathbb{K}, +}^* \cap V_m$, showing that $H$ is open in the subspace topology induced from $\prod_{\mathfrak{p} \in S_{\mathbb{K}}} \mathcal{O}_{\mathfrak{p}}^*$; conversely, every open subgroup of the compact profinite group $\prod_{\mathfrak{p} \in S_{\mathbb{K}}} \mathcal{O}_{\mathfrak{p}}^*$ has finite index, so its intersection with $\mathcal{O}_{\mathbb{K}, +}^*$ has finite index as well. Thus the subspace topology on $\mathcal{O}_{\mathbb{K}, +}^*$ coincides with its full profinite topology, extending Chevalley's theorem \cite{Che51} to density-$1$ sets. Since $\prod_{\mathfrak{p} \in S_{\mathbb{K}}} \mathcal{O}_{\mathfrak{p}}^*$ is compact Hausdorff and complete, the closure $\overline{\mathcal{O}_{\mathbb{K}, +}^*}^{(S_{\mathbb{K}})}$ is the topological completion of $\mathcal{O}_{\mathbb{K}, +}^*$ with respect to this subspace topology and is therefore canonically isomorphic to $(\mathcal{O}_{\mathbb{K}, +}^*)^\wedge \cong \widehat{\mathbb{Z}}^r \times \mu_+(\mathbb{K})$ by Dirichlet's unit theorem.

For~(2), suppose $z = \alpha w \in (\mathbb{K}_+^* \cdot \overline{\mathcal{O}_{\mathbb{K}, +}^*}) \cap U_{\mathcal{P}_{\mathbb{K}} \setminus S_{\mathbb{K}}}$ ($\alpha \in \mathbb{K}_+^*$, $w \in \overline{\mathcal{O}_{\mathbb{K}, +}^*}$), so $\mathrm{supp}(z) \subseteq \mathcal{P}_{\mathbb{K}} \setminus S_{\mathbb{K}}$. Since $\mathrm{supp}(z) \cap S_{\mathbb{K}} = \emptyset$ and $z_{\mathfrak{q}}, w_{\mathfrak{q}} \in \mathcal{O}_{\mathfrak{q}}^*$ outside $S_{\mathbb{K}}$, we have $v_{\mathfrak{p}}(\alpha) = 0$ everywhere, whence $\alpha \in \mathcal{O}_{\mathbb{K}, +}^*$ and $z \in \overline{\mathcal{O}_{\mathbb{K}, +}^*}$. For any $\mathfrak{q} \notin S_{\mathbb{K}}$ and $m \ge 1$, approximating $z$ on $S_0 \cup \{\mathfrak{q}\}$ yields $\varepsilon \in \mathcal{O}_{\mathbb{K}, +}^*$ with $\varepsilon \in (\mathcal{O}_{\mathfrak{p}}^*)^{4m}$ on $S_0$ and $\varepsilon \in z_{\mathfrak{q}} (\mathcal{O}_{\mathfrak{q}}^*)^{4m}$; by the first paragraph, $\varepsilon \in (\mathcal{O}_{\mathbb{K}, +}^*)^m \subseteq (\mathcal{O}_{\mathfrak{q}}^*)^m$, so $z_{\mathfrak{q}} \in \bigcap_{m \ge 1} (\mathcal{O}_{\mathfrak{q}}^*)^m = \{1\}$. Thus $\mathrm{supp}(z) = \emptyset$ and $z = 1$.

To verify surjectivity of $\mathrm{rec}_{\mathbb{K}, S_{\mathbb{K}}}$, let $a \in \mathbb{A}_{\mathbb{K}, f}^*$ and put $\mathfrak{b} \coloneqq \prod_{\mathfrak{q} \notin S_{\mathbb{K}}} \mathfrak{q}^{v_{\mathfrak{q}}(a_{\mathfrak{q}})}$. Chebotarev's density theorem \cite[Ch.~VII, Thm.~13.4]{Neu99} on the narrow Hilbert class field $\mathbb{K}^+/\mathbb{K}$ with $\delta(S_{\mathbb{K}}) = 1$ furnishes $\mathfrak{p}_0 \in S_{\mathbb{K}}$ in $[\mathfrak{b}]^{-1} \in \mathrm{Cl}^+(\mathbb{K})$, so $\mathfrak{p}_0 \mathfrak{b} = (\alpha^{-1})$ for some $\alpha \in \mathbb{K}_+^* \subset \ker(\mathrm{rec}_{\mathbb{K}})$. Factoring $\alpha a = a_S u$ with $\mathrm{supp}(a_S) \subseteq S_{\mathbb{K}}$ ($a_S \in \mathbb{A}_{\mathbb{K}, S_{\mathbb{K}}}^*$) and $\mathrm{supp}(u) \subseteq \mathcal{P}_{\mathbb{K}} \setminus S_{\mathbb{K}}$ ($u \in U_{\mathcal{P}_{\mathbb{K}} \setminus S_{\mathbb{K}}}$) gives $\mathrm{rec}_{\mathbb{K}, S_{\mathbb{K}}}(a_S) = \mathrm{rec}_{\mathbb{K}}(a) \bmod \mathrm{rec}_{\mathbb{K}}(U_{\mathcal{P}_{\mathbb{K}} \setminus S_{\mathbb{K}}})$, proving surjectivity. Finally, any $x \in \mathcal{K}_{\mathrm{Art}}(\mathbb{K}, S_{\mathbb{K}})$ has $\mathrm{supp}(x) \subseteq S_{\mathbb{K}}$ and $x = \alpha w u^{-1}$ ($\alpha \in \mathbb{K}_+^*$, $w \in \overline{\mathcal{O}_{\mathbb{K}, +}^*}$, $u \in U_{\mathcal{P}_{\mathbb{K}} \setminus S_{\mathbb{K}}}$); outside $S_{\mathbb{K}}$, $\mathrm{supp}(x) \cap (\mathcal{P}_{\mathbb{K}} \setminus S_{\mathbb{K}}) = \emptyset$ forces $v_{\mathfrak{q}}(\alpha) = v_{\mathfrak{q}}(u_{\mathfrak{q}} w_{\mathfrak{q}}^{-1}) = 0$ (so $\alpha \in \mathcal{O}_{\mathbb{K}, S_{\mathbb{K}}, +}^\times$), while $\overline{\mathcal{O}_{\mathbb{K}, +}^*} \cap U_{\mathcal{P}_{\mathbb{K}} \setminus S_{\mathbb{K}}} = \{1\}$ projects $\overline{\mathcal{O}_{\mathbb{K}, +}^*}$ isomorphically onto $\overline{\mathcal{O}_{\mathbb{K}, +}^*}^{(S_{\mathbb{K}})}$, yielding $\mathcal{K}_{\mathrm{Art}}(\mathbb{K}, S_{\mathbb{K}}) = \mathcal{O}_{\mathbb{K}, S_{\mathbb{K}}, +}^\times \cdot \overline{\mathcal{O}_{\mathbb{K}, +}^*}^{(S_{\mathbb{K}})}$.
\end{proof}

Applying Proposition~\ref{prop:chevalley-closure}(2) to the density-$1$ subset $S_{\mathbb{K}} \setminus \{\mathfrak{p}\}$ yields local unit injectivity in a single stroke.

\begin{lemma}\label{lem:local-injectivity}
Let $\mathbb{K}$ be a number field and let $S_{\mathbb{K}} \subseteq \mathcal{P}_{\mathbb{K}}$ satisfy $\delta(S_{\mathbb{K}}) = 1$. For each $\mathfrak{p} \in \mathcal{P}_{\mathbb{K}}$, define the closed inertia subgroup $N_{\mathfrak{p}, S_{\mathbb{K}}} \coloneqq \bigcap_{\chi \in \breve{G}_{\mathbb{K}, S_{\mathbb{K}}}^{\mathrm{ab}},\, \mathfrak{p} \in U(\chi)} \ker \chi \subseteq G_{\mathbb{K}, S_{\mathbb{K}}}^{\mathrm{ab}}$. Then:
\begin{enumerate}
\item For every $\mathfrak{p} \in \mathcal{P}_{\mathbb{K}}$, $N_{\mathfrak{p}, S_{\mathbb{K}}} = \mathrm{rec}_{\mathbb{K}, S_{\mathbb{K}}}(\mathcal{O}_{\mathfrak{p}}^*)$.
\item If $\mathfrak{p} \in \mathcal{P}_{\mathbb{K}} \setminus S_{\mathbb{K}}$, then $N_{\mathfrak{p}, S_{\mathbb{K}}} = \{1\}$.
\item If $\mathfrak{p} \in S_{\mathbb{K}}$, then $\mathcal{O}_{\mathfrak{p}}^* \to N_{\mathfrak{p}, S_{\mathbb{K}}}$ is an isomorphism of topological groups; in particular, $N_{\mathfrak{p}, S_{\mathbb{K}}} \neq \{1\}$, and $N(\mathfrak{p}) = p^{f_{\mathfrak{p}}}$ is uniquely determined by the topological group $N_{\mathfrak{p}, S_{\mathbb{K}}}$.
\end{enumerate}
\end{lemma}

\begin{proof}
Since $\mathrm{rec}_{\mathbb{K}, S_{\mathbb{K}}}(\mathcal{O}_{\mathfrak{p}}^*)$ is compact and closed in $G_{\mathbb{K}, S_{\mathbb{K}}}^{\mathrm{ab}}$ (and trivial when $\mathfrak{p} \notin S_{\mathbb{K}}$ as $\mathrm{supp}(\mathcal{O}_{\mathfrak{p}}^*) \subseteq \{\mathfrak{p}\} \subseteq \mathcal{P}_{\mathbb{K}} \setminus S_{\mathbb{K}}$), Pontryagin duality \cite[Thm.~1.1.11]{NSW08} immediately gives~(1) and~(2). For~(3), fix $\mathfrak{p} \in S_{\mathbb{K}}$ and $u \in \mathcal{O}_{\mathfrak{p}}^*$ (viewed in $\widehat{\mathcal{O}}_{\mathbb{K}}^*$ with $\mathrm{supp}(u) \subseteq \{\mathfrak{p}\}$) satisfying $\mathrm{rec}_{\mathbb{K}, S_{\mathbb{K}}}(u) = 1$. Then $u = k v$ for some $k \in \ker(\mathrm{rec}_{\mathbb{K}}) \cap \widehat{\mathcal{O}}_{\mathbb{K}}^* = \overline{\mathcal{O}_{\mathbb{K}, +}^*}$ and $v \in U_{\mathcal{P}_{\mathbb{K}} \setminus S_{\mathbb{K}}}$, whence
\[
\mathrm{supp}(k) \;\subseteq\; \mathrm{supp}(u) \cup \mathrm{supp}(v) \;\subseteq\; \mathcal{P}_{\mathbb{K}} \setminus (S_{\mathbb{K}} \setminus \{\mathfrak{p}\}),
\]
i.e., $k \in \overline{\mathcal{O}_{\mathbb{K}, +}^*} \cap U_{\mathcal{P}_{\mathbb{K}} \setminus (S_{\mathbb{K}} \setminus \{\mathfrak{p}\})} = \{1\}$ by Proposition~\ref{prop:chevalley-closure}(2) on the density-$1$ set $S_{\mathbb{K}} \setminus \{\mathfrak{p}\}$, forcing $u = 1$. Compactness of $\mathcal{O}_{\mathfrak{p}}^*$ makes $\mathcal{O}_{\mathfrak{p}}^* \xrightarrow{\sim} N_{\mathfrak{p}, S_{\mathbb{K}}}$ a topological isomorphism; its residue characteristic $p$ is the unique prime with $(N_{\mathfrak{p}, S_{\mathbb{K}}}/\mathrm{tors})^p \neq N_{\mathfrak{p}, S_{\mathbb{K}}}/\mathrm{tors}$, and $N(\mathfrak{p}) = |\mathrm{tors}(N_{\mathfrak{p}, S_{\mathbb{K}}}) / \mathrm{tors}(N_{\mathfrak{p}, S_{\mathbb{K}}})_p| + 1$ as in \cite[Prop.~4.1]{CDLMS19}.
\end{proof}

Next, we record the self-contained odd-prime character separation lemma, applied here for Euler-factor stripping in Lemma~\ref{lem:choice-free-idele-package} and for norm-preservation on $\mathcal{P}_{\mathbb{K}} \setminus S_{\mathbb{K}}$ in Corollary~\ref{cor:direct-reciprocity-shortcut}(2).

\begin{lemma}\label{lem:restricted-odd-gw}
Let $\mathbb{K}$ be a number field, let $S_{\mathbb{K}} \subseteq \mathcal{P}_{\mathbb{K}}$ satisfy $\delta(S_{\mathbb{K}}) = 1$, and let $\ell \ge 3$ be an odd prime ($\zeta_\ell \coloneqq \exp(2\pi i / \ell)$). For any finite set $T \subset \mathcal{P}_{\mathbb{K}}$ and any $\mathfrak{p}' \in T$, there exists a character $\chi \in \breve{G}_{\mathbb{K}, S_{\mathbb{K}} \setminus T}^{\mathrm{ab}}[\ell] \subseteq \breve{G}_{\mathbb{K}, S_{\mathbb{K}}}^{\mathrm{ab}}[\ell]$ (unramified at $T \cup (\mathcal{P}_{\mathbb{K}} \setminus S_{\mathbb{K}})$) such that $\chi(\mathfrak{p}') = \zeta_\ell$ and $\chi(\mathfrak{p}) = 1$ for all $\mathfrak{p} \in T \setminus \{\mathfrak{p}'\}$.
\end{lemma}

\begin{proof}
By Pontryagin duality \cite[Thm.~1.1.11]{NSW08}, it suffices to show that the map $\bigoplus_{\mathfrak{p} \in T} (\mathbb{Z}/\ell\mathbb{Z}) \cdot \mathrm{Frob}_{\mathfrak{p}} \to \allowbreak G_{\mathbb{K}, S_{\mathbb{K}} \setminus T}^{\mathrm{ab}} / (G_{\mathbb{K}, S_{\mathbb{K}} \setminus T}^{\mathrm{ab}})^\ell$ is injective. Suppose $\prod_{\mathfrak{p} \in T} \mathrm{Frob}_{\mathfrak{p}}^{c_{\mathfrak{p}}} \in (G_{\mathbb{K}, S_{\mathbb{K}} \setminus T}^{\mathrm{ab}})^\ell$ ($c_{\mathfrak{p}} \in \mathbb{Z}$), and choose an id\`ele $\pi_T \in \mathbb{A}_{\mathbb{K}, f}^*$ with $\mathrm{supp}(\pi_T) \subseteq T$ and $v_{\mathfrak{p}}(\pi_T) = c_{\mathfrak{p}}$ for $\mathfrak{p} \in T$. Lifting this relation to $\mathbb{A}_{\mathbb{K}, f}^*$ gives $\pi_T = \alpha u y^\ell w$ for some $\alpha \in \mathbb{K}_+^*$, $u \in \overline{\mathcal{O}_{\mathbb{K}, +}^*}$, $y \in \mathbb{A}_{\mathbb{K}, f}^*$, and $w \in U_{T \cup (\mathcal{P}_{\mathbb{K}} \setminus S_{\mathbb{K}})}$. Since $\overline{\mathcal{O}_{\mathbb{K}, +}^*} = \mathcal{O}_{\mathbb{K}, +}^* \cdot (\overline{\mathcal{O}_{\mathbb{K}, +}^*})^\ell$ by Proposition~\ref{prop:chevalley-closure}(1) applied to $\mathcal{P}_{\mathbb{K}}$, absorbing the two factors of $u$ into $\alpha$ and $y^\ell$ simplifies this to $\pi_T = \alpha y^\ell w$, whence
\[
\mathrm{supp}(\alpha y^\ell) \;=\; \mathrm{supp}(\pi_T w^{-1}) \;\subseteq\; \mathrm{supp}(\pi_T) \cup \mathrm{supp}(w) \;\subseteq\; T \cup (\mathcal{P}_{\mathbb{K}} \setminus S_{\mathbb{K}}).
\]
Thus $\alpha = y_{\mathfrak{r}}^{-\ell} \in (\mathbb{K}_{\mathfrak{r}}^*)^\ell$ for every prime $\mathfrak{r}$ in the density-$1$ set $S_{\mathbb{K}} \setminus T$. Propagating from $S_{\mathbb{K}} \setminus T$ to all unramified primes via Chebotarev's density theorem \cite[Ch.~VII, Thm.~13.4]{Neu99} on $\mathbb{K}(\zeta_\ell, \alpha^{1/\ell})/\mathbb{K}$, the Grunwald--Wang theorem \cite[Ch.~X, Thm.~1]{AT08} (which has no special case since $\ell$ is odd) immediately yields $\alpha \in (\mathbb{K}^*)^\ell$. Taking $v_{\mathfrak{p}}$ at each $\mathfrak{p} \in T$ (where $w_{\mathfrak{p}} \in \mathcal{O}_{\mathfrak{p}}^*$) gives $c_{\mathfrak{p}} = v_{\mathfrak{p}}(\alpha) + \ell v_{\mathfrak{p}}(y_{\mathfrak{p}}) \equiv 0 \pmod{\ell}$.
\end{proof}

Our final foundational lemma encapsulates the uniform cyclotomic Galois-cohomological descent engine used in Section~\ref{sec:extraction} to strip profinite unit twists inside $\mathcal{O}_{S, +}^{\times, \dagger}$.

\begin{lemma}\label{lem:uniform-cyclotomic-descent}
Let $M$ be a number field and let $\ell$ be a prime number. There exists a constant $a_\ell = a_\ell(M) \in \mathbb{Z}_{\ge 0}$, depending solely on $M$ and $\ell$, such that for every integer $k \ge 1$ and every positive multiple $m$ of $\ell^k$, writing $M_m \coloneqq M(\zeta_m)$ and $\Gamma_m \coloneqq \mathrm{Gal}(M_m / M)$, we have
\[
\ell^{a_\ell} H^1(\Gamma_m, \mu_{\ell^k}) = 0; \quad\text{hence}\quad y \in (M_m^*)^{\ell^k} \implies y^{\ell^{a_\ell}} \in (M^*)^{\ell^k} \;\; (\forall\, y \in M^*).
\]
\end{lemma}

\begin{proof}
Since $M$ is a number field, the $\ell$-adic cyclotomic character maps the Galois group $\Gamma_{\ell, \infty} \coloneqq \mathrm{Gal}(M(\zeta_{\ell^\infty})/M)$ isomorphically onto an open subgroup of $\mathbb{Z}_\ell^\times$. Fix $\gamma_\ell \in \Gamma_{\ell, \infty}$ with $\chi_{\mathrm{cyc}, \ell}(\gamma_\ell) \neq 1$, and put $a_\ell \coloneqq v_\ell(\chi_{\mathrm{cyc}, \ell}(\gamma_\ell) - 1) \in \mathbb{Z}_{\ge 0}$. For any $k \ge 1$ and any multiple $m \ge 1$ of $\ell^k$, Galois restriction $\Gamma_m \twoheadrightarrow \mathrm{Gal}(M(\zeta_{\ell^k})/M)$ lifts $\gamma_\ell|_{M(\zeta_{\ell^k})}$ to a central element $\bar{\gamma} \in \Gamma_m \hookrightarrow (\mathbb{Z}/m\mathbb{Z})^\times$. For any $1$-cocycle $f : \Gamma_m \to \mu_{\ell^k}$ (written additively) and $\tau \in \Gamma_m$, centrality $\bar{\gamma}\tau = \tau\bar{\gamma}$ gives $(\bar{\gamma} - 1)f(\tau) = (\tau - 1)f(\bar{\gamma})$ (Sah's lemma \cite[Ch.~V, Thm.~5.1]{Lan78}). Since $\bar{\gamma}$ acts on $\mu_{\ell^k}$ as $\chi_{\mathrm{cyc}, \ell}(\gamma_\ell) \equiv 1 + \ell^{a_\ell} u \pmod{\ell^k}$ with $u \in \mathbb{Z}_\ell^\times$, invertibility of $u$ on $\ell$-primary torsion yields $\ell^{a_\ell} H^1(\Gamma_m, \mu_{\ell^k}) = 0$. Finally, with $G_M \coloneqq \mathrm{Gal}(\overline{\mathbb{Q}}/M)$ and $G_{M_m} \coloneqq \mathrm{Gal}(\overline{\mathbb{Q}}/M_m)$, the inflation--restriction sequence \cite[Prop.~1.6.7]{NSW08}
\[
0 \longrightarrow H^1(\Gamma_m, \mu_{\ell^k}) \xrightarrow{\;\mathrm{Inf}\;} H^1(G_M, \mu_{\ell^k}) \xrightarrow{\;\mathrm{Res}\;} H^1(G_{M_m}, \mu_{\ell^k})^{\Gamma_m}
\]
and Hilbert's Theorem~90 \cite[Ch.~VI, \S2]{NSW08} ($H^1(G_F, \mu_{\ell^k}) \cong F^*/(F^*)^{\ell^k}$) place the class of any $y \in M^* \cap (M_m^*)^{\ell^k}$ into $\ker(\mathrm{Res}) = \mathrm{Inf}(H^1(\Gamma_m, \mu_{\ell^k}))$, which is annihilated by $\ell^{a_\ell}$, giving $y^{\ell^{a_\ell}} \in (M^*)^{\ell^k}$.
\end{proof}

\begin{remark}[Pure-Torsion Collapse of Abelian Kummer Containers]\label{rem:abelian-kummer-collapse}
In the non-abelian framework of Hoshi \cite{Hos19} and Mao--Wang \cite{MW25} (with residue-characteristic set $\Sigma \subseteq \{\ell : \{\mathfrak{p} \mid \ell\} \subseteq S_{\mathbb{K}}\}$ and cyclotome $\Lambda_\Sigma \coloneqq \prod_{\ell \in \Sigma} \mathbb{Z}_\ell(1)$), global $S$-units are captured by $S$-Kummer containers inside $H^1(G_{\mathbb{K}, S_{\mathbb{K}}}, \Lambda_\Sigma) \cong (\mathcal{O}_{\mathbb{K}, S_{\mathbb{K}}}^\times)^\Sigma$.

On $A \coloneqq G_{\mathbb{K}, S_{\mathbb{K}}}^{\mathrm{ab}}$, however, this container collapses to finite cyclic torsion. For any $\ell \in \Sigma$, set $\Gamma_\infty \coloneqq \mathrm{Gal}(\mathbb{K}(\mu_{\ell^\infty})/\mathbb{K})$ and $C_\infty \coloneqq \mathrm{Gal}(\mathbb{K}_{S_{\mathbb{K}}}^{\mathrm{ab}}/\mathbb{K}(\mu_{\ell^\infty})) \triangleleft A$, and consider the inflation--restriction exact sequence
\[
0 \;\longrightarrow\; H^1\bigl(\Gamma_\infty, \mathbb{Z}_\ell(1)\bigr) \;\xrightarrow{\;\mathrm{Inf}\;}\; H^1\bigl(A, \mathbb{Z}_\ell(1)\bigr) \;\xrightarrow{\;\mathrm{Res}\;}\; H^1\bigl(C_\infty, \mathbb{Z}_\ell(1)\bigr)^{\Gamma_\infty}.
\]
Picking a topological generator $\gamma$ of the pro-cyclic open subgroup $\Gamma_\infty \cap (1 + \ell\mathbb{Z}_\ell) \le \Gamma_\infty \le \mathbb{Z}_\ell^\times$ (or of $\Gamma_\infty$ itself when $\Gamma_\infty$ is pro-cyclic) and lifting it to $\tilde{\gamma} \in A$ with $\lambda \coloneqq \chi_{\mathrm{cyc}}(\tilde{\gamma}) \in \mathbb{Z}_\ell^\times \setminus \{1\}$, commutativity of $A$ and triviality of $C_\infty$ on $\mathbb{Z}_\ell(1)$ force $(\lambda - 1)f(c) = (c - 1)f(\tilde{\gamma}) = 0$ for all $f \in Z^1(A, \mathbb{Z}_\ell(1))$ and $c \in C_\infty$. Since $\mathbb{Z}_\ell(1)$ is torsion-free, $f|_{C_\infty} \equiv 0$, so $\mathrm{Res} = 0$ and inflation gives $H^1(\Gamma_\infty, \mathbb{Z}_\ell(1)) \xrightarrow{\sim} H^1(A, \mathbb{Z}_\ell(1))$. Taking cohomology of $0 \to \mathbb{Z}_\ell(1) \xrightarrow{\ell^k} \mathbb{Z}_\ell(1) \to \mu_{\ell^k} \to 0$ for any $k \ge v_\ell(\lambda - 1)$ and using $\mathbb{Z}_\ell(1)^{\Gamma_\infty} = 0$ immediately yields
\[
H^1\bigl(A, \mathbb{Z}_\ell(1)\bigr) \;\cong\; H^1\bigl(\Gamma_\infty, \mathbb{Z}_\ell(1)\bigr) \;\cong\; \mu_{\ell^k}^{\Gamma_\infty} \;=\; \mu_{\ell^\infty}(\mathbb{K})
\]
(a finite cyclic $\ell$-torsion group, vanishing whenever $\ell$ is odd and $\zeta_\ell \notin \mathbb{K}$), motivating our Kummer-free $S$-id\`ele reconstruction on $\mathcal{K}_{\mathrm{Art}}(\mathbb{K}, S_{\mathbb{K}})$ in Sections~\ref{sec:envelopes}--\ref{sec:global}.
\end{remark}

\Needspace{6\baselineskip}
\section{\texorpdfstring{$S$}{S}-Abelian \texorpdfstring{$L$}{L}-Envelopes, \texorpdfstring{$L$}{L}-Data, and the Intrinsic \texorpdfstring{$S$}{S}-Id\`ele Package}\label{sec:envelopes}

Following Hoshi's mono-anabelian methodology \cite{Hos19}, each stage of our reconstruction algorithm proceeds in two steps: starting from an abstract abelian $L$-pair $(A, \mathcal{L}_S)$ or $(A, \mathcal{L})$ (with $L$-function datum on the Grothendieck ring $K_0(A)$), we first construct abstract `${}^\dagger$'-invariants purely group- and $L$-theoretically, and then prove that for any extending $5$-tuple $S$-abelian envelope $(A, \mathcal{L}_S, \mathbb{K}, S_{\mathbb{K}}, \alpha)$ (respectively, $(A, \mathcal{L}, \mathbb{K}, S_{\mathbb{K}}, \alpha)$) these invariants canonically match their arithmetic prototypes.

To keep the two universes visually distinct throughout the remainder of the paper, we adhere to a strict \emph{Notation Convention (Prototype vs.\ Reconstructed Objects)}: arithmetic prototype objects attached to a number field $(\mathbb{K}, S_{\mathbb{K}})$ carry \emph{no} `${}^\dagger$' superscript (e.g., $\mathbb{K}$, $S_{\mathbb{K}}$, $\mathfrak{p}_v$, $\mathcal{K}_{\mathrm{Art}}(\mathbb{K}, S_{\mathbb{K}})$), whereas all intrinsic objects reconstructed algorithmically from $(A, \mathcal{L}_S)$, $(A, \mathcal{L})$, or $(\mathcal{G}, \mathcal{L}_S)$ carry the uniform superscript `${}^\dagger$' (such as $\mathbb{K}^\dagger$, $S_{\mathbb{K}^\dagger}$, $\mathcal{L}_S^\dagger$, $\alpha^\dagger$, with arguments $(A)$, $(H)$, or $(\mathcal{G})$ when disambiguating layers).

\begin{definition}[$L$-Function Data, Measure-Valued Euler Series, and $S$-Abelian Envelopes]\label{def:S-abelian-L-envelope}
Let $A$ be an abstract compact Hausdorff profinite abelian group with Pontryagin dual $\breve{A} \coloneqq \mathrm{Hom}_{\mathrm{cont}}(A, \mathbb{T})$, and write $K_0(A) \coloneqq K_0(\mathbf{Rep}_{\mathbb{C}}(A)) \cong \mathbb{Z}[\breve{A}]$ for the Grothendieck ring of continuous finite-dimensional complex representations of $A$ (with addition from $\oplus$ and multiplication from $\otimes$). Denote by $(M(A), +, *)$ the commutative convolution algebra of finite complex Radon measures on $A$ (with identity $\delta_1$ and positive cone $M_+(A)$), equipped with the injective Fourier--Stieltjes algebra homomorphism $\mu \mapsto \widehat{\mu}(\chi) \coloneqq \int_A \chi(a)\, d\mu(a)$ ($\chi \in \breve{A}$).
\begin{enumerate}
\item \emph{($L$-function data and measure-valued Euler series)} An \emph{$S$-incomplete} (respectively, \emph{complete}) \emph{$L$-function datum} on $A$ is a group homomorphism
\[
\mathcal{L}_S \;\text{(resp.\ }\mathcal{L}\text{)} : \bigl(K_0(A), +\bigr) \longrightarrow \prod_p \bigl(1 + p^{-s}\mathbb{C}[[p^{-s}]],\, \times\bigr),
\]
written componentwise as $\mathcal{L}_S(x, s) = (\mathcal{L}_{S, p}(x, s))_p$, with local shorthand $\mathcal{L}_{S, p}(\chi, s) \coloneqq \mathcal{L}_{S, p}([\chi], s) = 1 + \sum_{k=1}^\infty a_{p, k}(\chi) p^{-ks}$ for $\chi \in \breve{A}$ (and similarly for $\mathcal{L}$). Applying finite-quotient Fourier inversion coefficientwise on every open subgroup $V \le_{\mathrm{op}} A$ (with finite dual $V^\perp \cong (A/V)^\vee \le \breve{A}$) and coset $a V \in A/V$,
\[
\nu_{p, k}(a V) \;\coloneqq\; \frac{1}{[A : V]} \sum_{\chi \in V^\perp} \overline{\chi(a)}\, a_{p, k}(\chi),
\]
identifies $\mathcal{L}_{S, p}(\,\cdot\,, s)$ (whenever $\nu_{p, k}(a V) \ge 0$ for all $k, V$, and $a \in A$) with a unique \emph{measure-valued local Euler series}
\[
\mathscr{L}_{S, p}(s) \;\coloneqq\; \delta_1 + \sum_{k=1}^\infty \nu_{p, k}\, p^{-ks} \;\in\; \delta_1 + p^{-s} M_+(A)[[p^{-s}]]
\]
satisfying $\widehat{\mathscr{L}_{S, p}(s)}(\chi) = \mathcal{L}_{S, p}(\chi, s)$ for all $\chi \in \breve{A}$ (and similarly $\mathscr{L}_p(s)$ for $\mathcal{L}_p$).
\item \emph{($S$-abelian envelopes and their isomorphisms)} An \emph{$S$-abelian $L_S$-envelope} (respectively, \emph{$S$-abelian $L$-envelope}) is a $5$-tuple
\[
\bigl(A,\, \mathcal{L}_S,\, \mathbb{K},\, S_{\mathbb{K}},\, \alpha\bigr)
\qquad
\bigl(\text{respectively, } \bigl(A,\, \mathcal{L},\, \mathbb{K},\, S_{\mathbb{K}},\, \alpha\bigr)\bigr)
\]
consisting of an abstract profinite abelian group $A$ with an $L$-function datum $\mathcal{L}_S$ (respectively, $\mathcal{L}$) on $K_0(A)$, a number field $\mathbb{K}$, a prime set $S_{\mathbb{K}} \subseteq \mathcal{P}_{\mathbb{K}}$ of Dirichlet density $\delta(S_{\mathbb{K}}) = 1$, and a topological group isomorphism $\alpha : G_{\mathbb{K}, S_{\mathbb{K}}}^{\mathrm{ab}} \xrightarrow{\sim} A$ whose induced ring isomorphism $\alpha^* : K_0(A) \xrightarrow{\sim} K_0(G_{\mathbb{K}, S_{\mathbb{K}}}^{\mathrm{ab}})$ ($[\chi] \mapsto [\chi \circ \alpha]$) satisfies
\[
\mathcal{L}_S(x) = L_{\mathbb{K}, S_{\mathbb{K}}}\bigl(\alpha^*(x)\bigr) \qquad \bigl(\text{respectively, } \mathcal{L}(x) = L_{\mathbb{K}}\bigl(\alpha^*(x)\bigr)\bigr)
\]
for all $x \in K_0(A)$. An \emph{isomorphism of $S$-abelian envelopes}
\[
(\psi, \sigma) \;:\; \bigl(A_1,\, \mathcal{L}_{S, 1},\, \mathbb{K},\, S_{\mathbb{K}},\, \alpha_1\bigr) \;\xrightarrow{\;\sim\;}\; \bigl(A_2,\, \mathcal{L}_{S, 2},\, \mathbb{L},\, S_{\mathbb{L}},\, \alpha_2\bigr)
\]
consists of an $L$-data-preserving topological group isomorphism $\psi : (A_1, \mathcal{L}_{S, 1}) \xrightarrow{\sim} (A_2, \mathcal{L}_{S, 2})$ and a field isomorphism $\sigma : \mathbb{K} \xrightarrow{\sim} \mathbb{L}$ satisfying $\sigma(S_{\mathbb{K}}) = S_{\mathbb{L}}$ (hence $\sigma(\mathcal{O}_{\mathbb{K}}) = \mathcal{O}_{\mathbb{L}}$ and $\sigma(\mathcal{O}_{\mathbb{K}, S_{\mathbb{K}}}) = \mathcal{O}_{\mathbb{L}, S_{\mathbb{L}}}$) and $\alpha_2 \circ \sigma_* = \psi \circ \alpha_1$ (and similarly for $L$-envelopes).
\item \emph{($(S, L_S)$-type and $(S, L)$-type)} The pair $(A, \mathcal{L}_S)$ (respectively, $(A, \mathcal{L})$) is said to be of \emph{$(S, L_S)$-type} (respectively, \emph{$(S, L)$-type}) if it extends to an $S$-abelian $L_S$-envelope $(A, \mathcal{L}_S, \mathbb{K}, S_{\mathbb{K}}, \alpha)$ (respectively, $S$-abelian $L$-envelope $(A, \mathcal{L}, \mathbb{K}, S_{\mathbb{K}}, \alpha)$).
\end{enumerate}
\end{definition}

\begin{definition}[Abstract Local Places and Multiplicative Groups]\label{def:choice-free-idele-package}
Let $A$ be a compact Hausdorff profinite abelian group equipped with an $L$-function datum $\mathcal{L}_S$ (respectively, $\mathcal{L}$) admitting measure-valued Euler series $\mathscr{L}_{S, p}(s)$ (respectively, $\mathscr{L}_p(s)$) in $\delta_1 + p^{-s} M_+(A)[[p^{-s}]]$. For any compact coset $F = fN \subseteq A$ of a closed subgroup $N \le A$, denote by $\mu_F \in M_+(A)$ the normalized Haar probability measure supported on $F$; then $\mu_F^{*k} = \mu_{F^k}$ for all $k \ge 1$ and $\widehat{\mu_F}(\chi) = \chi(f)$ if $\chi|_N \equiv 1$ and $0$ otherwise ($\chi \in \breve{A}$). Construct purely from $(A, \mathcal{L}_S)$ (respectively, $(A, \mathcal{L})$):
\begin{enumerate}
\item \emph{(Recursive convolution Euler stripping)} For each prime $p$ and $m \ge 1$, whenever $\mathcal{P}_{p^d}^\dagger$ ($1 \le d < m$) are finite and the left-hand side below lies in $\delta_1 + p^{-ms} M(A)[[p^{-s}]]$, recursively define $\mu_{p^m} \in M(A)$ in the convolution power-series ring $M(A)[[p^{-s}]]$ (writing $f^{*-1}$ for the convolution inverse of $f$ with respect to $*$, and using $\mathscr{L}_{S, p}(s)$ in the $(S, L_S)$-type branch and $\mathscr{L}_p(s)$ in the $(S, L)$-type branch) via
\[\begin{aligned}
\mathscr{L}_{S, p}(s)^{*-1} * \sideset{}{^*}\prod_{d=1}^{m-1} \sideset{}{^*}\prod_{v \in \mathcal{P}_{p^d}^\dagger} &\bigl(\delta_1 - \mu_{F_v}\, p^{-ds}\bigr)^{*-1} \\
&\equiv\; \delta_1 - \mu_{p^m}\, p^{-ms} \pmod{p^{-(m+1)s}}.
\end{aligned}\]
Whenever $\mu_{p^m} \in M_+(A)$, let its compact support be
\[
\Sigma_{p^m} \;\coloneqq\; \mathrm{supp}(\mu_{p^m}) \;=\; \bigl\{a \in A : \mu_{p^m}(a V) > 0 \;\forall\, V \le_{\mathrm{op}} A\bigr\} \;\subseteq\; A.
\]
\item \emph{(Abstract places $\mathcal{P}^\dagger$ and $S$-places $S^\dagger$)} For each prime $p$ and $m \ge 1$, define $\mathcal{P}_{p^m}^\dagger$ to be the set of inclusion-maximal cosets $F_v \subseteq \Sigma_{p^m}$ of subgroups of $A$ (with $\mathcal{P}_{p^m}^\dagger = \emptyset$ if $\Sigma_{p^m} = \emptyset$), and set
\[\begin{aligned}
\mathcal{P}^\dagger &\coloneqq \bigsqcup_{p \in \mathcal{P}_{\mathbb{Q}}} \bigsqcup_{m \ge 1} \mathcal{P}_{p^m}^\dagger, \qquad N(v) \coloneqq p^m \quad \bigl(v \in \mathcal{P}_{p^m}^\dagger\bigr), \\
S^\dagger &\coloneqq \bigl\{v \in \mathcal{P}^\dagger : |F_v| > 1\bigr\}, \qquad S_{p^m}^\dagger \coloneqq S^\dagger \cap \mathcal{P}_{p^m}^\dagger.
\end{aligned}\]
\item \emph{(Abstract inertia, principal units, and residue multiplicative groups)} For each $v \in \mathcal{P}^\dagger$ of norm $N(v) = p^m$ with maximal coset $F_v \subseteq \Sigma_{p^m}$, define the \emph{abstract inertia subgroup}, \emph{abstract principal-unit subgroup}, and \emph{abstract residue multiplicative group} by
\[\begin{aligned}
N_v^\dagger &\coloneqq F_v \cdot F_v^{-1} \;\le\; A, \\
U_v^{\dagger, (1)} &\coloneqq \bigl(N_v^\dagger\bigr)^{N(v) - 1}, \qquad \overline{U}_v^\dagger \;\coloneqq\; N_v^\dagger / U_v^{\dagger, (1)}.
\end{aligned}\]
Note that $|F_v| > 1 \iff N_v^\dagger \neq \{1\}$, and $U(v) \coloneqq (N_v^\dagger)^\perp = \{\eta \in \breve{A} : \widehat{\mu_{F_v}}(\eta) \neq 0\}$.
\item \emph{(Abstract Frobenius and local multiplicative groups $\mathcal{M}_v^\dagger$)} For each $v \in S^\dagger$, let $\overline{f}_v^\dagger \coloneqq F_v \in A/N_v^\dagger$ be the abstract Frobenius coset and $\pi_v^\dagger : A \twoheadrightarrow A/N_v^\dagger$ the quotient map. Define the \emph{abstract local multiplicative group} as the fibred product of topological groups
\[\begin{aligned}
\mathcal{M}_v^\dagger \;\coloneqq\; \mathbb{Z} \times_{A/N_v^\dagger} A
&= \bigl\{(m, a) \in \mathbb{Z} \times A : (\overline{f}_v^\dagger)^m = \pi_v^\dagger(a)\bigr\} \\
&= \bigl\{(m, a) \in \mathbb{Z} \times A : a \in (F_v)^m\bigr\},
\end{aligned}\]
fitting into the Cartesian square
\[
\xymatrix@C=3.0em@R=1.7em{
\mathcal{M}_v^\dagger \ar[r]^{\mathrm{pr}_2} \ar[d]_{v \,=\, \mathrm{pr}_1} & A \ar@{->>}[d]^{\pi_v^\dagger} \\
\mathbb{Z} \ar[r]_-{m \,\mapsto\, (\overline{f}_v^\dagger)^m} & A/N_v^\dagger,
}
\]
with valuation $v \coloneqq \mathrm{pr}_1 : \mathcal{M}_v^\dagger \twoheadrightarrow \mathbb{Z}$ and compact open unit subgroup $\ker(v) = \{0\} \times N_v^\dagger$, which we henceforth identify with $N_v^\dagger \subseteq \mathcal{M}_v^\dagger$.
\item \emph{(Reconstructed Euler measures and Dirichlet $L$-series)} For each rational prime $p$, define the \emph{reconstructed measure-valued local Euler series}
\[\begin{aligned}
\mathscr{L}_{S, p}^\dagger(s) &\;\coloneqq\; \sideset{}{^*}\prod_{v \in S_p^\dagger} \bigl(\delta_1 - \mu_{F_v}\, N(v)^{-s}\bigr)^{*-1}, \\
\mathscr{L}_p^\dagger(s) &\;\coloneqq\; \sideset{}{^*}\prod_{v \in \mathcal{P}_p^\dagger} \bigl(\delta_1 - \mu_{F_v}\, N(v)^{-s}\bigr)^{*-1}
\end{aligned}\]
in $\delta_1 + p^{-s} M_+(A)[[p^{-s}]]$, and for every $\chi \in \breve{A}$ and $\mathrm{Re}(s) > 1$ define the \emph{reconstructed $S$-incomplete} and \emph{complete Dirichlet $L$-series} (matching the Fourier--Stieltjes transforms $\prod_p \widehat{\mathscr{L}_{S, p}^\dagger(s)}(\chi)$ and $\prod_p \widehat{\mathscr{L}_p^\dagger(s)}(\chi)$) by
\[\begin{aligned}
\mathcal{L}_S^\dagger(\chi, s) &\;\coloneqq\; \prod_{\substack{v \in S^\dagger \\ N_v^\dagger \subseteq \ker(\chi)}} \bigl(1 - \widehat{\mu_{F_v}}(\chi)\, N(v)^{-s}\bigr)^{-1}, \\
\mathcal{L}^\dagger(\chi, s) &\;\coloneqq\; \prod_{\substack{v \in \mathcal{P}^\dagger \\ N_v^\dagger \subseteq \ker(\chi)}} \bigl(1 - \widehat{\mu_{F_v}}(\chi)\, N(v)^{-s}\bigr)^{-1},
\end{aligned}\]
extending uniquely by additivity to group homomorphisms $\mathcal{L}_S^\dagger, \mathcal{L}^\dagger : (K_0(A), +) \to \prod_p (1 + p^{-s}\mathbb{C}[[p^{-s}]], \times)$ (recovering $\mathscr{L}_{S, p}^\dagger = \mathscr{L}_{S, p}$ and $\mathcal{L}_S^\dagger = \mathcal{L}_S$ in the $(S, L_S)$-type branch, and both branches in the $(S, L)$-type branch).
\end{enumerate}
\end{definition}

\begin{lemma}\label{lem:choice-free-idele-package}
Suppose $(A, \mathcal{L}_S)$ is of $(S, L_S)$-type (or $(A, \mathcal{L})$ is of $(S, L)$-type), and let $(A, \mathcal{L}_S, \mathbb{K}, S_{\mathbb{K}}, \alpha)$ (respectively, $(A, \mathcal{L}, \mathbb{K}, S_{\mathbb{K}}, \alpha)$) be any extending $S$-abelian envelope. Then the measure-valued Euler series $\mathscr{L}_{S, p}(s)$ (respectively, $\mathscr{L}_p(s)$), the measures $\mu_{p^m}$, and the place sets $\mathcal{P}^\dagger, S^\dagger$ in Definitions~\ref{def:S-abelian-L-envelope}--\ref{def:choice-free-idele-package} are well-defined, and $\alpha$ yields canonical comparisons:
\begin{enumerate}
\item \emph{(Convolution Euler product and Fourier--Haar measure identity)} For every rational prime $p$ and $m \ge 1$, writing $F_{\mathfrak{p}} \coloneqq \alpha(\mathrm{Frob}_{\mathfrak{p}} \cdot N_{\mathfrak{p}, S_{\mathbb{K}}}) \subseteq A$, we have in $(M(A)[[p^{-s}]], *)$:
\[
\mathscr{L}_{S, p}(s) \;=\; \sideset{}{^*}\prod_{\mathfrak{p} \in S_{\mathbb{K}},\, \mathfrak{p} \mid p} \bigl(\delta_1 - \mu_{F_{\mathfrak{p}}}\, p^{-f_{\mathfrak{p}} s}\bigr)^{*-1}, \qquad
\mu_{p^m} \;=\; \sum_{\mathfrak{p} \in S_{\mathbb{K}, p^m}} \mu_{F_{\mathfrak{p}}}
\]
(respectively, for $\mathscr{L}_p(s)$ with products and sums over $\mathfrak{p} \in \mathcal{P}_{\mathbb{K}}$ in the $(S, L)$-type branch).
\item \emph{(Place bijection)} Assigning $\mathfrak{p}_v \mapsto v$ (with $F_{\mathfrak{p}_v} = F_v$ and $N(\mathfrak{p}_v) = N(v)$) defines a canonical norm-preserving bijection $S_{\mathbb{K}} \xrightarrow{\sim} \mathcal{P}^\dagger$ in the $(S, L_S)$-type branch and $\mathcal{P}_{\mathbb{K}} \xrightarrow{\sim} \mathcal{P}^\dagger$ in the $(S, L)$-type branch; in both branches, restricting along $|F_v| > 1$ yields a canonical norm-preserving bijection
\[
S_{\mathbb{K}} \;\xrightarrow{\;\sim\;}\; S^\dagger, \qquad \mathfrak{p}_v \;\longmapsto\; v.
\]
\item \emph{(Abstract Frobenius reconstruction)} For each $v \in S^\dagger$ (with prototype $\mathfrak{p}_v \in S_{\mathbb{K}}$), the coset $F_v \subseteq A$ is a coset of the inertia subgroup $N_v^\dagger \le A$, so its image $\mathrm{Frob}_v^\dagger \coloneqq F_v \bmod N_v^\dagger \in A / N_v^\dagger$ is a well-defined singleton---the \emph{reconstructed Frobenius element} at $v$---matching the image of $\mathrm{Frob}_{\mathfrak{p}_v}$ under $\alpha$ (and in the $(S, L)$-type branch, $F_v = \{\mathrm{Frob}_v^\dagger\} \subset A$ for $v \in \mathcal{P}^\dagger \setminus S^\dagger$).
\item \emph{(Reconstructed Euler measures and Dirichlet $L$-series)} We have
\[\begin{aligned}
\mathscr{L}_{S, p}^\dagger &= \mathscr{L}_{S, p}, \qquad \mathcal{L}_S^\dagger \;=\; \mathcal{L}_S && \text{in the $(S, L_S)$-type branch}, \\
\mathscr{L}_p^\dagger &= \mathscr{L}_p, \qquad \mathcal{L}^\dagger \;=\; \mathcal{L} && \text{in the $(S, L)$-type branch}.
\end{aligned}\]
\end{enumerate}
\end{lemma}

\begin{proof}
Fix any extending $S$-abelian envelope $(A, \mathcal{L}_S, \mathbb{K}, S_{\mathbb{K}}, \alpha)$ (respectively, with $\mathcal{L}$) and write $\mathcal{Q} = S_{\mathbb{K}}$ in the $(S, L_S)$-type branch and $\mathcal{Q} = \mathcal{P}_{\mathbb{K}}$ in the $(S, L)$-type branch. For each $\mathfrak{p} \in \mathcal{P}_{\mathbb{K}}$, the Frobenius coset $F_{\mathfrak{p}} \coloneqq \alpha(\mathrm{Frob}_{\mathfrak{p}} \cdot N_{\mathfrak{p}, S_{\mathbb{K}}}) \subseteq A$ is compact (a singleton when $\mathfrak{p} \notin S_{\mathbb{K}}$ by Lemma~\ref{lem:local-injectivity}(2)), and its normalized Haar probability measure $\mu_{F_{\mathfrak{p}}}$ satisfies $\mu_{F_{\mathfrak{p}}}^{*r} = \mu_{(F_{\mathfrak{p}})^r}$ ($r \ge 1$) and $\widehat{\mu_{F_{\mathfrak{p}}}}(\chi) = (\chi \circ \alpha)(\mathfrak{p})$ for all $\chi \in \breve{A}$.

For~(1) and~(2), fix a rational prime $p$ and consider the convolution Euler product
\[
\widetilde{\mathscr{L}}_p(s) \;\coloneqq\; \sideset{}{^*}\prod_{\mathfrak{p} \in \mathcal{Q},\, \mathfrak{p} \mid p} \bigl(\delta_1 - \mu_{F_{\mathfrak{p}}}\, p^{-f_{\mathfrak{p}} s}\bigr)^{*-1}
\;=\; \delta_1 + \sum_{k=1}^\infty \widetilde{\nu}_{p, k}\, p^{-ks}
\;\in\; \delta_1 + p^{-s} M_+(A)[[p^{-s}]].
\]
Expanding the product shows that each coefficient $\widetilde{\nu}_{p, k} = \sum_{\mathfrak{a}} \mu_{F_{\mathfrak{a}}} \in M_+(A)$ (summed over ideals $\mathfrak{a} \in \langle \mathcal{Q}_p \rangle$ of norm $p^k$, with $F_{\mathfrak{a}} \coloneqq \prod_{\mathfrak{p} \mid \mathfrak{a}} (F_{\mathfrak{p}})^{v_{\mathfrak{p}}(\mathfrak{a})}$) is a positive Radon measure whose Fourier transform is the $p^{-ks}$-coefficient $a_{p, k}(\chi)$ of $\mathcal{L}_{S, p}(\chi, s)$ (respectively, $\mathcal{L}_p(\chi, s)$). For any open subgroup $V \le_{\mathrm{op}} A$ and coset $a V \in A/V$, character orthogonality on $A/V$ gives
\[
\nu_{p, k}(a V)
\;=\; \int_A \Bigl(\frac{1}{[A : V]} \sum_{\chi \in V^\perp} \chi(a^{-1} x)\Bigr)\, d\widetilde{\nu}_{p, k}(x)
\;=\; \widetilde{\nu}_{p, k}(a V) \;\ge\; 0,
\]
showing that $\mathscr{L}_{S, p}(s) = \widetilde{\mathscr{L}}_p(s)$ (respectively, $\mathscr{L}_p(s) = \widetilde{\mathscr{L}}_p(s)$) is well-defined in $\delta_1 + p^{-s} M_+(A)[[p^{-s}]]$. Now we argue by induction on $m \ge 1$. Assuming $\mathcal{P}_{p^d}^\dagger = \{F_{\mathfrak{p}} : \mathfrak{p} \in \mathcal{Q}_{p^d}\}$ for all $1 \le d < m$, stripping the factors for $d < m$ in $M(A)[[p^{-s}]]$ leaves
\[
\sideset{}{^*}\prod_{\mathfrak{p} \in \mathcal{Q}_{p^m}} \bigl(\delta_1 - \mu_{F_{\mathfrak{p}}}\, p^{-ms}\bigr) \;\equiv\; \delta_1 - \Bigl(\sum_{\mathfrak{p} \in \mathcal{Q}_{p^m}} \mu_{F_{\mathfrak{p}}}\Bigr) p^{-ms} \pmod{p^{-(m+1)s}},
\]
whence $\mu_{p^m} = \sum_{\mathfrak{p} \in \mathcal{Q}_{p^m}} \mu_{F_{\mathfrak{p}}} \in M_+(A)$, with compact support $\Sigma_{p^m} = \mathrm{supp}(\mu_{p^m}) = \bigcup_{\mathfrak{p} \in \mathcal{Q}_{p^m}} F_{\mathfrak{p}}$.

We now show that the inclusion-maximal cosets contained in $\Sigma_{p^m}$ are precisely $\{F_{\mathfrak{p}} : \mathfrak{p} \in \mathcal{Q}_{p^m}\}$. Put $T \coloneqq \mathcal{Q}_{p^m}$ and $N_T \coloneqq \prod_{\mathfrak{p} \in T} \alpha(N_{\mathfrak{p}, S_{\mathbb{K}}}) \le A$, with quotient map $\pi_T : A \twoheadrightarrow A/N_T$ sending each coset $F_{\mathfrak{p}}$ to a single point $\bar{f}_{\mathfrak{p}} \in A/N_T$. For each $\mathfrak{p}_0 \in T$, Lemma~\ref{lem:restricted-odd-gw} ($\ell = 3$) supplies a character $\chi_0 \in \breve{A}[3]$ unramified on $T$---hence factoring through $\pi_T$---with $\chi_0(\bar{f}_{\mathfrak{p}_0}) = \zeta_3$ and $\chi_0(\bar{f}_{\mathfrak{p}}) = 1$ for all $\mathfrak{p} \in T \setminus \{\mathfrak{p}_0\}$. In particular, the points $\{\bar{f}_{\mathfrak{p}} : \mathfrak{p} \in T\}$ are pairwise distinct, so the cosets $\{F_{\mathfrak{p}} : \mathfrak{p} \in T\}$ are pairwise disjoint.

Now let $x H \subseteq \Sigma_{p^m}$ be any coset of a subgroup $H \le A$. If $|\pi_T(x H)| \ge 2$, choose distinct $\mathfrak{p}_0, \mathfrak{p}_1 \in T$ with $\bar{f}_{\mathfrak{p}_0}, \bar{f}_{\mathfrak{p}_1} \in \pi_T(x H) = \bar{f}_{\mathfrak{p}_0} \cdot \pi_T(H)$. Then $\chi_0(\pi_T(x H)) = \zeta_3 \cdot \chi_0(\pi_T(H))$ is a coset of the subgroup $\chi_0(\pi_T(H)) \le \mu_3$ containing both $\zeta_3$ and $1$, forcing $\chi_0(\pi_T(H)) = \mu_3$ and hence
\[
\zeta_3^2 \;\in\; \chi_0\bigl(\pi_T(x H)\bigr) \;\subseteq\; \chi_0\bigl(\{\bar{f}_{\mathfrak{p}} : \mathfrak{p} \in T\}\bigr) \;\subseteq\; \{1, \zeta_3\},
\]
a contradiction. Therefore $|\pi_T(x H)| = 1$, forcing $x H \subseteq F_{\mathfrak{p}_0}$ for a unique $\mathfrak{p}_0 \in T$.

Consequently, $\mathcal{P}_{p^m}^\dagger = \{F_{\mathfrak{p}} : \mathfrak{p} \in \mathcal{Q}_{p^m}\}$ and the assignment $\mathfrak{p} \mapsto F_{\mathfrak{p}}$ defines a bijection $\mathcal{Q}_{p^m} \xrightarrow{\sim} \mathcal{P}_{p^m}^\dagger$ at every level $p^m$. Taking the disjoint union over all $p \in \mathcal{P}_{\mathbb{Q}}$ and $m \ge 1$ yields a canonical norm-preserving bijection $\mathcal{Q} \xrightarrow{\sim} \mathcal{P}^\dagger$ ($N(\mathfrak{p}_v) = p^m = N(v)$). In both branches, Lemma~\ref{lem:local-injectivity}(2)--(3) gives $|F_{\mathfrak{p}}| > 1 \iff N_{\mathfrak{p}, S_{\mathbb{K}}} \neq \{1\} \iff \mathfrak{p} \in S_{\mathbb{K}}$ (automatically satisfied for all $\mathfrak{p} \in \mathcal{Q} = S_{\mathbb{K}}$ in the $(S, L_S)$-type branch), so restricting $\mathcal{Q} \xrightarrow{\sim} \mathcal{P}^\dagger$ along $|F_v| > 1$ yields the norm-preserving bijection $S_{\mathbb{K}} \xrightarrow{\sim} S^\dagger = \{v \in \mathcal{P}^\dagger : |F_v| > 1\}$, establishing~(1) and~(2).

For~(3), since $F_v = \alpha(\mathrm{Frob}_{\mathfrak{p}_v} \cdot N_{\mathfrak{p}_v, S_{\mathbb{K}}})$ is a coset of $N_v^\dagger = \alpha(N_{\mathfrak{p}_v, S_{\mathbb{K}}})$ (with $N_v^\dagger = \{1\}$ for $v \in \mathcal{P}^\dagger \setminus S^\dagger$ in the $(S, L)$-type branch), its quotient image $\mathrm{Frob}_v^\dagger \coloneqq F_v \bmod N_v^\dagger \in A/N_v^\dagger$ is a singleton matching the image of $\mathrm{Frob}_{\mathfrak{p}_v}$ under $\alpha$.

Finally, (4) follows immediately by substituting (1)--(3) into Definition~\ref{def:choice-free-idele-package}(5).
\end{proof}

\begin{corollary}[Local Inertia, Residue, and Multiplicative Group Comparison]\label{cor:local-multiplicative-comparison}
In the setting of Lemma~\ref{lem:choice-free-idele-package}, all local groups $N_v^\dagger$, $U_v^{\dagger, (1)}$, $\overline{U}_v^\dagger$, and $\mathcal{M}_v^\dagger$ in Definition~\ref{def:choice-free-idele-package}(3)--(4) are well-defined, and for each $v \in S^\dagger$ with prototype $\mathfrak{p}_v \in S_{\mathbb{K}}$:
\begin{enumerate}
\item \emph{(Inertia, principal-unit, and residue comparison)} $\alpha(N_{\mathfrak{p}_v, S_{\mathbb{K}}}) = N_v^\dagger$, and $\alpha \circ \mathrm{rec}_{\mathbb{K}, S_{\mathbb{K}}}$ induces topological group isomorphisms
\[
\mathcal{O}_{\mathfrak{p}_v}^* \;\xrightarrow{\;\sim\;}\; N_v^\dagger, \qquad
1 + \mathfrak{p}_v\mathcal{O}_{\mathfrak{p}_v} \;\xrightarrow{\;\sim\;}\; U_v^{\dagger, (1)}, \qquad
\kappa(\mathfrak{p}_v)^\times \;\xrightarrow{\;\sim\;}\; \overline{U}_v^\dagger.
\]
\item \emph{(Local multiplicative completion isomorphism)} Writing $\iota_{\mathfrak{p}_v} : \mathbb{K}_{\mathfrak{p}_v}^* \hookrightarrow \mathbb{A}_{\mathbb{K}, S_{\mathbb{K}}}^*$ for the canonical single-place inclusion, $\alpha$ induces a canonical, uniformizer-free topological group isomorphism
\[
\Psi_{\alpha, v} : \mathbb{K}_{\mathfrak{p}_v}^* \;\xrightarrow{\;\sim\;}\; \mathcal{M}_v^\dagger, \qquad
x \;\longmapsto\; \Bigl(v_{\mathfrak{p}_v}(x),\; \alpha\bigl(\mathrm{rec}_{\mathbb{K}, S_{\mathbb{K}}}(\iota_{\mathfrak{p}_v}(x))\bigr)\Bigr),
\]
intertwining $v_{\mathfrak{p}_v}$ with $v$ and mapping $\mathcal{O}_{\mathfrak{p}_v}^*$ onto $N_v^\dagger$.
\end{enumerate}
\end{corollary}

\begin{proof}
For~(1), fix $v \in S^\dagger$ corresponding to $\mathfrak{p}_v \in S_{\mathbb{K}}$ of residue characteristic $p_0$. Since $F_v = F_{\mathfrak{p}_v} = \alpha(\mathrm{Frob}_{\mathfrak{p}_v} \cdot N_{\mathfrak{p}_v, S_{\mathbb{K}}})$ by Lemma~\ref{lem:choice-free-idele-package}(2), we obtain $N_v^\dagger = F_v \cdot F_v^{-1} = \alpha(N_{\mathfrak{p}_v, S_{\mathbb{K}}})$ directly, and Lemma~\ref{lem:local-injectivity}(3) gives $\mathcal{O}_{\mathfrak{p}_v}^* \xrightarrow{\sim} N_{\mathfrak{p}_v, S_{\mathbb{K}}} \xrightarrow{\sim} N_v^\dagger$. By the structure of local unit groups \cite[Ch.~II, Prop.~5.3]{Neu99}, $\mathcal{O}_{\mathfrak{p}_v}^* \cong \mu_{N(\mathfrak{p}_v) - 1} \times (1 + \mathfrak{p}_v\mathcal{O}_{\mathfrak{p}_v})$, where $1 + \mathfrak{p}_v\mathcal{O}_{\mathfrak{p}_v}$ is pro-$p_0$ and $N(\mathfrak{p}_v) - 1 \in \mathbb{Z}_{p_0}^\times$; thus raising to the $(N(\mathfrak{p}_v) - 1)$-th power kills $\mu_{N(\mathfrak{p}_v) - 1}$ and acts automorphically on $1 + \mathfrak{p}_v\mathcal{O}_{\mathfrak{p}_v}$, matching $U_v^{\dagger, (1)} = (N_v^\dagger)^{N(v) - 1}$ with $1 + \mathfrak{p}_v\mathcal{O}_{\mathfrak{p}_v}$ and yielding $\kappa(\mathfrak{p}_v)^\times \xrightarrow{\sim} \overline{U}_v^\dagger$.

For~(2), since $\overline{f}_v^\dagger = F_v = \alpha(\mathrm{Frob}_{\mathfrak{p}_v} \cdot N_{\mathfrak{p}_v, S_{\mathbb{K}}})$ in $A/N_v^\dagger$, we have
\[
\pi_v^\dagger\Bigl(\alpha\bigl(\mathrm{rec}_{\mathbb{K}, S_{\mathbb{K}}}(\iota_{\mathfrak{p}_v}(x))\bigr)\Bigr) \;=\; (\overline{f}_v^\dagger)^{v_{\mathfrak{p}_v}(x)} \qquad \bigl(x \in \mathbb{K}_{\mathfrak{p}_v}^*\bigr).
\]
The universal property of the fibred product $\mathcal{M}_v^\dagger = \mathbb{Z} \times_{A/N_v^\dagger} A$ therefore yields the canonical continuous homomorphism $\Psi_{\alpha, v} : \mathbb{K}_{\mathfrak{p}_v}^* \to \mathcal{M}_v^\dagger$, which is a topological isomorphism by~(1) (restricting to $\mathcal{O}_{\mathfrak{p}_v}^* \xrightarrow{\sim} N_v^\dagger$ on valuation kernels and $\mathrm{id}_{\mathbb{Z}}$ on $\mathbb{Z}$).
\end{proof}

\begin{definition}[Abstract $S$-Id\`ele Group and Reciprocity Kernel]\label{def:idele-reciprocity-package}
Using the local data $(S^\dagger, \mathcal{M}_v^\dagger, N_v^\dagger)$ of Definition~\ref{def:choice-free-idele-package}, construct purely from $(A, \mathcal{L}_S)$ (respectively, $(A, \mathcal{L})$):
\begin{enumerate}
\item \emph{(Abstract $S$-id\`ele group)} the restricted direct product
\[
\mathcal{I}_S^\dagger \;\coloneqq\; \sideset{}{'}\prod_{v \in S^\dagger} \bigl(\mathcal{M}_v^\dagger, N_v^\dagger\bigr);
\]
\item \emph{(Abstract reciprocity map)} the map
\[
\mathrm{rec}_S^\dagger\bigl((m_v, a_v)_{v \in S^\dagger}\bigr) \;\coloneqq\; \prod_{v \in S^\dagger} a_v \;\in\; A
\]
(on all tuples where the product converges unconditionally in $A$);
\item \emph{(Abstract reciprocity kernel)} the kernel subgroup
\[
\mathcal{K}_S^\dagger \;\coloneqq\; \ker\bigl(\mathrm{rec}_S^\dagger\bigr) \;\subseteq\; \mathcal{I}_S^\dagger
\]
(whenever $\mathrm{rec}_S^\dagger$ is defined everywhere on $\mathcal{I}_S^\dagger$).
\end{enumerate}
\end{definition}

\begin{proposition}\label{prop:choice-free-idele-package}
In the setting of Definition~\ref{def:idele-reciprocity-package} and Lemma~\ref{lem:choice-free-idele-package}, for any extending $S$-abelian envelope $(A, \mathcal{L}_S, \mathbb{K}, S_{\mathbb{K}}, \alpha)$ (respectively, $(A, \mathcal{L}, \mathbb{K}, S_{\mathbb{K}}, \alpha)$):
\begin{enumerate}
\item \emph{(Global $S$-id\`ele isomorphism)} The local comparison isomorphisms $\Psi_{\alpha, v}$ of Corollary~\ref{cor:local-multiplicative-comparison}(2) assemble into a topological group isomorphism
\[
\Psi_\alpha : \mathbb{A}_{\mathbb{K}, S_{\mathbb{K}}}^* \;\xrightarrow{\;\sim\;}\; \mathcal{I}_S^\dagger.
\]
\item \emph{(Unconditional convergence, continuity, and reciprocity intertwining)} The product defining $\mathrm{rec}_S^\dagger$ converges unconditionally everywhere on $\mathcal{I}_S^\dagger$, yielding a continuous surjection $\mathrm{rec}_S^\dagger : \mathcal{I}_S^\dagger \twoheadrightarrow A$ satisfying
\[
\mathrm{rec}_S^\dagger \circ \Psi_\alpha \;=\; \alpha \circ \mathrm{rec}_{\mathbb{K}, S_{\mathbb{K}}}.
\]
\item \emph{(Kernel comparison)} $\Psi_\alpha$ restricts to a topological group isomorphism $\Psi_\alpha : \mathcal{K}_{\mathrm{Art}}(\mathbb{K}, S_{\mathbb{K}}) \xrightarrow{\sim} \mathcal{K}_S^\dagger$, fitting into a commutative diagram of short exact sequences of topological groups:
\[
\xymatrix@C=2.8em@R=2.1em{
1 \ar[r] & \mathcal{K}_{\mathrm{Art}}(\mathbb{K}, S_{\mathbb{K}}) \ar[r] \ar[d]_{\sim}^{\Psi_\alpha} & \mathbb{A}_{\mathbb{K}, S_{\mathbb{K}}}^* \ar@{->>}[r]^-{\mathrm{rec}_{\mathbb{K}, S_{\mathbb{K}}}} \ar[d]_{\sim}^{\Psi_\alpha} & G_{\mathbb{K}, S_{\mathbb{K}}}^{\mathrm{ab}} \ar[r] \ar[d]_{\sim}^{\alpha} & 1 \\
1 \ar[r] & \mathcal{K}_S^\dagger \ar[r] & \mathcal{I}_S^\dagger \ar@{->>}[r]^-{\mathrm{rec}_S^\dagger} & A \ar[r] & 1.
}
\]
\end{enumerate}
\end{proposition}

\begin{proof}
Fix any extending $S$-abelian envelope $(A, \mathcal{L}_S, \mathbb{K}, S_{\mathbb{K}}, \alpha)$ (respectively, with $\mathcal{L}$), which exists by assumption.

For~(1), by Lemma~\ref{lem:choice-free-idele-package}(2) and Corollary~\ref{cor:local-multiplicative-comparison}(2), the local topological isomorphisms $\Psi_{\alpha, v} : \mathbb{K}_{\mathfrak{p}_v}^* \xrightarrow{\sim} \mathcal{M}_v^\dagger$ carry the compact open unit subgroups $\mathcal{O}_{\mathfrak{p}_v}^*$ onto $N_v^\dagger$, hence assemble into a restricted-product topological group isomorphism $\Psi_\alpha : \mathbb{A}_{\mathbb{K}, S_{\mathbb{K}}}^* \xrightarrow{\sim} \mathcal{I}_S^\dagger$.

For~(2), since $A \cong \varprojlim_{V \le_{\mathrm{op}} A} A/V$ is profinite, any open subgroup $V \le_{\mathrm{op}} A$ corresponds via $\alpha$ to a finite abelian extension $L_V/\mathbb{K}$, which is ramified at only finitely many primes. By Corollary~\ref{cor:local-multiplicative-comparison}(1), $N_v^\dagger \subseteq V$ for all but finitely many $v \in S^\dagger$ (outside a finite set $T_V \subset S^\dagger$). For any $x = (m_v, a_v)_{v \in S^\dagger} \in \mathcal{I}_S^\dagger$, we also have $a_v \in N_v^\dagger$ for all but finitely many $v$, so $a_v \bmod V = 1$ in $A/V$ for all but finitely many $v \in S^\dagger$. Hence the product $\prod_{v \in S^\dagger} (a_v \bmod V)$ collapses to a finite product in every quotient $A/V$, and therefore converges unconditionally in $A \cong \varprojlim_{V \le_{\mathrm{op}} A} A/V$.

Moreover, since $(m, a) \mapsto a$ is continuous on each $\mathcal{M}_v^\dagger \subseteq \mathbb{Z} \times A$, the box subgroup
\[
\Omega_V \;\coloneqq\; \prod_{v \in T_V} (N_v^\dagger \cap V) \times \prod_{v \in S^\dagger \setminus T_V} N_v^\dagger
\]
is open in $\mathcal{I}_S^\dagger$ and satisfies $\mathrm{rec}_S^\dagger(\Omega_V) \subseteq V$ (as $V$ is closed and open in $A$), proving that $\mathrm{rec}_S^\dagger : \mathcal{I}_S^\dagger \to A$ is a continuous group homomorphism. By construction, $\mathrm{rec}_S^\dagger \circ \Psi_\alpha$ and $\alpha \circ \mathrm{rec}_{\mathbb{K}, S_{\mathbb{K}}}$ agree on the dense direct sum $\bigoplus_{\mathfrak{p} \in S_{\mathbb{K}}} \mathbb{K}_{\mathfrak{p}}^*$, hence on all of $\mathbb{A}_{\mathbb{K}, S_{\mathbb{K}}}^*$ by continuity; surjectivity of $\mathrm{rec}_S^\dagger$ then follows from Proposition~\ref{prop:chevalley-closure}(2).

For~(3), restricting the topological isomorphism $\Psi_\alpha$ of~(1) along the intertwining identity $\mathrm{rec}_S^\dagger \circ \Psi_\alpha = \alpha \circ \mathrm{rec}_{\mathbb{K}, S_{\mathbb{K}}}$ of~(2) yields $\Psi_\alpha : \mathcal{K}_{\mathrm{Art}}(\mathbb{K}, S_{\mathbb{K}}) \xrightarrow{\sim} \mathcal{K}_S^\dagger$ and the commutative diagram.
\end{proof}

\Needspace{6\baselineskip}
\section{\texorpdfstring{$S$}{S}-Unit NF-Data, \texorpdfstring{$\ell$}{l}-Cyclotomic Quotients, and Residue Addition \texorpdfstring{$\boxplus_v^{\mathrm{Frob}}$}{}}\label{sec:nf-data}

To adapt Hoshi's NF-monoid paradigm \cite[\S2]{Hos19} to restricted ramification without assuming a full multiplicative monoid $\mathbb{K}_\times$ upfront, we encapsulate the local-global invariants of Lemma~\ref{lem:choice-free-idele-package} and Proposition~\ref{prop:choice-free-idele-package} into an abstract \emph{$S$-unit NF-datum}.

\begin{definition}[$S$-Unit NF-Data and $(S, +)$-Envelopes]\label{def:S-unit-nf-monoid}
\leavevmode
\begin{enumerate}
\item \emph{(Abstract $S$-unit NF-data and norm decomposition)} An \emph{$S$-unit NF-datum} is a quadruple $\mathcal{U} \coloneqq \bigl(\mathcal{K},\, S,\, \{v_s\}_{s \in S},\, \{U_s^{(1)}\}_{s \in S}\bigr)$ consisting of an abelian group $\mathcal{K}$, an index set $S$ equipped with a prime-power norm map $N : S \to \{p^m : p \in \mathcal{P}_{\mathbb{Q}},\, m \ge 1\}$ inducing a disjoint-union decomposition into finite fibers
\[
S \;=\; \bigsqcup_{p \in \mathcal{P}_{\mathbb{Q}},\, m \ge 1} S_{p^m}, \qquad S_{p^m} \;\coloneqq\; \{s \in S : N(s) = p^m\}
\]
(with \emph{Dirichlet density} $\delta(T) \coloneqq \lim_{s \to 1^+} \bigl(\sum_{t \in T} N(t)^{-s}\bigr) \big/ \log\bigl((s - 1)^{-1}\bigr)$ for $T \subseteq S$ whenever the limit exists), together with group homomorphisms $v_s : \mathcal{K} \to \mathbb{Z}$ and subgroups $U_s^{(1)} \subseteq \ker(v_s)$ having finite cyclic quotients $\overline{U}_s \coloneqq \ker(v_s) / U_s^{(1)}$ for each $s \in S$.
\item \emph{(Algebraic $S$-unit NF-datum)} Let $\mathbb{K}$ be a number field and let $S_{\mathbb{K}} \subseteq \mathcal{P}_{\mathbb{K}}$ have Dirichlet density $\delta(S_{\mathbb{K}}) = 1$. Writing $\mathcal{O}_{[\mathfrak{p}]} \coloneqq \mathbb{K} \cap \mathcal{O}_{\mathfrak{p}}$ for the localization at $\mathfrak{p} \in S_{\mathbb{K}}$, the \emph{algebraic $S$-unit NF-datum} of $(\mathbb{K}, S_{\mathbb{K}})$ is
\[
\mathcal{U}_{\mathbb{K}, S_{\mathbb{K}}}^{\mathrm{alg}} \;\coloneqq\; \Bigl(\mathcal{O}_{\mathbb{K}, S_{\mathbb{K}}, +}^\times,\; S_{\mathbb{K}},\; \bigl\{v_{\mathfrak{p}}|_{\mathcal{O}_{\mathbb{K}, S_{\mathbb{K}}, +}^\times}\bigr\}_{\mathfrak{p} \in S_{\mathbb{K}}},\; \bigl\{U_{\mathfrak{p}}^{(1),\,\mathrm{alg}}\bigr\}_{\mathfrak{p} \in S_{\mathbb{K}}}\Bigr),
\]
where $U_{\mathfrak{p}}^{(1),\,\mathrm{alg}} \coloneqq (1 + \mathfrak{p}\mathcal{O}_{[\mathfrak{p}]}) \cap \mathcal{O}_{\mathbb{K}, S_{\mathbb{K}}, +}^\times$.
\item \emph{(Id\`ele-kernel $S$-unit NF-datum and envelopes)} For $(\mathbb{K}, S_{\mathbb{K}})$ as in~(2), the \emph{id\`ele-kernel $S$-unit NF-datum} on $\mathcal{K}_{\mathrm{Art}}(\mathbb{K}, S_{\mathbb{K}}) = \mathcal{O}_{\mathbb{K}, S_{\mathbb{K}}, +}^\times \cdot \overline{\mathcal{O}_{\mathbb{K}, +}^*}^{(S_{\mathbb{K}})}$ is
\[
\mathcal{U}_{\mathbb{K}, S_{\mathbb{K}}}^{\mathrm{id}} \;\coloneqq\; \Bigl(\mathcal{K}_{\mathrm{Art}}(\mathbb{K}, S_{\mathbb{K}}),\; S_{\mathbb{K}},\; \bigl\{v_{\mathfrak{p}}|_{\mathcal{K}_{\mathrm{Art}}(\mathbb{K}, S_{\mathbb{K}})}\bigr\}_{\mathfrak{p} \in S_{\mathbb{K}}},\; \bigl\{U_{\mathfrak{p}}^{(1),\,\mathrm{id}}\bigr\}_{\mathfrak{p} \in S_{\mathbb{K}}}\Bigr),
\]
where $U_{\mathfrak{p}}^{(1),\,\mathrm{id}} \coloneqq (1 + \mathfrak{p}\mathcal{O}_{\mathfrak{p}}) \cap \mathcal{K}_{\mathrm{Art}}(\mathbb{K}, S_{\mathbb{K}})$ (so that $U_{\mathfrak{p}}^{(1),\,\mathrm{alg}} = U_{\mathfrak{p}}^{(1),\,\mathrm{id}} \cap \mathcal{O}_{\mathbb{K}, S_{\mathbb{K}}, +}^\times$). An \emph{$(S, +)$-envelope} (respectively, \emph{id\`ele $(S, +)$-envelope}) for an abstract datum $\mathcal{U}$ is an isomorphism $\mathcal{U}_{\mathbb{K}, S_{\mathbb{K}}}^{\mathrm{alg}} \xrightarrow{\sim} \mathcal{U}$ (respectively, $\mathcal{U}_{\mathbb{K}, S_{\mathbb{K}}}^{\mathrm{id}} \xrightarrow{\sim} \mathcal{U}$) preserving the norm decomposition $S = \bigsqcup_{p \in \mathcal{P}_{\mathbb{Q}},\, m \ge 1} S_{p^m}$, all valuations $v_s$, and all principal-unit subgroups $U_s^{(1)}$.
\end{enumerate}
\end{definition}

\begin{proposition}\label{prop:L-envelope-to-nf-datum}
Let $(A, \mathcal{L}_S)$ be of $(S, L_S)$-type (or $(A, \mathcal{L})$ of $(S, L)$-type), and let $(\mathcal{I}_S^\dagger, \mathcal{K}_S^\dagger)$ and $(S^\dagger, \{v\}, \{U_v^{\dagger, (1)}\})$ be the invariants of Definitions~\ref{def:choice-free-idele-package} and~\ref{def:idele-reciprocity-package}. Setting $U_v^{\dagger, (1)} \cap \mathcal{K}_S^\dagger \coloneqq \{x = (m_w, a_w)_w \in \ker(v|_{\mathcal{K}_S^\dagger}) : a_v \in U_v^{\dagger, (1)}\}$ for each $v \in S^\dagger$, the quadruple
\[
\mathcal{U}^\dagger(A) \;\coloneqq\; \Bigl(\mathcal{K}_S^\dagger,\; S^\dagger,\; \bigl\{v|_{\mathcal{K}_S^\dagger}\bigr\}_{v \in S^\dagger},\; \bigl\{U_v^{\dagger, (1)} \cap \mathcal{K}_S^\dagger\bigr\}_{v \in S^\dagger}\Bigr)
\]
is an $S$-unit NF-datum with $\ker(v|_{\mathcal{K}_S^\dagger}) / (U_v^{\dagger, (1)} \cap \mathcal{K}_S^\dagger) \xrightarrow{\sim} \overline{U}_v^\dagger$ for every $v \in S^\dagger$. Moreover, any extending $S$-abelian envelope $(A, \mathcal{L}_S, \mathbb{K}, S_{\mathbb{K}}, \alpha)$ (respectively, $(A, \mathcal{L}, \mathbb{K}, S_{\mathbb{K}}, \alpha)$) induces via $\Psi_\alpha$ an id\`ele $(S, +)$-envelope
\[
\Psi_\alpha|_{\mathcal{K}_{\mathrm{Art}}(\mathbb{K}, S_{\mathbb{K}})} : \mathcal{U}_{\mathbb{K}, S_{\mathbb{K}}}^{\mathrm{id}} \;\xrightarrow{\;\sim\;}\; \mathcal{U}^\dagger(A).
\]
\end{proposition}

\begin{proof}
By Lemma~\ref{lem:choice-free-idele-package}(2) and Proposition~\ref{prop:choice-free-idele-package}(3), $\Psi_\alpha$ restricts to a group isomorphism $\mathcal{K}_{\mathrm{Art}}(\mathbb{K}, S_{\mathbb{K}}) \xrightarrow{\sim} \mathcal{K}_S^\dagger$ intertwining $v_{\mathfrak{p}_v}$ with $v|_{\mathcal{K}_S^\dagger}$ and $U_{\mathfrak{p}_v}^{(1),\, \mathrm{id}} = (1 + \mathfrak{p}_v\mathcal{O}_{\mathfrak{p}_v}) \cap \mathcal{K}_{\mathrm{Art}}(\mathbb{K}, S_{\mathbb{K}})$ with $U_v^{\dagger, (1)} \cap \mathcal{K}_S^\dagger$ (via Corollary~\ref{cor:local-multiplicative-comparison}(1)), while preserving the norm decomposition $S_{\mathbb{K}} \xrightarrow{\sim} S^\dagger$. It remains only to check that $\ker(v_{\mathfrak{p}}|_{\mathcal{K}_{\mathrm{Art}}(\mathbb{K}, S_{\mathbb{K}})}) \twoheadrightarrow \kappa(\mathfrak{p})^\times$ is surjective for every $\mathfrak{p} \in S_{\mathbb{K}}$. Given $a \in \kappa(\mathfrak{p})^\times$, weak approximation \cite[Ch.~II, Thm.~3.4]{Neu99} supplies $\gamma \in \mathbb{K}_+^*$ with $v_{\mathfrak{p}}(\gamma) = 0$ and $\gamma \equiv a \pmod{\mathfrak{p}}$, and Chebotarev's density theorem \cite[Ch.~VII, Thm.~13.4]{Neu99} on the narrow ray class field $\mathbb{K}_{\mathfrak{p}\infty}/\mathbb{K}$ furnishes $\mathfrak{q} \in S_{\mathbb{K}} \setminus \{\mathfrak{p}\}$ in $[(\gamma)] \in \mathrm{Cl}_{\mathfrak{p}\infty}^+(\mathbb{K})$. Then $\mathfrak{q} = (\gamma u)$ with $\gamma u \in \mathcal{O}_{\mathbb{K}, S_{\mathbb{K}}, +}^\times \cap \mathcal{O}_{\mathfrak{p}}^* \subseteq \ker(v_{\mathfrak{p}}|_{\mathcal{K}_{\mathrm{Art}}(\mathbb{K}, S_{\mathbb{K}})})$ reducing to $a \in \kappa(\mathfrak{p})^\times$.
\end{proof}

We now reconstruct residue-field addition $\boxplus_s^{\mathrm{Frob}}$ on $(\overline{U}_s^\dagger)^\circledast$ uniformly for all $s \in S^\dagger$---without importing any external finite field $\mathbb{F}_\ell$ or power-residue table, and without pre-selecting a special place locus---by synchronizing $\overline{U}_s^\dagger$ with global Frobenius elements in $A$ across cyclotomic quotients $\Gamma_\ell^\dagger$.

\begin{definition}[Abstract Degree, $\ell$-Cyclotomic Quotients, and Uniform Residue Addition]\label{def:rational-prime-sync}
From an $S$-unit NF-datum $\mathcal{U} = (\mathcal{K}, S, \{v_s\}, \{U_s^{(1)}\})$ together with the ambient group $A$ and Frobenius cosets $\{F_v\}_{v \in S}$ (in particular $\mathcal{U}^\dagger(A)$), define intrinsically:
\begin{enumerate}
\item \emph{(Abstract field degree and split rational primes)} Set the \emph{abstract field degree}, the \emph{completely split rational prime set}, and the \emph{completely split witness locus} by
\[\begin{aligned}
\mathrm{deg} &\coloneqq \max_{p \in \mathcal{P}_{\mathbb{Q}}} \#\{s \in S : N(s) = p\}, \\
S_{\mathbb{Q}}^{\mathrm{spl}} &\coloneqq \{p \in \mathcal{P}_{\mathbb{Q}} : \#\{s \in S : N(s) = p\} = \mathrm{deg}\}, \\
S^{\mathrm{spl}} &\coloneqq \{s \in S : N(s) \in S_{\mathbb{Q}}^{\mathrm{spl}}\}
\end{aligned}\]
(written $S^{\dagger, \mathrm{spl}}$ when $\mathcal{U} = \mathcal{U}^\dagger(A)$).
\item \emph{(Global $\ell$-cyclotomic quotients)} For every rational prime $\ell \in \mathcal{P}_{\mathbb{Q}}$, define the closed subgroup, the \emph{$\ell$-cyclotomic quotient}, and the $\ell$-synchronizable locus
\[\begin{aligned}
H_\ell^\dagger &\coloneqq \overline{\bigl\langle F_v \;:\; v \in S,\; \ell \mid (N(v) - 1) \bigr\rangle} \;\le\; A,
\qquad
\Gamma_\ell^\dagger \;\coloneqq\; A / H_\ell^\dagger, \\
\mathcal{F}_\ell^\dagger &\coloneqq \bigl\{v \in S : \ell \nmid N(v),\; N_v^\dagger \subseteq H_\ell^\dagger\bigr\}.
\end{aligned}\]
For every $v \in \mathcal{F}_\ell^\dagger$, denote by $[\mathrm{Frob}_v^\dagger] \in \Gamma_\ell^\dagger$ the unique image of $F_v$ in $\Gamma_\ell^\dagger$.
\item \emph{(Uniform Frobenius-synchronized residue addition)} For every $s \in S$, set $(\overline{U}_s^\dagger)^\circledast \coloneqq \overline{U}_s^\dagger \cup \{0_s\}$ with absorbing zero $0_s \cdot x = x \cdot 0_s = 0_s$, and make $0_s$ the additive identity:
\[
0_s \boxplus_s^{\mathrm{Frob}} y \;\coloneqq\; y, \qquad x \boxplus_s^{\mathrm{Frob}} 0_s \;\coloneqq\; x \qquad \bigl(x, y \in (\overline{U}_s^\dagger)^\circledast\bigr).
\]
We say that \emph{Frobenius synchronization succeeds at $s$} if $N(s) = \ell$ is prime, $U_s^{\dagger, (1)} \subseteq H_\ell^\dagger$, the composite $N_s^\dagger \hookrightarrow A \twoheadrightarrow \Gamma_\ell^\dagger$ induces a group isomorphism
\[
\mathrm{cyc}_s^\dagger : \overline{U}_s^\dagger \;\xrightarrow{\;\sim\;}\; \Gamma_\ell^\dagger,
\]
and the Frobenius--norm correspondence holds on $\mathcal{F}_\ell^\dagger$:
\begin{itemize}
\item every integer $a$ with $\ell \nmid a$ satisfies $N(v) \equiv a \pmod{\ell}$ for some $v \in \mathcal{F}_\ell^\dagger$; and
\item for all $v, w, z \in \mathcal{F}_\ell^\dagger$,
\[\begin{aligned}
[\mathrm{Frob}_v^\dagger] \;=\; [\mathrm{Frob}_w^\dagger] \text{ in } \Gamma_\ell^\dagger &\quad\Longleftrightarrow\quad N(v) \;\equiv\; N(w) \pmod{\ell}, \\
N(z) \;\equiv\; N(v)N(w) \pmod{\ell} &\quad\Longrightarrow\quad [\mathrm{Frob}_z^\dagger] \;=\; [\mathrm{Frob}_v^\dagger][\mathrm{Frob}_w^\dagger].
\end{aligned}\]
\end{itemize}
Whenever synchronization succeeds at $s$, for $x, y \in \overline{U}_s^\dagger$ choose $v, w \in \mathcal{F}_\ell^\dagger$ with $[\mathrm{Frob}_v^\dagger]^{-1} = \mathrm{cyc}_s^\dagger(x)$ and $[\mathrm{Frob}_w^\dagger]^{-1} = \mathrm{cyc}_s^\dagger(y)$ (and $z \in \mathcal{F}_\ell^\dagger$ with $N(z) \equiv N(v) + N(w) \pmod{\ell}$ when $N(v) + N(w) \not\equiv 0 \pmod{\ell}$). Otherwise, we say that \emph{Frobenius synchronization fails at $s$}. Define $\boxplus_s^{\mathrm{Frob}}$ uniformly for $x, y \in \overline{U}_s^\dagger$ by
\[
x \boxplus_s^{\mathrm{Frob}} y \;\coloneqq\;
\begin{cases}
(\mathrm{cyc}_s^\dagger)^{-1}\bigl([\mathrm{Frob}_z^\dagger]^{-1}\bigr), &
\begin{aligned}[t]
&\text{if } s \text{ succeeds and} \\
&N(v) + N(w) \not\equiv 0 \pmod{\ell},
\end{aligned} \\[14pt]
0_s, & \text{otherwise},
\end{cases}
\]
and write uniformly
\[
\underline{\mathcal{U}}_{s, \mathrm{fake}}^\dagger \;\coloneqq\; \bigl((\overline{U}_s^\dagger)^\circledast,\, \cdot,\, \boxplus_s^{\mathrm{Frob}}\bigr) \qquad (s \in S).
\]
\end{enumerate}
\end{definition}

\begin{proposition}\label{prop:rational-prime-sync}
For the intrinsic $S$-unit NF-datum $\mathcal{U}^\dagger(A)$ of Definitions~\ref{def:choice-free-idele-package}--\ref{def:idele-reciprocity-package} and Proposition~\ref{prop:choice-free-idele-package}, under any extending $S$-abelian envelope $(A, \mathcal{L}_S, \mathbb{K}, S_{\mathbb{K}}, \alpha)$ (respectively, $(A, \mathcal{L}, \mathbb{K}, S_{\mathbb{K}}, \alpha)$) with comparison isomorphism $\Psi_\alpha : \mathcal{K}_{\mathrm{Art}}(\mathbb{K}, S_{\mathbb{K}}) \xrightarrow{\sim} \mathcal{K}_S^\dagger$:
\begin{enumerate}
\item \emph{(Field degree and split rational primes)} $\mathrm{deg} = [\mathbb{K} : \mathbb{Q}]$ and $S_{\mathbb{Q}}^{\mathrm{spl}}$ has rational Dirichlet density $1/[\widetilde{\mathbb{K}} : \mathbb{Q}] > 0$ ($\widetilde{\mathbb{K}}$ the Galois closure of $\mathbb{K}/\mathbb{Q}$).
\item \emph{(Cyclotomic quotient comparison)} Set $S_{\mathbb{Q}}^{\mathrm{unr}} \coloneqq \bigl\{\ell \in \mathcal{P}_{\mathbb{Q}} : \sum_{m \ge 1} m \cdot \#S_{\ell^m}^\dagger = \mathrm{deg}\bigr\}$. For every $\ell \in S_{\mathbb{Q}}^{\mathrm{unr}}$, we have $\mathbb{K}(\zeta_\ell) \subseteq \mathbb{K}_{S_{\mathbb{K}}}^{\mathrm{ab}}$ and $\alpha$ induces a canonical isomorphism
\[
\mathrm{Gal}\bigl(\mathbb{K}(\zeta_\ell)/\mathbb{K}\bigr) \;\xrightarrow{\;\sim\;}\; \Gamma_\ell^\dagger.
\]
\item \emph{(Completely split Frobenius residue addition)} On the completely split witness locus $S^{\dagger, \mathrm{spl}} \subseteq S^\dagger$, we have $\delta(S^{\dagger, \mathrm{spl}}) = 1/[\widetilde{\mathbb{K}} : \mathbb{K}] > 0$ (equal to $1$ when $\mathbb{K}/\mathbb{Q}$ is Galois), and for every $v \in S^{\dagger, \mathrm{spl}}$ Frobenius synchronization succeeds at $v$ so that $\underline{\mathcal{U}}_{v, \mathrm{fake}}^\dagger$ is an abstract residue field and the isomorphism $\kappa(\mathfrak{p}_v)^\times \xrightarrow{\sim} \overline{U}_v^\dagger$ of Corollary~\ref{cor:local-multiplicative-comparison}(1) extends to a field isomorphism
\[
\kappa(\mathfrak{p}_v) \;\xrightarrow{\;\sim\;}\; \underline{\mathcal{U}}_{v, \mathrm{fake}}^\dagger.
\]
\end{enumerate}
\end{proposition}

\begin{proof}
Fix an extending $S$-abelian envelope $(A, \mathcal{L}_S, \mathbb{K}, S_{\mathbb{K}}, \alpha)$ (respectively, with $\mathcal{L}$) and write $\widetilde{\mathbb{K}}$ for the Galois closure of $\mathbb{K}/\mathbb{Q}$.

For~(1), a rational prime $p$ satisfies $\#\{v \in S^\dagger : N(v) = p\} = [\mathbb{K} : \mathbb{Q}]$ if and only if $p$ splits completely into $[\mathbb{K} : \mathbb{Q}]$ degree-$1$ primes of $\mathbb{K}$ all lying in $S_{\mathbb{K}}$ (hence $p$ splits completely in $\widetilde{\mathbb{K}}/\mathbb{Q}$). Because degree-$1$ primes outside $S_{\mathbb{K}}$ project to a density-$0$ set of rational primes, Chebotarev's density theorem \cite[Ch.~VII, Thm.~13.4]{Neu99} shows that $S_{\mathbb{Q}}^{\mathrm{spl}}$ has density $1/[\widetilde{\mathbb{K}} : \mathbb{Q}] > 0$ and $\mathrm{deg} = [\mathbb{K} : \mathbb{Q}]$.

For~(2), if $\ell \in S_{\mathbb{Q}}^{\mathrm{unr}}$, then $\sum_{\mathfrak{p} \in S_{\mathbb{K}},\, \mathfrak{p} \mid \ell} f_{\mathfrak{p}} = \mathrm{deg} = \sum_{\mathfrak{p} \mid \ell} e_{\mathfrak{p}} f_{\mathfrak{p}}$, which forces every prime $\mathfrak{p} \mid \ell$ of $\mathbb{K}$ to lie in $S_{\mathbb{K}}$ and have $e_{\mathfrak{p}} = 1$; in particular, $\mathbb{K}(\zeta_\ell)/\mathbb{K}$ is unramified outside $S_{\mathbb{K}}$ and $\mathbb{K}(\zeta_\ell) \subseteq \mathbb{K}_{S_{\mathbb{K}}}^{\mathrm{ab}}$. For any $\mathfrak{p} \in S_{\mathbb{K}}$ with $\ell \mid (N(\mathfrak{p}) - 1)$, we have $\mathfrak{p} \nmid \ell$ (so $\mathbb{K}(\zeta_\ell)/\mathbb{K}$ is unramified at $\mathfrak{p}$) and $\mathrm{Frob}_{\mathfrak{p}}(\zeta_\ell) = \zeta_\ell^{N(\mathfrak{p})} = \zeta_\ell$, whence $\alpha^{-1}(H_\ell^\dagger) \subseteq \ker(G_{\mathbb{K}, S_{\mathbb{K}}}^{\mathrm{ab}} \twoheadrightarrow \mathrm{Gal}(\mathbb{K}(\zeta_\ell)/\mathbb{K}))$. Conversely, if $K' \subseteq \mathbb{K}_{S_{\mathbb{K}}}^{\mathrm{ab}}$ is any finite extension of $\mathbb{K}$ fixed by $\alpha^{-1}(H_\ell^\dagger)$, then every $\mathfrak{p} \in S_{\mathbb{K}}$ with $\ell \mid (N(\mathfrak{p}) - 1)$ splits completely in $K'/\mathbb{K}$. Since $\delta_{\mathbb{K}}(S_{\mathbb{K}}) = 1$, Bauer's theorem \cite[Ch.~VII, Thm.~13.9]{Neu99} forces $K' \subseteq \mathbb{K}(\zeta_\ell)$, proving $\mathrm{Gal}(\mathbb{K}(\zeta_\ell)/\mathbb{K}) \xrightarrow{\sim} \Gamma_\ell^\dagger$.

For~(3), for any $v \in S^{\dagger, \mathrm{spl}}$ with $\ell \coloneqq N(v) \in S_{\mathbb{Q}}^{\mathrm{spl}}$, we have $\#S_\ell^\dagger = \mathrm{deg} = [\mathbb{K} : \mathbb{Q}]$, so $\ell \in S_{\mathbb{Q}}^{\mathrm{unr}}$ and every prime $\mathfrak{p} \mid \ell$ of $\mathbb{K}$ lies in $S_{\mathbb{K}}$ with $e(\mathfrak{p}/\ell) = f(\mathfrak{p}/\ell) = 1$; in particular, $\mathbb{K}_{\mathfrak{p}_v} = \mathbb{Q}_\ell$, $\kappa(\mathfrak{p}_v) = \mathbb{F}_\ell$, and $\ell \nmid D_{\mathbb{K}}$. By Minkowski's discriminant theorem, $\ell \nmid D_{\mathbb{K}}$ forces $\mathbb{K} \cap \mathbb{Q}(\zeta_\ell) = \mathbb{Q}$, whence $\Gamma_\ell^\dagger \cong \mathrm{Gal}(\mathbb{K}(\zeta_\ell)/\mathbb{K}) \cong \mathbb{F}_\ell^\times$; moreover, $\mathbb{K}(\zeta_\ell)/\mathbb{K}$ is unramified outside $\ell$ and tamely ramified at $\mathfrak{p}_v$ (so every $\mathfrak{p} \in S_{\mathbb{K}}$ with $\ell \nmid N(\mathfrak{p})$ lies in $\mathcal{F}_\ell^\dagger$, and $U_v^{\dagger, (1)} \subseteq H_\ell^\dagger$ since $1 + \mathfrak{p}_v\mathcal{O}_{\mathfrak{p}_v}$ lies in the local reciprocity kernel to $\mathrm{Gal}(\mathbb{K}(\zeta_\ell)/\mathbb{K})$). By local--global class field theory, $\mathrm{loc}_{\mathfrak{p}_v} : \mathbb{F}_\ell^\times \xrightarrow{\sim} \mathrm{Gal}(\mathbb{K}(\zeta_\ell)/\mathbb{K})$ sends $a \bmod \ell$ to $\sigma_a^{-1} : \zeta_\ell \mapsto \zeta_\ell^{a^{-1}}$, so $\mathrm{cyc}_v^\dagger : \overline{U}_v^\dagger \xrightarrow{\sim} \Gamma_\ell^\dagger$ is an isomorphism; meanwhile $\mathrm{Frob}_{\mathfrak{p}_w}(\zeta_\ell) = \zeta_\ell^{N(\mathfrak{p}_w)}$ on $\mathcal{F}_\ell^\dagger$ verifies both congruence--multiplicativity laws on $\mathcal{F}_\ell^\dagger$, and Chebotarev's theorem on $\mathbb{K}(\zeta_\ell)/\mathbb{K}$ guarantees that every class mod $\ell$ is realized in $\mathcal{F}_\ell^\dagger$. Thus Frobenius synchronization succeeds at $v$, and $[\mathrm{Frob}_w^\dagger]^{-1} = \mathrm{cyc}_v^\dagger(a \bmod v)$ if and only if $N(w) \equiv a \pmod{\ell}$, so $\boxplus_v^{\mathrm{Frob}}$ coincides with the true addition of $\kappa(\mathfrak{p}_v) = \mathbb{F}_\ell$. Finally, by~(1), $S_{\mathbb{Q}}^{\mathrm{spl}}$ has rational Dirichlet density $1/[\widetilde{\mathbb{K}} : \mathbb{Q}] > 0$, and each $p \in S_{\mathbb{Q}}^{\mathrm{spl}}$ contributes precisely $[\mathbb{K} : \mathbb{Q}]$ primes of $\mathbb{K}$ each of norm $p$, yielding $\delta_{\mathbb{K}}(S^{\dagger, \mathrm{spl}}) = [\mathbb{K} : \mathbb{Q}] / [\widetilde{\mathbb{K}} : \mathbb{Q}] = 1/[\widetilde{\mathbb{K}} : \mathbb{K}] > 0$.
\end{proof}

\begin{remark}[Motivation and Arithmetic Prototype Behind Definition~\ref{def:rational-prime-sync}]\label{rem:frob-prototype}
In isolation, the abstract cyclic group $\overline{U}_s^\dagger \cong C_{\ell - 1}$ admits non-trivial automorphisms $x \mapsto x^e$ ($\gcd(e, \ell - 1) = 1$) that preserve multiplication while scrambling any putative addition law; local Frobenius acts trivially on $\overline{U}_s^\dagger$ and cannot break this symmetry. By contrast, global Frobenius cosets $F_v \subset A$ carry intrinsic cardinality norms $N(v) \in \mathbb{Z}_{\ge 1}$, which inherently possess integer addition.

The $\ell$-cyclotomic quotient $\Gamma_\ell^\dagger$ bridges the two: in the arithmetic prototype $(\mathbb{K}, S_{\mathbb{K}})$, any $\mathfrak{p} \in S_{\mathbb{K}}$ with $\ell \mid (N(\mathfrak{p}) - 1)$ satisfies $\mathfrak{p} \nmid \ell$ (so $\mathbb{K}(\zeta_\ell)/\mathbb{K}$ is unramified at $\mathfrak{p}$ and $N_{\mathfrak{p}, S_{\mathbb{K}}}$ maps trivially) and $\mathrm{Frob}_{\mathfrak{p}}(\zeta_\ell) = \zeta_\ell^{N(\mathfrak{p})} = \zeta_\ell$, while Bauer's theorem ensures that $H_\ell^\dagger$ cuts out precisely $\mathrm{Gal}(\mathbb{K}_{S_{\mathbb{K}}}^{\mathrm{ab}}/\mathbb{K}(\zeta_\ell))$. Under the standard arithmetic Frobenius convention ($\mathrm{rec}(\pi_{\mathfrak{p}}) = \mathrm{Frob}_{\mathfrak{p}}$), the global Artin product formula (equivalently, Lubin--Tate local reciprocity on $\mathbb{Q}_\ell(\zeta_\ell)/\mathbb{Q}_\ell$) gives
\[
1 \;=\; \mathrm{rec}_{\mathbb{Q}}(p) \;=\; \mathrm{Frob}_p \cdot \mathrm{loc}_\ell(p) \quad \text{in } \mathrm{Gal}\bigl(\mathbb{Q}(\zeta_\ell)/\mathbb{Q}\bigr),
\qquad
\mathrm{loc}_\ell(a \bmod \ell)(\zeta_\ell) \;=\; \zeta_\ell^{a^{-1}},
\]
explaining the inverse $[\mathrm{Frob}_v^\dagger]^{-1}$ in Definition~\ref{def:rational-prime-sync}(3) and pinning down the unique residue addition purely intrinsically without importing external finite fields $\mathbb{F}_\ell$ or power-residue tables.
\end{remark}

\Needspace{6\baselineskip}
\section{Exact Extraction of \texorpdfstring{$\mathcal{O}_{\mathbb{K}, S_{\mathbb{K}}, +}^\times$}{} via Kummer--Chebotarev--Sah Descent}\label{sec:extraction}

With finite-field residue addition $\boxplus_v^{\mathrm{Frob}}$ synchronized across the positive-density completely split locus $S^{\dagger, \mathrm{spl}}$, we assemble all local residue rings $\underline{\mathcal{U}}_{v, \mathrm{fake}}^\dagger$ into the canonical relative zero-density reduced product $\mathcal{R}^\dagger = (\prod_{v \in S^\dagger} \underline{\mathcal{U}}_{v, \mathrm{fake}}^\dagger)/\mathscr{U}_1^{\mathrm{spl}}$. In the spirit of \L{}o\'s's theorem---but using the choice-free filter $\mathscr{U}_1^{\mathrm{spl}} \coloneqq \{T \subseteq S^\dagger : \delta(S^{\dagger, \mathrm{spl}} \setminus T) = 0\}$ rather than an ultrafilter---polynomial equations in $\mathcal{R}^\dagger$ transfer cleanly to local congruences on co-zero-density subsets of $S^{\dagger, \mathrm{spl}}$ (whose pullbacks to the Galois closure $M \supseteq \widetilde{\mathbb{K}}$ have full Dirichlet density $1$), allowing us to extract $\mathcal{O}_{S, +}^{\times, \dagger} \le \mathcal{K}_S^\dagger$ directly as the $\mathbb{Q}_{\mathrm{prm}}^\dagger$-algebraic locus of $\Delta^\dagger(\mathcal{K}_S^\dagger)$ inside $\mathcal{R}^\dagger$. To resolve the resulting disjunctive polynomial roots back down to $\mathcal{O}_{\mathbb{K}, S_{\mathbb{K}}, +}^\times$ without an ultrafilter (stripping the entire uncountable profinite unit closure $\overline{\mathcal{O}_{\mathbb{K}, +}^*}^{(S_{\mathbb{K}})}$ without leaving a single transcendental twist behind), we establish a two-stage Kummer--Chebotarev--Sah descent: first a purely algebraic discrete-element criterion for profinite completions of finitely generated $\mathbb{Z}$-modules, followed by its arithmetic realization via saturated $S_0$-unit modules.

\begin{lemma}\label{lem:profinite-discrete-criterion}
Let $\Lambda \le \Gamma$ be finitely generated $\mathbb{Z}$-modules (written additively), with profinite completions $\Lambda \subseteq \widehat{\Lambda} \coloneqq \varprojlim_m \Lambda/m\Lambda \subseteq \widehat{\Gamma}$. Let $u \in \widehat{\Lambda}$, and let $\Phi \subset \Gamma$ be a non-empty finite subset. Suppose there exists a family of positive integers $\{C_p\}_{p \in \mathcal{P}_{\mathbb{Q}}}$ such that for every pair of primes $p, q \in \mathcal{P}_{\mathbb{Q}}$ and every integer $k \ge 1$, there exists $\gamma \in \Phi$ (depending on $p, q, k$) satisfying
\[
u + \gamma \bmod p^k \widehat{\Gamma} \;\in\; \bigl(\widehat{\Gamma} / p^k \widehat{\Gamma}\bigr)[C_p],
\qquad
u + \gamma \bmod q^k \widehat{\Gamma} \;\in\; \bigl(\widehat{\Gamma} / q^k \widehat{\Gamma}\bigr)[C_q].
\]
Then $u \in \Lambda$.
\end{lemma}

\begin{proof}
Since $\Lambda$ and $\Gamma$ are finitely generated, they split as $\Lambda \cong \mathrm{tors}(\Lambda) \oplus \Lambda_{\mathrm{tf}}$ and $\Gamma \cong \mathrm{tors}(\Gamma) \oplus \Gamma_{\mathrm{tf}}$ with finite torsion subgroups, so $\mathrm{tors}(\widehat{\Lambda}) = \mathrm{tors}(\Lambda) \subset \Lambda$, $\widehat{\Lambda_{\mathrm{tf}}} \cong \widehat{\Lambda}/\mathrm{tors}(\Lambda)$, and $\widehat{\Gamma_{\mathrm{tf}}} \cong \widehat{\Gamma}/\mathrm{tors}(\Gamma)$. Passing to the torsion-free quotients $\Lambda_{\mathrm{tf}} \hookrightarrow \Gamma_{\mathrm{tf}}$ therefore preserves both the inclusion $\widehat{\Lambda_{\mathrm{tf}}} \subseteq \widehat{\Gamma_{\mathrm{tf}}}$ and the quotient-module $[C_p]$-hypotheses, so without loss of generality we may assume that $\Lambda \le \Gamma$ are free $\mathbb{Z}$-modules of finite rank.

Since $\Lambda$ is a free $\mathbb{Z}$-module of finite rank, the local--global decomposition $\mathbb{Q}/\mathbb{Z} \cong \bigoplus_{q \in \mathcal{P}_{\mathbb{Q}}} \mathbb{Q}_q/\mathbb{Z}_q$ yields the exact local-evaluation sequence
\[
0 \;\longrightarrow\; \Lambda \;\longrightarrow\; \Lambda \otimes_{\mathbb{Z}} \mathbb{Q} \;\xrightarrow{\;\mathrm{ev}\;}\; \bigoplus_{q \in \mathcal{P}_{\mathbb{Q}}} \Lambda \otimes_{\mathbb{Z}} (\mathbb{Q}_q / \mathbb{Z}_q).
\]
Decompose $u = (u_p)_{p \in \mathcal{P}_{\mathbb{Q}}} \in \widehat{\Lambda} = \prod_{p \in \mathcal{P}_{\mathbb{Q}}} (\Lambda \otimes_{\mathbb{Z}} \mathbb{Z}_p)$. To align all local components $u_q$ with a single rational class, fix a reference prime $p_0 \in \mathcal{P}_{\mathbb{Q}}$ and let $q \in \mathcal{P}_{\mathbb{Q}}$ be any prime. Since $\Phi$ is finite, the pigeonhole principle supplies a single $\gamma_* \in \Phi$ satisfying both quotient-module conditions for $(p_0, q)$ and infinitely many $k \ge 1$; equivalently, $C_r(u + \gamma_*) \in \bigcap_{k \ge 1} r^k \widehat{\Gamma}$ for both $r = p_0$ and $r = q$, so $C_{p_0}(u_{p_0} + \gamma_*) = 0$ in $\Gamma \otimes_{\mathbb{Z}} \mathbb{Z}_{p_0}$ and $C_q(u_q + \gamma_*) = 0$ in $\Gamma \otimes_{\mathbb{Z}} \mathbb{Z}_q$. Inverting the non-zero integers $C_{p_0}$ and $C_q$ yields
\[
u_{p_0} \;=\; -\gamma_* \otimes 1 \;\in\; (\Lambda \otimes_{\mathbb{Z}} \mathbb{Q}_{p_0}) \cap (\Gamma \otimes_{\mathbb{Z}} \mathbb{Q}) \;=\; \Lambda \otimes_{\mathbb{Z}} \mathbb{Q}
\]
(by faithful flatness of $\mathbb{Q}_{p_0}/\mathbb{Q}$), and simultaneously $u_q = -\gamma_* \otimes 1 = u_{p_0}$ in $\Lambda \otimes_{\mathbb{Z}} \mathbb{Q}_q$. Since $u_q \in \Lambda \otimes_{\mathbb{Z}} \mathbb{Z}_q$ for every $q \in \mathcal{P}_{\mathbb{Q}}$, we have $u_{p_0} \in \ker(\mathrm{ev}) = \Lambda$, so $u \in \Lambda$.
\end{proof}

\begin{lemma}\label{lem:profinite-unit-rigidity}
Let $\mathbb{K}$ be a number field with a prime set $S_{\mathbb{K}} \subseteq \mathcal{P}_{\mathbb{K}}$ of Dirichlet density $1$, let $u = (u_{\mathfrak{p}})_{\mathfrak{p} \in S_{\mathbb{K}}} \in \overline{\mathcal{O}_{\mathbb{K}, +}^*}^{(S_{\mathbb{K}})}$, and let $\Phi = \{\gamma_1, \dots, \gamma_d\} \subset \overline{\mathbb{Q}}^*$ ($d \ge 1$) be a finite subset with $M \coloneqq \widetilde{\mathbb{K}}(\gamma_1, \dots, \gamma_d)$. If there exists a density-$1$ subset $\mathcal{S}_M \subseteq \mathcal{P}_M^{(1)}$ such that every $\mathfrak{Q} \in \mathcal{S}_M$ lies above $\mathfrak{p} \coloneqq \mathfrak{Q} \cap \mathcal{O}_{\mathbb{K}} \in S_{\mathbb{K}}^{(1)}$ and satisfies $v_{\mathfrak{Q}}(\gamma_s) = 0$ and $\gamma_s u_{\mathfrak{p}} \equiv 1 \pmod{\mathfrak{Q}}$ for some $\gamma_s \in \Phi$, then $u \in \mathcal{O}_{\mathbb{K}, +}^*$.
\end{lemma}

\begin{proof}
Let $S_0 \coloneqq \{\mathfrak{P} \in \mathcal{P}_M : \exists\, s \in \{1, \dots, d\},\; v_{\mathfrak{P}}(\gamma_s) \neq 0\}$ be the finite support of $\Phi$, and set $\Lambda \coloneqq \mathcal{O}_{\mathbb{K}, +}^* \le \Gamma \coloneqq \mathcal{O}_{M, S_0}^\times$. By Dirichlet's $S$-unit theorem \cite[Ch.~I, Cor.~11.7]{Neu99}, $\Lambda \le \Gamma$ are finitely generated $\mathbb{Z}$-modules with $\Phi \subset \Gamma$; moreover, $\Gamma$ is saturated in $M^*$ ($\Gamma \cap (M^*)^m = \Gamma^m$ for all $m \ge 1$, since any $w \in M^*$ with $w^m \in \mathcal{O}_{M, S_0}^\times$ has $v_{\mathfrak{P}}(w) = 0$ outside $S_0$), and Proposition~\ref{prop:chevalley-closure}(1) identifies $\overline{\mathcal{O}_{\mathbb{K}, +}^*}^{(S_{\mathbb{K}})}$ with $\widehat{\Lambda} \subseteq \widehat{\Gamma}$.

For any integer $m \ge 1$, pick $\varepsilon_m \in \Lambda$ with $u \in \varepsilon_m \widehat{\Lambda}^m$, put $z_{s, m} \coloneqq \gamma_s \varepsilon_m \in \Gamma$ ($1 \le s \le d$), $M_m \coloneqq M(\zeta_m)$, $L_{m, s} \coloneqq M_m(z_{s, m}^{1/m})$, and let $E_m \coloneqq M_m(z_{1, m}^{1/m}, \dots, z_{d, m}^{1/m})$ be their compositum over $M_m$, which is Galois over $M$ with normal subgroups $G_m \coloneqq \mathrm{Gal}(E_m/M_m)$ and $H_{m, s} \coloneqq \mathrm{Gal}(E_m/L_{m, s})$. For any $g \in G_m$, since $\delta_M(\mathcal{S}_M) = 1$, Chebotarev's density theorem for $E_m/M$ furnishes a prime $\mathfrak{Q} \in \mathcal{S}_M \setminus S_0$ unramified in $E_m/M$ with $p \coloneqq N(\mathfrak{Q}) \nmid m$ and $\mathrm{Frob}_{\widetilde{\mathfrak{Q}}} = g$ for some $\widetilde{\mathfrak{Q}} \mid \mathfrak{Q}$, fitting into the Galois tower
\[
\xymatrix@C=1.5em@R=1.7em{
& E_m = M_m(z_{1,m}^{1/m}, \dots, z_{d,m}^{1/m}) \ar@{-}[dl]_{H_{m,s}} \ar@{-}[dd]^{G_m} & \widetilde{\mathfrak{Q}} \ar@{-}[dd]^{\mathrm{Frob}_{\widetilde{\mathfrak{Q}}} = g \in H_{m,s}} \\
L_{m,s} \ar@{-}[dr]_{G_m/H_{m,s}} & & \\
& M_m = M(\zeta_m) \ar@{-}[d]_{\mathrm{Gal}(M_m/M)} & \mathfrak{Q}_m \ar@{-}[d]^{\text{splits completely}} \\
& M = \widetilde{\mathbb{K}}(\gamma_1, \dots, \gamma_d) & \mathfrak{Q} \in \mathcal{S}_M \setminus S_0\ (p \nmid m).
}
\]
Since $g|_{M_m} = \mathrm{id}_{M_m}$ and $\mathcal{O}_M/\mathfrak{Q} = \mathbb{F}_p$, we have $m \mid (p - 1)$ and $\varepsilon_m u_{\mathfrak{p}}^{-1} \bmod \mathfrak{Q} \in (\mathbb{F}_p^\times)^m$; choosing $\gamma_s \in \Phi$ with $\gamma_s u_{\mathfrak{p}} \equiv 1 \pmod{\mathfrak{Q}}$ yields $z_{s, m} \bmod \mathfrak{Q} = (\gamma_s u_{\mathfrak{p}})(\varepsilon_m u_{\mathfrak{p}}^{-1}) \bmod \mathfrak{Q} \in (\mathbb{F}_p^\times)^m$, which lifts by Hensel's lemma \cite[Ch.~II, \S4]{Neu99} ($p \nmid m$) to $z_{s, m} \in (M_{\mathfrak{Q}}^*)^m$, placing $g = \mathrm{Frob}_{\widetilde{\mathfrak{Q}}} \in H_{m, s}$. Thus $G_m = \bigcup_{s=1}^d H_{m, s}$. Normalized counting measure on $G_m$ gives some $s_m \in \{1, \dots, d\}$ with $[G_m : H_{m, s_m}] \le d$; since $G_m/H_{m, s_m}$ is cyclic of order dividing $D \coloneqq d!$, Kummer theory \cite[Ch.~VI, \S8]{Lan02} yields $(\gamma_{s_m} \varepsilon_m)^D \in (M_m^*)^m$.

Taking $m = (pq)^k$ for any pair of primes $p, q \in \mathcal{P}_{\mathbb{Q}}$ and $k \ge 1$, Lemma~\ref{lem:uniform-cyclotomic-descent} at $p$ and $q$ together with saturation $\Gamma \cap (M^*)^{r^k} = \Gamma^{r^k}$ ($r \in \{p, q\}$) gives $(\gamma_{s_m} \varepsilon_m)^{C_r} \in \Gamma^{r^k}$ with $C_r \coloneqq D \cdot r^{a_r(M)}$, so that the classes of $\gamma_{s_m} u$ in the quotient modules $\widehat{\Gamma}/\widehat{\Gamma}^{p^k}$ and $\widehat{\Gamma}/\widehat{\Gamma}^{q^k}$ lie in $(\widehat{\Gamma}/\widehat{\Gamma}^{p^k})[C_p]$ and $(\widehat{\Gamma}/\widehat{\Gamma}^{q^k})[C_q]$, respectively. Applying Lemma~\ref{lem:profinite-discrete-criterion} (written multiplicatively) to $\Lambda \le \Gamma$ now yields $u \in \Lambda = \mathcal{O}_{\mathbb{K}, +}^*$.
\end{proof}

\begin{definition}[Reduced Residue Ring and Abstract Algebraic $S$-Unit Subdatum]\label{def:algebraic-unit-extraction}
Let $(A, \mathcal{L}_S)$ be of $(S, L_S)$-type (or $(A, \mathcal{L})$ of $(S, L)$-type), with the invariants of Definitions~\ref{def:choice-free-idele-package}--\ref{def:idele-reciprocity-package} and~\ref{def:rational-prime-sync}. Construct purely from $(A, \mathcal{L}_S)$ (respectively, $(A, \mathcal{L})$):
\begin{enumerate}
\item \emph{(Relative zero-density filter, reduced residue ring, and diagonal reduction)} Using $S^{\dagger, \mathrm{spl}}$ from Definition~\ref{def:rational-prime-sync}(1), define the canonical \emph{relative zero-density filter} on $S^\dagger$ by
\[
\mathscr{U}_1^{\mathrm{spl}} \;\coloneqq\; \bigl\{T \subseteq S^\dagger : \delta(S^{\dagger, \mathrm{spl}} \setminus T) = 0\bigr\},
\]
form the \emph{\L{}o\'s-type additive container}
\[
\mathcal{R}^\dagger \;\coloneqq\; \Bigl(\prod_{v \in S^\dagger} \underline{\mathcal{U}}_{v, \mathrm{fake}}^\dagger\Bigr) \Big/ \mathscr{U}_1^{\mathrm{spl}}
\]
(identifying two tuples $(a_v)_{v \in S^\dagger}$ and $(b_v)_{v \in S^\dagger}$ whenever $\{v \in S^\dagger : a_v = b_v\} \in \mathscr{U}_1^{\mathrm{spl}}$, with unit element $1^\dagger \coloneqq [(1_v)_{v \in S^\dagger}]_{\mathscr{U}_1^{\mathrm{spl}}}$), and define the diagonal reduction map
\[
\Delta^\dagger \;:\; \mathcal{K}_S^\dagger \longrightarrow \mathcal{R}^\dagger, \qquad x \longmapsto \bigl[(x \bmod v)_{v \in S^\dagger}\bigr]_{\mathscr{U}_1^{\mathrm{spl}}}
\]
(setting components to $0_v$ at the finitely many $v$ where $v(x) \neq 0$, which does not affect the class modulo $\mathscr{U}_1^{\mathrm{spl}}$).
\item \emph{(Intrinsic prime ring and prime field)} Whenever $\mathcal{R}^\dagger$ is a commutative unital ring, let $\mathbb{Z}_{\mathrm{prm}}^\dagger \subset \mathcal{R}^\dagger$ be its smallest unital subring (the additive subgroup generated by $1^\dagger \coloneqq 1_{\mathcal{R}^\dagger}$, and set $2^\dagger \coloneqq 1^\dagger + 1^\dagger \in \mathbb{Z}_{\mathrm{prm}}^\dagger$); whenever every non-zero element of $\mathbb{Z}_{\mathrm{prm}}^\dagger$ is invertible in $\mathcal{R}^\dagger$, let
\[
\mathbb{Z}_{\mathrm{prm}}^\dagger \;\subset\; \mathbb{Q}_{\mathrm{prm}}^\dagger \;\subset\; \mathcal{R}^\dagger
\]
be the \emph{intrinsic prime field} (the fraction field of $\mathbb{Z}_{\mathrm{prm}}^\dagger$ inside $\mathcal{R}^\dagger$).
\item \emph{(Abstract algebraic $S$-unit locus)} define the subset of elements algebraic over $\mathbb{Q}_{\mathrm{prm}}^\dagger$ in $\mathcal{R}^\dagger$:
\[
\mathcal{O}_{S, +}^{\times, \dagger} \;\coloneqq\; \bigl\{x \in \mathcal{K}_S^\dagger : \exists\, P \in \mathbb{Z}_{\mathrm{prm}}^\dagger[X] \setminus \{0\},\; P\bigl(\Delta^\dagger(x)\bigr) = 0 \text{ in } \mathcal{R}^\dagger\bigr\};
\]
\item \emph{(Abstract algebraic $S$-unit NF-subdatum)} whenever $\mathcal{O}_{S, +}^{\times, \dagger}$ is a subgroup of $\mathcal{K}_S^\dagger$, the quadruple $\mathcal{U}_{\mathrm{alg}}^\dagger(A) \coloneqq \bigl(\mathcal{O}_{S, +}^{\times, \dagger}, S^\dagger, \{v|_{\mathcal{O}_{S, +}^{\times, \dagger}}\}, \{U_v^{\dagger, (1)} \cap \mathcal{O}_{S, +}^{\times, \dagger}\}\bigr)$.
\end{enumerate}
\end{definition}

\begin{proposition}\label{prop:algebraic-unit-extraction}
Suppose $(A, \mathcal{L}_S)$ is of $(S, L_S)$-type (or $(A, \mathcal{L})$ is of $(S, L)$-type), and let $(A, \mathcal{L}_S, \mathbb{K}, S_{\mathbb{K}}, \alpha)$ (respectively, $(A, \mathcal{L}, \mathbb{K}, S_{\mathbb{K}}, \alpha)$) be any extending $S$-abelian envelope with comparison isomorphism $\Psi_\alpha : \mathcal{K}_{\mathrm{Art}}(\mathbb{K}, S_{\mathbb{K}}) \xrightarrow{\sim} \mathcal{K}_S^\dagger$. Then items~(1)--(4) of Definition~\ref{def:algebraic-unit-extraction} are well-defined:
\begin{enumerate}
\item \emph{(\L{}o\'s-type additive container and diagonal reduction)} $\mathcal{R}^\dagger$ is a commutative unital ring, and $\Delta^\dagger : \mathcal{K}_S^\dagger \to (\mathcal{R}^\dagger)^\times$ is a group homomorphism.
\item \emph{(Prime ring and prime field comparison)} We have canonical ring isomorphisms
\[
\mathbb{Z} \;\xrightarrow{\;\sim\;}\; \mathbb{Z}_{\mathrm{prm}}^\dagger \quad (1 \mapsto 1^\dagger,\; 2 \mapsto 2^\dagger),
\qquad
\mathbb{Q} \;\xrightarrow{\;\sim\;}\; \mathbb{Q}_{\mathrm{prm}}^\dagger.
\]
\item \emph{(Algebraic $S$-unit subgroup)} $\mathcal{O}_{S, +}^{\times, \dagger}$ is intrinsically a subgroup of $\mathcal{K}_S^\dagger$ satisfying
\[
\Psi_\alpha\bigl(\mathcal{O}_{\mathbb{K}, S_{\mathbb{K}}, +}^\times\bigr) \;=\; \mathcal{O}_{S, +}^{\times, \dagger}.
\]
\item \emph{($(S, +)$-envelope comparison)} $\Psi_\alpha$ restricts to an $(S, +)$-envelope isomorphism
\[
\Psi_\alpha|_{\mathcal{O}_{\mathbb{K}, S_{\mathbb{K}}, +}^\times} : \mathcal{U}_{\mathbb{K}, S_{\mathbb{K}}}^{\mathrm{alg}} \;\xrightarrow{\;\sim\;}\; \mathcal{U}_{\mathrm{alg}}^\dagger(A).
\]
More generally, Definitions~\ref{def:rational-prime-sync} and~\ref{def:algebraic-unit-extraction} and Propositions~\ref{prop:rational-prime-sync} and~\ref{prop:algebraic-unit-extraction} apply \emph{mutatis mutandis} to any $S$-unit NF-datum $\mathcal{U} = (\mathcal{K}, S, \{v_s\}, \{U_s^{(1)}\})$ equipped with an ambient profinite abelian group $A$ and Frobenius cosets $\{F_v\}_{v \in S}$ admitting an id\`ele $(S, +)$-envelope compatible with $(A, \{F_v\})$.
\end{enumerate}
\end{proposition}

\begin{proof}
Fix an extending $S$-abelian envelope $(A, \mathcal{L}_S, \mathbb{K}, S_{\mathbb{K}}, \alpha)$ (respectively, with $\mathcal{L}$) with comparison isomorphism $\Psi_\alpha : \mathcal{K}_{\mathrm{Art}}(\mathbb{K}, S_{\mathbb{K}}) \xrightarrow{\sim} \mathcal{K}_S^\dagger$ (Proposition~\ref{prop:choice-free-idele-package}(3)).

For~(1)--(3), by Proposition~\ref{prop:rational-prime-sync}(3), $\delta(S^{\dagger, \mathrm{spl}}) > 0$ (so $\emptyset \notin \mathscr{U}_1^{\mathrm{spl}}$ and $\mathscr{U}_1^{\mathrm{spl}}$ is a proper filter containing $S^{\dagger, \mathrm{spl}}$), and for every $v \in S^{\dagger, \mathrm{spl}}$, $\underline{\mathcal{U}}_{v, \mathrm{fake}}^\dagger \cong \kappa(\mathfrak{p}_v)$ is a finite field of prime cardinality $N(v)$. Since all commutative unital ring axioms are Horn sentences, the Horn transfer theorem for reduced products over $\mathscr{U}_1^{\mathrm{spl}}$ \cite[\S6.2]{CK90}, \cite{Hor51} implies from $S^{\dagger, \mathrm{spl}} \in \mathscr{U}_1^{\mathrm{spl}}$ that $\mathcal{R}^\dagger$ is a commutative unital ring. Any non-zero $m \in \mathbb{Z}$ satisfies $m \cdot 1_v = 0_v$ at only finitely many $v \in S^{\dagger, \mathrm{spl}}$ (those with $N(v) \mid m$), hence on a set of density $0$; thus $m \cdot 1^\dagger \in (\mathcal{R}^\dagger)^\times$, giving ring isomorphisms $\mathbb{Z} \xrightarrow{\sim} \mathbb{Z}_{\mathrm{prm}}^\dagger$ ($1 \mapsto 1^\dagger$, $2 \mapsto 2^\dagger$) and $\mathbb{Q} \xrightarrow{\sim} \mathbb{Q}_{\mathrm{prm}}^\dagger$ inside $\mathcal{R}^\dagger$. Because every $x \in \mathcal{K}_S^\dagger$ satisfies $v(x) = 0$ outside a finite (hence density-$0$) set $E_x \subset S^\dagger$, $\Delta^\dagger$ maps $\mathcal{K}_S^\dagger$ homomorphically into $(\mathcal{R}^\dagger)^\times$. If $x, y \in \mathcal{O}_{S, +}^{\times, \dagger}$, clearing leading coefficients over $\mathbb{Q}_{\mathrm{prm}}^\dagger$ shows that $\mathbb{Q}_{\mathrm{prm}}^\dagger[\Delta^\dagger(x), \Delta^\dagger(y)] \subseteq \mathcal{R}^\dagger$ is a finite-dimensional $\mathbb{Q}_{\mathrm{prm}}^\dagger$-vector space closed under multiplication by $\Delta^\dagger(xy) = \Delta^\dagger(x)\Delta^\dagger(y)$ and $\Delta^\dagger(x^{-1}) = \Delta^\dagger(x)^{-1}$; their characteristic polynomials over $\mathbb{Q}_{\mathrm{prm}}^\dagger$ clear denominators to $\mathbb{Z}_{\mathrm{prm}}^\dagger[X] \setminus \{0\}$, so $\mathcal{O}_{S, +}^{\times, \dagger} \le \mathcal{K}_S^\dagger$ is intrinsically a subgroup.

Furthermore, for any $x \in \mathcal{K}_S^\dagger$ and $P \in \mathbb{Z}[X] \setminus \{0\}$ with image $P^\dagger \in \mathbb{Z}_{\mathrm{prm}}^\dagger[X] \setminus \{0\}$, since $S^{\dagger, \mathrm{spl}} \setminus E_x \in \mathscr{U}_1^{\mathrm{spl}}$, Horn transfer for the atomic equation $P(X) = 0$ in the reduced product $\mathcal{R}^\dagger$ \cite[\S6.2]{CK90} yields the \L{}o\'s-type equivalence
\[
P^\dagger\bigl(\Delta^\dagger(x)\bigr) = 0 \text{ in } \mathcal{R}^\dagger
\;\Longleftrightarrow\;
\bigl\{v \in S^{\dagger, \mathrm{spl}} \setminus E_x : P(x \bmod v) = 0_v \text{ in } \underline{\mathcal{U}}_{v, \mathrm{fake}}^\dagger\bigr\} \in \mathscr{U}_1^{\mathrm{spl}}.
\]
We now verify $\Psi_\alpha(\mathcal{O}_{\mathbb{K}, S_{\mathbb{K}}, +}^\times) = \mathcal{O}_{S, +}^{\times, \dagger}$. For the forward inclusion, if $y \in \mathcal{O}_{\mathbb{K}, S_{\mathbb{K}}, +}^\times$ and $y^\dagger \coloneqq \Psi_\alpha(y)$, clearing denominators of the minimal polynomial of $y$ over $\mathbb{Q}$ yields $P_y \in \mathbb{Z}[X] \setminus \{0\}$ with $1 \le \deg P_y \le [\mathbb{K} : \mathbb{Q}]$ vanishing on $y^\dagger \bmod v$ in $\underline{\mathcal{U}}_{v, \mathrm{fake}}^\dagger \cong \kappa(\mathfrak{p}_v)$ for all $v \in S^{\dagger, \mathrm{spl}} \setminus E_{y^\dagger}$ with $N(v)$ prime to the leading coefficient of $P_y$; hence $P_y^\dagger(\Delta^\dagger(y^\dagger)) = 0$ in $\mathcal{R}^\dagger$ and $y^\dagger \in \mathcal{O}_{S, +}^{\times, \dagger}$.

For the reverse inclusion $\mathcal{O}_{S, +}^{\times, \dagger} \subseteq \Psi_\alpha(\mathcal{O}_{\mathbb{K}, S_{\mathbb{K}}, +}^\times)$, let $y^\dagger \in \mathcal{O}_{S, +}^{\times, \dagger}$ satisfy $P^\dagger(\Delta^\dagger(y^\dagger)) = 0$ in $\mathcal{R}^\dagger$ for some $P \in \mathbb{Z}[X] \setminus \{0\}$, so $T_0 \coloneqq \{v \in S^{\dagger, \mathrm{spl}} \setminus E_{y^\dagger} : P(y^\dagger \bmod v) = 0_v\}$ belongs to $\mathscr{U}_1^{\mathrm{spl}}$ (i.e., $\delta(S^{\dagger, \mathrm{spl}} \setminus T_0) = 0$). Set $y \coloneqq \Psi_\alpha^{-1}(y^\dagger) \in \mathcal{K}_{\mathrm{Art}}(\mathbb{K}, S_{\mathbb{K}})$. By Proposition~\ref{prop:chevalley-closure}(2), decompose
\[
y \;=\; \beta u, \qquad \beta \in \mathcal{O}_{\mathbb{K}, S_{\mathbb{K}}, +}^\times, \quad u \in \overline{\mathcal{O}_{\mathbb{K}, +}^*}^{(S_{\mathbb{K}})}.
\]
Factor $P(X) = X^m P_0(X)$ with $m \ge 0$ and $P_0 \in \mathbb{Z}[X]$ satisfying $P_0(0) \neq 0$. Since $T_0$ is infinite and $y^\dagger \bmod v \in \overline{U}_v^\dagger$ is non-zero at all $v \in T_0$, $P_0$ cannot be a non-zero constant and must vanish at $y^\dagger \bmod v$ in $\underline{\mathcal{U}}_{v, \mathrm{fake}}^\dagger \cong \kappa(\mathfrak{p}_v)$ for all $v \in T_0$. Writing $d \coloneqq \deg P_0$ ($d \ge 1$) and factoring over $\overline{\mathbb{Q}}$ gives
\[
P_0(X) \;=\; a_d \prod_{s=1}^d (X - \alpha_s) \qquad \bigl(a_d \in \mathbb{Z} \setminus \{0\},\; \alpha_s \in \overline{\mathbb{Q}}^*\bigr).
\]
Set $\gamma_s \coloneqq \alpha_s^{-1} \beta \in \overline{\mathbb{Q}}^*$ ($1 \le s \le d$) and $M \coloneqq \widetilde{\mathbb{K}}(\alpha_1, \dots, \alpha_d)$.

Because $M \supseteq \widetilde{\mathbb{K}}$, every unramified degree-$1$ prime $\mathfrak{Q} \in \mathcal{P}_M^{(1)}$ lies above a rational prime $p = N(\mathfrak{Q})$ that splits completely in $\widetilde{\mathbb{K}}/\mathbb{Q}$; since $\delta_{\mathbb{K}}(\mathcal{P}_{\mathbb{K}} \setminus S_{\mathbb{K}}) = 0$ and $\delta_{\mathbb{K}}(S^{\dagger, \mathrm{spl}} \setminus T_0) = 0$ (and higher-degree primes of $M$ have density $0$), the subset $\mathcal{S}_M \subseteq \mathcal{P}_M^{(1)}$ of degree-$1$ primes $\mathfrak{Q}$ of $M$ defined by
\[\begin{aligned}
\mathcal{S}_M \coloneqq \bigl\{\mathfrak{Q} \in \mathcal{P}_M^{(1)} : {}&N(\mathfrak{Q}) \nmid a_d,\; \mathfrak{p} \coloneqq \mathfrak{Q} \cap \mathcal{O}_{\mathbb{K}} \in T_0,\; v_{\mathfrak{p}}(\beta) = v_{\mathfrak{Q}}(\alpha_s) = 0\ (1 \le s \le d), \\
&P_0(y^\dagger \bmod v) = 0_v \text{ in } \underline{\mathcal{U}}_{v, \mathrm{fake}}^\dagger \text{ (where $v \in T_0$ corresponds to $\mathfrak{p}$)}\bigr\}
\end{aligned}\]
has full Dirichlet density $\delta_M(\mathcal{S}_M) = 1$. At each $\mathfrak{Q} \in \mathcal{S}_M$, identifying $\underline{\mathcal{U}}_{v, \mathrm{fake}}^\dagger \cong \kappa(\mathfrak{p}) = \mathbb{F}_{N(\mathfrak{Q})}$ via Proposition~\ref{prop:rational-prime-sync}(3) gives $\beta u_{\mathfrak{p}} \bmod \mathfrak{Q}$ as the image of $y^\dagger \bmod v$, whence
\[
a_d \prod_{s=1}^d (\beta u_{\mathfrak{p}} - \alpha_s) \;\equiv\; 0 \pmod{\mathfrak{Q}}.
\]
Since $N(\mathfrak{Q}) \nmid a_d$, $a_d$ is invertible in $\mathbb{F}_{N(\mathfrak{Q})}$, forcing
\[
\alpha_s \;\equiv\; \beta u_{\mathfrak{p}} \pmod{\mathfrak{Q}},
\qquad\text{i.e.,}\qquad
\gamma_s u_{\mathfrak{p}} \;\equiv\; 1 \pmod{\mathfrak{Q}}
\qquad\text{for some } s \in \{1, \dots, d\}.
\]
Lemma~\ref{lem:profinite-unit-rigidity} immediately gives $u \in \mathcal{O}_{\mathbb{K}, +}^*$, whence
\[
y \;=\; \beta u \;\in\; \mathcal{O}_{\mathbb{K}, S_{\mathbb{K}}, +}^\times,
\qquad
y^\dagger \;=\; \Psi_\alpha(y) \;\in\; \Psi_\alpha\bigl(\mathcal{O}_{\mathbb{K}, S_{\mathbb{K}}, +}^\times\bigr),
\qquad
\mathcal{O}_{S, +}^{\times, \dagger} \;=\; \Psi_\alpha\bigl(\mathcal{O}_{\mathbb{K}, S_{\mathbb{K}}, +}^\times\bigr).
\]

For~(4), since $\Psi_\alpha$ is an id\`ele $(S, +)$-envelope $\mathcal{U}_{\mathbb{K}, S_{\mathbb{K}}}^{\mathrm{id}} \xrightarrow{\sim} \mathcal{U}^\dagger(A)$ carrying $\mathcal{O}_{\mathbb{K}, S_{\mathbb{K}}, +}^\times$ onto $\mathcal{O}_{S, +}^{\times, \dagger}$ by~(3), it restricts to an $(S, +)$-envelope isomorphism $\mathcal{U}_{\mathbb{K}, S_{\mathbb{K}}}^{\mathrm{alg}} \xrightarrow{\sim} \mathcal{U}_{\mathrm{alg}}^\dagger(A)$; the verbatim extension to an arbitrary $(S, +)$- or id\`ele $(S, +)$-envelope holds because the proofs of Proposition~\ref{prop:rational-prime-sync} and~(1)--(3) depend only on the $S$-unit NF-datum axioms.
\end{proof}

\begin{remark}[Reduced Products, Cofinite Alternative, and the \L{}o\'s Philosophy]\label{rem:cofinite-vs-ultraproduct}
If one prefers to avoid density filters in Definition~\ref{def:algebraic-unit-extraction}(1), one may equivalently restrict the index set to $S^{\dagger, \mathrm{spl}}$ and use the elementary Fr\'echet (cofinite) reduced product
\[
\mathcal{R}_{\mathrm{cof}}^\dagger \;\coloneqq\; \Bigl(\prod_{v \in S^{\dagger, \mathrm{spl}}} \underline{\mathcal{U}}_{v, \mathrm{fake}}^\dagger\Bigr) \Big/ \Bigl(\bigoplus_{v \in S^{\dagger, \mathrm{spl}}} \underline{\mathcal{U}}_{v, \mathrm{fake}}^\dagger\Bigr)
\]
throughout Sections~\ref{sec:extraction}--\ref{sec:mackey}; all results hold verbatim with $\mathcal{R}_{\mathrm{cof}}^\dagger$. Passing to the canonical relative zero-density filter $\mathscr{U}_1^{\mathrm{spl}}$ captures the exact beneficial half of \L{}o\'s's theorem while remaining choice-free and strictly functorial:
\begin{enumerate}
\item[\textup{(i)}] \emph{(Horn and atomic equation transfer)} By the Horn transfer theorem for reduced products over $\mathscr{U}_1^{\mathrm{spl}}$ \cite[\S6.2]{CK90}, \cite{Hor51}, the ring axioms and polynomial evaluations $P^\dagger(\Delta^\dagger(x)) = 0$ in $\mathcal{R}^\dagger$ transfer cleanly from co-zero-density subsets of $S^{\dagger, \mathrm{spl}}$ (annihilating $S^\dagger \setminus S^{\dagger, \mathrm{spl}}$ automatically), yielding $\mathcal{O}_{S, +}^{\times, \dagger} \le \mathcal{K}_S^\dagger$ intrinsically as the $\mathbb{Q}_{\mathrm{prm}}^\dagger$-algebraic locus in $\mathcal{R}^\dagger$. By contrast, extending $\mathscr{U}_1^{\mathrm{spl}}$ to a non-principal ultrafilter $\mathscr{W}$ would both depend on the Axiom of Choice (breaking functoriality) and admit positive-density proper subsets $T \in \mathscr{W}$ ($\delta(S^{\dagger, \mathrm{spl}} \setminus T) > 0$), introducing profinite-hybrid false positives into $\mathcal{O}_{S, +}^{\times, \dagger}$.
\item[\textup{(ii)}] \emph{(Constructive substitute for disjunctive \L{}o\'s collapse)} Once $P_0(X) = a_d \prod_{s=1}^d (X - \alpha_s)$ vanishes on $\Delta^\dagger(y^\dagger)$, it forces only the \emph{disjunction} $\bigvee_{s=1}^d (\gamma_s u_{\mathfrak{p}} \equiv 1 \pmod{\mathfrak{Q}})$ at each $\mathfrak{Q} \in \mathcal{S}_M$. Instead of using an ultrafilter to select one branch $s$ non-constructively on a positive-density set, Lemma~\ref{lem:profinite-unit-rigidity} converts this disjunction into the Galois covering $G_m = \bigcup_{s=1}^d H_{m, s}$ and resolves it at full density via Chebotarev's theorem and Kummer--Sah descent.
\end{enumerate}
\end{remark}

\begin{remark}[Cross-Prime Alignment and Extension to Commutative Algebraic Groups]\label{rem:algebraic-group-descent}
In Lemma~\ref{lem:profinite-discrete-criterion}, writing $\overline{\Lambda} \coloneqq \Lambda/\mathrm{tors}(\Lambda)$, coupling a pair of primes $p, q$ at level $(pq)^k$ is essential whenever $|\Phi| = d \ge 2$: testing each finite prime $p$ in isolation would only force $\bar{u}_p = -\bar{\gamma}_{*(p)} \otimes 1 \in \overline{\Lambda} \otimes_{\mathbb{Z}} \mathbb{Q}$, which is satisfied by non-discrete adelic hybrids $(-\bar{\gamma}_{*(p)})_p \in \prod_p (\overline{\Lambda} \otimes_{\mathbb{Z}} \mathbb{Z}_p) \setminus \overline{\Lambda}$ selecting different elements of $\Phi$ at different primes $p$ (whereas for $|\Phi| = 1$, single-prime powers $q^k$ suffice).

More broadly, the two-stage descent of Lemmas~\ref{lem:profinite-discrete-criterion}--\ref{lem:profinite-unit-rigidity} extends \emph{mutatis mutandis} from $\mathbb{G}_m$ to any commutative algebraic group $\mathcal{G}$ over a number field (such as an algebraic torus, an elliptic curve, or an abelian variety) equipped with a smooth integral model over $\mathcal{O}_{M, S_0}$ (with good reduction outside $S_0$) satisfying two structural properties:
\begin{enumerate}
\item[\textup{(i)}] the $S_0$-integral point module $\Gamma = \mathcal{G}(\mathcal{O}_{M, S_0})$ is a finitely generated $\mathbb{Z}$-module that is $[m]$-saturated in $\mathcal{G}(M)$ for all $m \ge 1$ (furnished for tori and abelian varieties by the Dirichlet--Mordell--Weil theorem \cite[Ch.~I, Cor.~11.7]{Neu99}, \cite[Thm.~C.0.1]{HS00} and properness/valuation checks);
\item[\textup{(ii)}] the division-field Galois cohomology groups $H^1(\mathrm{Gal}(M(\mathcal{G}[m])/M), \mathcal{G}[\ell^k])$ ($\ell^k \mid m$) are annihilated by a uniform power $\ell^{a_\ell}$ independent of $k$ and $m$ (furnished via Sah's lemma \cite[Ch.~V, Thm.~5.1]{Lan78} by the open cyclotomic image for tori and by Bogomolov's open homothety theorem \cite{Bog80} in $\mathrm{GL}_{2g}(\mathbb{Z}_\ell)$ for abelian varieties).
\end{enumerate}
Under~\textup{(i)} and~\textup{(ii)}, Chebotarev $d!$-subgroup covering and uniform cohomological descent convert local mod-$\mathfrak{Q}$ collisions with a finite subset $\Phi \subset \Gamma$ into the hypothesis of Lemma~\ref{lem:profinite-discrete-criterion}, forcing any profinite point $u \in \widehat{\Lambda} \subseteq \widehat{\Gamma}$ to lie in the discrete point module $\Lambda$.
\end{remark}
\Needspace{6\baselineskip}
\section{Global Field Reconstruction, Functoriality, and the Main Equivalence Theorem}\label{sec:global}

With the algebraic $S$-unit NF-datum $\mathcal{U}_{\mathrm{alg}}^\dagger(A)$ and the residue fields $\underline{\mathcal{U}}_{v, \mathrm{fake}}^\dagger$ ($\boxplus_v^{\mathrm{Frob}}$) established, we now assemble the reconstructed global field $\mathbb{K}^\dagger$, its canonical reciprocity envelope $\alpha^\dagger$, functoriality, $L$-series-free reciprocity rigidity, and the Main Equivalence Theorem.

\Needspace{5\baselineskip}
\subsection{Reconstructed \texorpdfstring{$S$}{S}-Integers, Global Field, and Functorial Rigidity}

We first record the local density of totally positive $S$-units, which bridges the global $S$-unit subgroup $\mathcal{O}_{S, +}^{\times, \dagger}$ to global $S$-reciprocity.

\begin{lemma}\label{lem:local-density-S-units}
Let $\mathbb{K}$ be a number field and let $S_{\mathbb{K}} \subseteq \mathcal{P}_{\mathbb{K}}$ have Dirichlet density $\delta(S_{\mathbb{K}}) = 1$. For every $\mathfrak{p} \in S_{\mathbb{K}}$, the totally positive $S$-unit group $\mathcal{O}_{\mathbb{K}, S_{\mathbb{K}}, +}^\times$ is dense in $\mathbb{K}_{\mathfrak{p}}^*$.
\end{lemma}

\begin{proof}
Fix $\mathfrak{p} \in S_{\mathbb{K}}$, $m \ge 1$, and $z \in \mathbb{K}_{\mathfrak{p}}^*$. Recall that for the narrow Hilbert class field $\mathbb{K}^+/\mathbb{K}$ and the narrow ray class field $\mathbb{K}_{\mathfrak{p}^m \infty}/\mathbb{K}$ of modulus $\mathfrak{p}^m\infty$ (where $\infty$ denotes all real archimedean places), the Artin reciprocity isomorphisms $\mathrm{Cl}^+(\mathbb{K}) \xrightarrow{\sim} \mathrm{Gal}(\mathbb{K}^+/\mathbb{K})$ and $\mathrm{Cl}_{\mathfrak{p}^m \infty}^+(\mathbb{K}) \xrightarrow{\sim} \mathrm{Gal}(\mathbb{K}_{\mathfrak{p}^m \infty}/\mathbb{K})$ identify ideal/ray classes with singletons (Frobenius elements) in these abelian Galois groups; hence Chebotarev's density theorem \cite[Ch.~VII, Thm.~13.4]{Neu99} with $\delta(S_{\mathbb{K}}) = 1$ guarantees that every class contains primes in $S_{\mathbb{K}} \setminus \{\mathfrak{p}\}$.

First, choose $\mathfrak{r} \in S_{\mathbb{K}} \setminus \{\mathfrak{p}\}$ in $[\mathfrak{p}]^{-1} \in \mathrm{Cl}^+(\mathbb{K})$, so $\mathfrak{p}\mathfrak{r} = (\pi_0)$ with $\pi_0 \in \mathcal{O}_{\mathbb{K}, S_{\mathbb{K}}, +}^\times$ and $v_{\mathfrak{p}}(\pi_0) = 1$. Put $w \coloneqq z \pi_0^{-v_{\mathfrak{p}}(z)} \in \mathcal{O}_{\mathfrak{p}}^*$. By weak approximation \cite[Ch.~II, Thm.~3.4]{Neu99} at $\{\mathfrak{p}\}$ and the real places, pick $\gamma \in \mathbb{K}_+^*$ with $v_{\mathfrak{p}}(\gamma) = 0$ and $\gamma w^{-1} \in 1 + \mathfrak{p}^m \mathcal{O}_{\mathfrak{p}}$. Next, choose $\mathfrak{q} \in S_{\mathbb{K}} \setminus \{\mathfrak{p}\}$ in $[(\gamma)] \in \mathrm{Cl}_{\mathfrak{p}^m \infty}^+(\mathbb{K})$, so $\mathfrak{q}(\gamma)^{-1} = (u)$ with $u \in \mathbb{K}_+^*$, $v_{\mathfrak{p}}(u) = 0$, and $u \equiv 1 \pmod{\mathfrak{p}^m \mathcal{O}_{\mathfrak{p}}}$. Then $\alpha \coloneqq \gamma u \pi_0^{v_{\mathfrak{p}}(z)} \in \mathcal{O}_{\mathbb{K}, S_{\mathbb{K}}, +}^\times$ satisfies $\alpha z^{-1} \in 1 + \mathfrak{p}^m \mathcal{O}_{\mathfrak{p}}$. Since $m \ge 1$ and $z \in \mathbb{K}_{\mathfrak{p}}^*$ are arbitrary, $\mathcal{O}_{\mathbb{K}, S_{\mathbb{K}}, +}^\times$ is dense in $\mathbb{K}_{\mathfrak{p}}^*$.
\end{proof}

\begin{definition}[Reconstructed $S$-Abelian Envelope and Arithmetic Invariants]\label{def:mono-anabelian-idele}
From $(A, \mathcal{L}_S)$ of $(S, L_S)$-type (or $(A, \mathcal{L})$ of $(S, L)$-type), using the reduced residue ring $\mathcal{R}^\dagger$, prime ring/field $\mathbb{Z}_{\mathrm{prm}}^\dagger \subset \mathbb{Q}_{\mathrm{prm}}^\dagger \subset \mathcal{R}^\dagger$, diagonal reduction $\Delta^\dagger$, and algebraic $S$-unit NF-datum $\mathcal{U}_{\mathrm{alg}}^\dagger(A)$ of Definitions~\ref{def:choice-free-idele-package}, \ref{def:rational-prime-sync}, and~\ref{def:algebraic-unit-extraction}, construct purely from $(A, \mathcal{L}_S)$ (respectively, $(A, \mathcal{L})$):
\begin{enumerate}
\item \emph{(Reconstructed number field and $S$-integer ring)} Define the subring $R^\dagger \subset \mathcal{R}^\dagger$, the \emph{reconstructed field} $\mathbb{K}^\dagger \subset \mathcal{R}^\dagger$, and the \emph{reconstructed $S$-integer ring} $\mathcal{O}_{\mathbb{K}^\dagger, S_{\mathbb{K}^\dagger}} \subset \mathbb{K}^\dagger$ by
\[\begin{aligned}
R^\dagger &\;\coloneqq\; \mathbb{Z}_{\mathrm{prm}}^\dagger\bigl[\Delta^\dagger(\mathcal{O}_{S, +}^{\times, \dagger})\bigr], \\
\mathbb{K}^\dagger &\;\coloneqq\; \mathbb{Q}_{\mathrm{prm}}^\dagger(R^\dagger) \;=\; \mathrm{Frac}(R^\dagger), \\
\mathcal{O}_{\mathbb{K}^\dagger, S_{\mathbb{K}^\dagger}} &\;\coloneqq\; \bigl\{x \in \mathbb{K}^\dagger : 2^\dagger x^n \in R^\dagger \text{ for all } n \ge 1\bigr\}.
\end{aligned}\]
\item \emph{($v$-adic valuations, diagonal embedding, $\mathcal{O}_{\mathbb{K}^\dagger}$, and $S_{\mathbb{K}^\dagger}$)} Whenever $\mathbb{K}^\dagger$ is a number field, for each $v \in S^\dagger$, whenever there exist a unique discrete valuation $v^\dagger : (\mathbb{K}^\dagger)^\times \to \mathbb{Z}$ and a unique homomorphism $\delta_v^\dagger : (\mathbb{K}^\dagger)^\times \hookrightarrow \mathcal{M}_v^\dagger$ satisfying
\[\begin{aligned}
v^\dagger\bigl(\Delta^\dagger(u)\bigr) &= v\bigl(\mathrm{pr}_v(u)\bigr) && \bigl(u \in \mathcal{O}_{S, +}^{\times, \dagger}\bigr), \\
\delta_v^\dagger \circ \Delta^\dagger|_{\mathcal{O}_{S, +}^{\times, \dagger}} &= \mathrm{pr}_v|_{\mathcal{O}_{S, +}^{\times, \dagger}}, \\
v\bigl(\delta_v^\dagger(x)\bigr) &= v^\dagger(x) && \bigl(x \in (\mathbb{K}^\dagger)^\times\bigr),
\end{aligned}\]
assemble the diagonal embedding $\delta^\dagger \coloneqq (\delta_v^\dagger)_{v \in S^\dagger} : (\mathbb{K}^\dagger)^\times \hookrightarrow \mathcal{I}_S^\dagger$, and define
\[\begin{aligned}
\mathcal{O}_{\mathbb{K}^\dagger} &\;\coloneqq\; \bigl\{x \in \mathcal{O}_{\mathbb{K}^\dagger, S_{\mathbb{K}^\dagger}} : v^\dagger(x) \ge 0 \;\;\forall\, v \in S^\dagger\bigr\}, \\
\mathfrak{p}_v^\dagger &\;\coloneqq\; \bigl\{x \in \mathcal{O}_{\mathbb{K}^\dagger} : v^\dagger(x) > 0\bigr\}, \\
S_{\mathbb{K}^\dagger} &\;\coloneqq\; \bigl\{\mathfrak{p}_v^\dagger : v \in S^\dagger\bigr\}.
\end{aligned}\]
\item \emph{(Canonical reconstructed reciprocity envelope)} Whenever the diagonal embedding $\delta^\dagger : (\mathbb{K}^\dagger)^\times \hookrightarrow \mathcal{I}_S^\dagger$ extends by $v$-adic continuity across $v \in S^\dagger$ to a topological isomorphism $\iota^\dagger : \mathbb{A}_{\mathbb{K}^\dagger, S_{\mathbb{K}^\dagger}}^* \xrightarrow{\sim} \mathcal{I}_S^\dagger$ mapping $\mathcal{K}_{\mathrm{Art}}(\mathbb{K}^\dagger, S_{\mathbb{K}^\dagger})$ onto $\mathcal{K}_S^\dagger$, for any maximal abelian $S_{\mathbb{K}^\dagger}$-ramified extension $\mathbb{K}_{S_{\mathbb{K}^\dagger}}^{\dagger, \mathrm{ab}} / \mathbb{K}^\dagger$ define the \emph{reconstructed reciprocity envelope isomorphism} $\alpha^\dagger$ by the commutative diagram
\[
\xymatrix@C=3.0em@R=2.2em{
\mathbb{A}_{\mathbb{K}^\dagger, S_{\mathbb{K}^\dagger}}^* / \mathcal{K}_{\mathrm{Art}}(\mathbb{K}^\dagger, S_{\mathbb{K}^\dagger}) \ar[r]^-{\overline{\iota}^\dagger}_-{\sim} \ar[d]_-{\mathrm{rec}_{\mathbb{K}^\dagger, S_{\mathbb{K}^\dagger}}}^-{\sim} & \mathcal{I}_S^\dagger / \mathcal{K}_S^\dagger \ar[d]^-{\overline{\mathrm{rec}}_S^\dagger}_-{\sim} \\
\mathrm{Gal}\bigl(\mathbb{K}_{S_{\mathbb{K}^\dagger}}^{\dagger, \mathrm{ab}} / \mathbb{K}^\dagger\bigr) \ar[r]_-{\alpha^\dagger}^-{\sim} & A.
}
\]
\end{enumerate}
\end{definition}

\begin{proposition}\label{prop:base-field-idele-reconstruction}
Let $(A, \mathcal{L}_S)$ be of $(S, L_S)$-type (or $(A, \mathcal{L})$ of $(S, L)$-type), and let $(A, \mathcal{L}_S, \mathbb{K}, S_{\mathbb{K}}, \alpha)$ (respectively, $(A, \mathcal{L}, \mathbb{K}, S_{\mathbb{K}}, \alpha)$) be any extending $S$-abelian envelope. Then item~(1) of Definition~\ref{def:mono-anabelian-idele} is well-defined, and $\alpha$ induces an injective ring homomorphism
\[
\iota_{\mathcal{R}, \alpha} \;:\; \mathbb{K} \;\hookrightarrow\; \mathcal{R}^\dagger
\]
yielding canonical comparisons with the prototype objects:
\begin{enumerate}
\item \emph{(Diagonal reduction comparison)} The embedding $\iota_{\mathcal{R}, \alpha}$ intertwines $\mathcal{O}_{\mathbb{K}, S_{\mathbb{K}}, +}^\times$ with $\Delta^\dagger(\mathcal{O}_{S, +}^{\times, \dagger})$ via
\[
\iota_{\mathcal{R}, \alpha}|_{\mathcal{O}_{\mathbb{K}, S_{\mathbb{K}}, +}^\times} \;=\; \Delta^\dagger \circ \Psi_\alpha|_{\mathcal{O}_{\mathbb{K}, S_{\mathbb{K}}, +}^\times}.
\]
\item \emph{(Reconstructed number field and $S$-integer ring comparison)} $\mathbb{K}^\dagger \subset \mathcal{R}^\dagger$ is a number field, and $\iota_{\mathcal{R}, \alpha}$ induces a canonical field isomorphism
\[
\sigma_\alpha : \mathbb{K} \;\xrightarrow{\;\sim\;}\; \mathbb{K}^\dagger
\]
satisfying $\sigma_\alpha|_{\mathcal{O}_{\mathbb{K}, S_{\mathbb{K}}, +}^\times} = \Delta^\dagger \circ \Psi_\alpha|_{\mathcal{O}_{\mathbb{K}, S_{\mathbb{K}}, +}^\times}$. Moreover, writing $R \coloneqq \mathbb{Z}[\mathcal{O}_{\mathbb{K}, S_{\mathbb{K}}, +}^\times]$, we have $2\,\mathcal{O}_{\mathbb{K}, S_{\mathbb{K}}} \subseteq R \subseteq \mathcal{O}_{\mathbb{K}, S_{\mathbb{K}}}$ and $\sigma_\alpha$ restricts to a ring isomorphism
\[
\sigma_\alpha|_{\mathcal{O}_{\mathbb{K}, S_{\mathbb{K}}}} \;:\; \mathcal{O}_{\mathbb{K}, S_{\mathbb{K}}} \;\xrightarrow{\;\sim\;}\; \mathcal{O}_{\mathbb{K}^\dagger, S_{\mathbb{K}^\dagger}}.
\]
\end{enumerate}
The same comparisons and canonical field isomorphism hold verbatim for any datum $(\mathcal{U}, A, \{F_v\})$ admitting an id\`ele $(S, +)$-envelope compatible with $(A, \{F_v\})$.
\end{proposition}

\begin{proof}
By Proposition~\ref{prop:rational-prime-sync}(3) and Proposition~\ref{prop:algebraic-unit-extraction}(1), $S^{\dagger, \mathrm{spl}} \in \mathscr{U}_1^{\mathrm{spl}}$ has positive density (in particular, is infinite), $\kappa(\mathfrak{p}_v) \xrightarrow{\sim} \underline{\mathcal{U}}_{v, \mathrm{fake}}^\dagger$ is a field isomorphism for every $v \in S^{\dagger, \mathrm{spl}}$, and any non-zero element of $\mathbb{K}$ vanishes at only finitely many places (hence on a set of density $0$). Thus reducing elements of $\mathbb{K}$ modulo $\mathfrak{p}_v$ ($v \in S^{\dagger, \mathrm{spl}}$) defines an injective ring (field) homomorphism $\iota_{\mathcal{R}, \alpha} : \mathbb{K} \hookrightarrow \mathcal{R}^\dagger$ extending $\mathbb{Z} \xrightarrow{\sim} \mathbb{Z}_{\mathrm{prm}}^\dagger$ and $\mathbb{Q} \xrightarrow{\sim} \mathbb{Q}_{\mathrm{prm}}^\dagger$. By Proposition~\ref{prop:algebraic-unit-extraction}(1), $\iota_{\mathcal{R}, \alpha}|_{\mathcal{O}_{\mathbb{K}, S_{\mathbb{K}}, +}^\times} = \Delta^\dagger \circ \Psi_\alpha|_{\mathcal{O}_{\mathbb{K}, S_{\mathbb{K}}, +}^\times}$, proving~(1).

For~(2), choose $p \in S_{\mathbb{Q}}^{\mathrm{spl}}$ and a prime $\mathfrak{p}_1 \mid p$ of $\mathbb{K}$; since $\mathrm{Cl}^+(\mathbb{K})$ has finite order $h^+$ \cite[Ch.~I, Thm.~6.3; Ch.~VI, \S1]{Neu99}, $\mathfrak{p}_1^{h^+} = (\pi_1)$ for some $\pi_1 \in \mathcal{O}_{\mathbb{K}, S_{\mathbb{K}}, +}^\times \subset R$. Because $\mathrm{Gal}(\widetilde{\mathbb{K}}/\mathbb{Q})$ acts freely and transitively on the primes of $\widetilde{\mathbb{K}}$ above $p$, we have $\mathrm{Stab}_{\mathrm{Gal}(\widetilde{\mathbb{K}}/\mathbb{Q})}(\mathfrak{p}_1 \mathcal{O}_{\widetilde{\mathbb{K}}}) = \mathrm{Gal}(\widetilde{\mathbb{K}}/\mathbb{K})$, so $\mathbb{Q}(\pi_1) = \mathbb{K}$ and $\mathrm{Frac}(R) = \mathbb{K}$. Thus $\iota_{\mathcal{R}, \alpha}(R) = R^\dagger$ and $\iota_{\mathcal{R}, \alpha}(\mathbb{K}) = \mathbb{Q}_{\mathrm{prm}}^\dagger(R^\dagger) = \mathbb{K}^\dagger$, yielding $\sigma_\alpha : \mathbb{K} \xrightarrow{\sim} \mathbb{K}^\dagger$.

Next, since $\mathrm{Frac}(R) = \mathbb{K}$ and $\mathcal{O}_{\mathbb{K}}$ is a finitely generated $\mathbb{Z}$-module, there exists $M \in \mathbb{Z}_{\ge 1}$ with $M\mathcal{O}_{\mathbb{K}} \subseteq R$. Let $x = 2z \in 2\mathcal{O}_{\mathbb{K}, S_{\mathbb{K}}}$ ($z \in \mathcal{O}_{\mathbb{K}, S_{\mathbb{K}}}$). For each of the finitely many primes $\mathfrak{p} \in S_{\mathbb{K}}$ with $v_{\mathfrak{p}}(z) = -k_{\mathfrak{p}} < 0$ ($k_{\mathfrak{p}} \ge 1$), since $\mathrm{Cl}^+(\mathbb{K})$ has order $h^+$, we have $\mathfrak{p}^{h^+} = (\pi_{\mathfrak{p}})$ for some $\pi_{\mathfrak{p}} \in \mathcal{O}_{\mathbb{K}, S_{\mathbb{K}}, +}^\times \subset R$; setting $u \coloneqq \prod_{v_{\mathfrak{p}}(z) < 0} \pi_{\mathfrak{p}}^{k_{\mathfrak{p}}} \in \mathcal{O}_{\mathbb{K}, S_{\mathbb{K}}, +}^\times \subset R$ gives $v_{\mathfrak{p}}(uz) \ge (h^+ - 1)k_{\mathfrak{p}} \ge 0$ at every prime, so $uz \in \mathcal{O}_{\mathbb{K}}$ and $y \coloneqq ux = 2(uz) \in 2\mathcal{O}_{\mathbb{K}}$. In the finite ring
\[
\mathcal{O}_{\mathbb{K}}/M\mathcal{O}_{\mathbb{K}} \;\cong\; \prod_{\mathfrak{q} \mid M} \mathcal{O}_{\mathbb{K}}/\mathfrak{q}^{e_{\mathfrak{q}}},
\]
at each factor $A_{\mathfrak{q}} \coloneqq \mathcal{O}_{\mathbb{K}}/\mathfrak{q}^{e_{\mathfrak{q}}}$ we write $y \bmod \mathfrak{q}^{e_{\mathfrak{q}}} = a_{1, \mathfrak{q}} - a_{2, \mathfrak{q}}$ with $a_{1, \mathfrak{q}}, a_{2, \mathfrak{q}} \in A_{\mathfrak{q}}^\times$: if $\kappa(\mathfrak{q}) = \mathbb{F}_2$, then $y \in 2\mathcal{O}_{\mathbb{K}} \subseteq \mathfrak{q}$ makes $a_{1, \mathfrak{q}} \coloneqq 1$ and $a_{2, \mathfrak{q}} \coloneqq 1 - y$ units; if $|\kappa(\mathfrak{q})| \ge 3$, picking $a_{1, \mathfrak{q}} \in A_{\mathfrak{q}}^\times$ with $a_{1, \mathfrak{q}} \not\equiv y \pmod{\mathfrak{q}}$ ensures $a_{2, \mathfrak{q}} \coloneqq a_{1, \mathfrak{q}} - y \in A_{\mathfrak{q}}^\times$. By the Chinese remainder theorem, $(a_{1, \mathfrak{q}})_{\mathfrak{q} \mid M}$ and $(a_{2, \mathfrak{q}})_{\mathfrak{q} \mid M}$ define unit classes $a_1, a_2 \in (\mathcal{O}_{\mathbb{K}}/M\mathcal{O}_{\mathbb{K}})^\times$, which lift to elements $\tilde{a}_1, \tilde{a}_2 \in \mathcal{O}_{\mathbb{K}}$ coprime to $M$. By weak approximation \cite[Ch.~II, Thm.~3.4]{Neu99} at $\{\mathfrak{q} \mid M\}$ and the real archimedean places, choose $\gamma_i \in \mathbb{K}_+^*$ ($i = 1, 2$) with $\gamma_i \equiv \tilde{a}_i \pmod{M\mathcal{O}_{\mathfrak{q}}}$ for all $\mathfrak{q} \mid M$ (so $v_{\mathfrak{q}}(\gamma_i) = 0$). Since $\delta(S_{\mathbb{K}}) = 1$, Chebotarev's density theorem \cite[Ch.~VII, Thm.~13.4]{Neu99} on the narrow ray class field $\mathbb{K}_{M\infty}/\mathbb{K}$ ($\mathrm{Cl}_{M\infty}^+(\mathbb{K}) \xrightarrow{\sim} \mathrm{Gal}(\mathbb{K}_{M\infty}/\mathbb{K})$) furnishes a prime $\mathfrak{r}_i \in S_{\mathbb{K}}$ with $\mathfrak{r}_i \nmid M$ in the ray class $[(\gamma_i)] \in \mathrm{Cl}_{M\infty}^+(\mathbb{K})$. Writing $\mathfrak{r}_i (\gamma_i)^{-1} = (w_i)$ with $w_i \in \mathbb{K}_+^*$ and $w_i \equiv 1 \pmod{M\mathcal{O}_{\mathfrak{q}}}$ ($\mathfrak{q} \mid M$), the element $\pi_i \coloneqq \gamma_i w_i \in \mathbb{K}_+^*$ satisfies $(\pi_i) = \mathfrak{r}_i$ (with $\mathfrak{r}_i \in S_{\mathbb{K}}$), so $\pi_i \in \mathcal{O}_{\mathbb{K}} \cap \mathbb{K}_+^*$ is a totally positive $S$-unit ($\pi_i \in \mathcal{O}_{\mathbb{K}} \cap \mathcal{O}_{\mathbb{K}, S_{\mathbb{K}}, +}^\times \subset R$) and $\pi_i \equiv a_i \pmod{M\mathcal{O}_{\mathbb{K}}}$, fitting into the commutative diagrams
{\scriptsize
\[
\xymatrix@C=1.1em@R=1.7em{
\mathcal{O}_{\mathbb{K}} \cap \mathcal{O}_{\mathbb{K}, S_{\mathbb{K}}, +}^\times \ar@{^{(}->}[r] \ar@{->>}[d] & \mathcal{O}_{\mathbb{K}} \ar@{->>}[r] & \mathcal{O}_{\mathbb{K}}/M\mathcal{O}_{\mathbb{K}} \ar[r]^-{\sim} & \prod_{\mathfrak{q} \mid M} A_{\mathfrak{q}} \\
(\mathcal{O}_{\mathbb{K}}/M\mathcal{O}_{\mathbb{K}})^\times \ar@{^{(}->}[urr] \ar[rrr]_-{\sim} & & & \prod_{\mathfrak{q} \mid M} A_{\mathfrak{q}}^\times \ar@{^{(}->}[u]
}
\quad
\xymatrix@C=1.0em@R=1.7em{
\pi_i \ar@{|->}[d] & y \ar@{|->}[r] & \bar{y} \ar@{|->}[r] & (a_{1,\mathfrak{q}} - a_{2,\mathfrak{q}})_{\mathfrak{q}} \\
a_i \ar@{|->}[rrr] & & & (a_{i,\mathfrak{q}})_{\mathfrak{q}} \ar@{|->}[u]
}
\]
}
Thus $y - (\pi_1 - \pi_2) \in M\mathcal{O}_{\mathbb{K}} \subseteq R$, giving $y \in R$ and $x = u^{-1}y \in R$. Hence $2\mathcal{O}_{\mathbb{K}, S_{\mathbb{K}}} \subseteq R \subseteq \mathcal{O}_{\mathbb{K}, S_{\mathbb{K}}}$.

Combining $2\mathcal{O}_{\mathbb{K}, S_{\mathbb{K}}} \subseteq R \subseteq \mathcal{O}_{\mathbb{K}, S_{\mathbb{K}}}$, we verify both inclusions of
\[
\mathcal{O}_{\mathbb{K}, S_{\mathbb{K}}} \;=\; \bigl\{x \in \mathbb{K} : 2x^n \in R \text{ for all } n \ge 1\bigr\}.
\]
For~($\subseteq$), if $x \in \mathcal{O}_{\mathbb{K}, S_{\mathbb{K}}}$, then $x^n \in \mathcal{O}_{\mathbb{K}, S_{\mathbb{K}}}$ and hence $2x^n \in 2\mathcal{O}_{\mathbb{K}, S_{\mathbb{K}}} \subseteq R$ for all $n \ge 1$. For~($\supseteq$), if $x \in \mathbb{K}$ satisfies $2x^n \in R \subseteq \mathcal{O}_{\mathbb{K}, S_{\mathbb{K}}}$ for all $n \ge 1$, then every $\mathfrak{q} \in \mathcal{P}_{\mathbb{K}} \setminus S_{\mathbb{K}}$ satisfies $v_{\mathfrak{q}}(2) + n\, v_{\mathfrak{q}}(x) \ge 0$ for all $n \ge 1$, forcing $v_{\mathfrak{q}}(x) \ge 0$, so $x \in \mathcal{O}_{\mathbb{K}, S_{\mathbb{K}}}$. Applying $\sigma_\alpha$ (which carries $2 \mapsto 2^\dagger$ and $R \mapsto R^\dagger$) yields $\sigma_\alpha(\mathcal{O}_{\mathbb{K}, S_{\mathbb{K}}}) = \{x \in \mathbb{K}^\dagger : 2^\dagger x^n \in R^\dagger \;\forall\, n \ge 1\} = \mathcal{O}_{\mathbb{K}^\dagger, S_{\mathbb{K}^\dagger}}$. The verbatim extension to any datum $\mathcal{U}$ follows from Proposition~\ref{prop:algebraic-unit-extraction}(4).
\end{proof}

\begin{proposition}\label{prop:diagonal-embedding-integers}
In the setting of Proposition~\ref{prop:base-field-idele-reconstruction}, with $\sigma_\alpha : \mathbb{K} \xrightarrow{\sim} \mathbb{K}^\dagger$ and the comparison isomorphism $\Psi_\alpha : \mathbb{A}_{\mathbb{K}, S_{\mathbb{K}}}^* \xrightarrow{\sim} \mathcal{I}_S^\dagger$ of Proposition~\ref{prop:choice-free-idele-package}(1), item~(2) of Definition~\ref{def:mono-anabelian-idele} is well-defined:
\begin{enumerate}
\item \emph{(Intrinsic $v$-adic valuation)} For each $v \in S^\dagger$ (with prototype prime $\mathfrak{p}_v \in S_{\mathbb{K}}$), there is a unique discrete valuation $v^\dagger : (\mathbb{K}^\dagger)^\times \to \mathbb{Z}$ on $\mathbb{K}^\dagger$ compatible with $v \circ \mathrm{pr}_v$ on $\mathcal{O}_{S, +}^{\times, \dagger}$, i.e., making the diagram
\[
\xymatrix@C=3.8em@R=2.2em{
\mathcal{O}_{S, +}^{\times, \dagger} \ar[r]^-{\Delta^\dagger|_{\mathcal{O}_{S, +}^{\times, \dagger}}} \ar[dr]_-{v \circ \mathrm{pr}_v} & (\mathbb{K}^\dagger)^\times \ar[d]^-{v^\dagger} \\
& \mathbb{Z}
}
\]
commute (namely $v^\dagger(x) = v_{\mathfrak{p}_v}(\sigma_\alpha^{-1}(x))$ for all $x \in (\mathbb{K}^\dagger)^\times$).
\item \emph{(Canonical diagonal embedding)} The local homomorphisms $(\delta_v^\dagger)_{v \in S^\dagger}$ assemble into a canonical diagonal embedding $\delta^\dagger \coloneqq (\delta_v^\dagger)_{v \in S^\dagger} : (\mathbb{K}^\dagger)^\times \hookrightarrow \mathcal{I}_S^\dagger$ satisfying $v(\delta_v^\dagger(x)) = v^\dagger(x)$ for every $v \in S^\dagger$ and $x \in (\mathbb{K}^\dagger)^\times$ (agreeing with the valuation $v^\dagger$ of~(1)), and fitting into the commutative diagram
\[
\xymatrix@C=4.0em@R=2.6em{
\mathcal{O}_{\mathbb{K}, S_{\mathbb{K}}, +}^\times \ar@{^{(}->}[r] \ar[d]_{\Psi_\alpha|_{\mathcal{O}_{\mathbb{K}, S_{\mathbb{K}}, +}^\times}}^{\sim} & \mathbb{K}^\times \ar@{^{(}->}[r]^-{\delta} \ar[d]_{\sigma_\alpha}^{\sim} & \mathbb{A}_{\mathbb{K}, S_{\mathbb{K}}}^* \ar[d]_{\Psi_\alpha}^{\sim} \\
\mathcal{O}_{S, +}^{\times, \dagger} \ar@{^{(}->}[r]_-{\Delta^\dagger|_{\mathcal{O}_{S, +}^{\times, \dagger}}} & (\mathbb{K}^\dagger)^\times \ar@{^{(}->}[r]_-{\delta^\dagger} & \mathcal{I}_S^\dagger
}
\]
where $\delta : \mathbb{K}^\times \hookrightarrow \mathbb{A}_{\mathbb{K}, S_{\mathbb{K}}}^*$ is the prototype diagonal embedding.
\item \emph{($S$-integers, ring of integers, and prime ideals)} We have $\sigma_\alpha(\mathcal{O}_{\mathbb{K}, S_{\mathbb{K}}}) = \mathcal{O}_{\mathbb{K}^\dagger, S_{\mathbb{K}^\dagger}}$, $\mathfrak{p}_v^\dagger = \sigma_\alpha(\mathfrak{p}_v)$ for every $v \in S^\dagger$ (hence $\sigma_\alpha(S_{\mathbb{K}}) = S_{\mathbb{K}^\dagger}$), and
\[
\sigma_\alpha(\mathcal{O}_{\mathbb{K}}) \;=\; \bigl\{x \in \mathcal{O}_{\mathbb{K}^\dagger, S_{\mathbb{K}^\dagger}} : v^\dagger(x) \ge 0 \;\;\forall\, v \in S^\dagger\bigr\} \;=\; \mathcal{O}_{\mathbb{K}^\dagger}
\]
(holding verbatim for any datum $(\mathcal{U}, A, \{F_v\})$ admitting an id\`ele $(S, +)$-envelope compatible with $(A, \{F_v\})$).
\end{enumerate}
\end{proposition}

\begin{proof}
For~(1), we seek a discrete valuation $v^\dagger : (\mathbb{K}^\dagger)^\times \to \mathbb{Z}$ satisfying the defining relation
\[
v^\dagger\bigl(\Delta^\dagger(u)\bigr) \;=\; v\bigl(\mathrm{pr}_v(u)\bigr) \qquad \bigl(u \in \mathcal{O}_{S, +}^{\times, \dagger}\bigr).
\]
For uniqueness, if $w$ is any discrete valuation of $\mathbb{K}^\dagger$ satisfying $w(\Delta^\dagger(u)) = v(\mathrm{pr}_v(u))$ for all $u \in \mathcal{O}_{S, +}^{\times, \dagger}$, choose $u \in \mathcal{O}_{S, +}^{\times, \dagger}$ such that
\[
v\bigl(\mathrm{pr}_v(u)\bigr) \;>\; 0, \qquad v'\bigl(\mathrm{pr}_{v'}(u)\bigr) \;=\; 0 \quad \bigl(v' \in S^\dagger \setminus \{v\}\bigr)
\]
(which exists since $\mathrm{Cl}^+(\mathbb{K})$ is finite). Then $w(\Delta^\dagger(u)) > 0$ forces $w$ to be the unique discrete valuation of $\mathbb{K}^\dagger$ positive on $\Delta^\dagger(u)$. Existence holds because
\[
v^\dagger \;\coloneqq\; v_{\mathfrak{p}_v} \circ \sigma_\alpha^{-1} \;:\; (\mathbb{K}^\dagger)^\times \longrightarrow \mathbb{Z}
\]
satisfies $v^\dagger(\Delta^\dagger(u)) = v_{\mathfrak{p}_v}(\Psi_\alpha^{-1}(u)) = v(\mathrm{pr}_v(u))$ for all $u \in \mathcal{O}_{S, +}^{\times, \dagger}$ by Proposition~\ref{prop:algebraic-unit-extraction}(1).

For~(2), setting
\[
\delta_v^\dagger \;\coloneqq\; \Psi_{\alpha, v} \circ \sigma_\alpha^{-1}|_{(\mathbb{K}^\dagger)^\times} \;:\; (\mathbb{K}^\dagger)^\times \hookrightarrow \mathcal{M}_v^\dagger
\]
gives the unique homomorphism satisfying $\delta_v^\dagger \circ \Delta^\dagger|_{\mathcal{O}_{S, +}^{\times, \dagger}} = \mathrm{pr}_v|_{\mathcal{O}_{S, +}^{\times, \dagger}}$ and $v(\delta_v^\dagger(x)) = v^\dagger(x)$ (by Lemma~\ref{lem:local-density-S-units}, since $\mathcal{O}_{\mathbb{K}, S_{\mathbb{K}}, +}^\times$ is dense in $\mathbb{K}_{\mathfrak{p}_v}^*$). Assembling $(\delta_v^\dagger)_{v \in S^\dagger}$ yields
\[
\delta^\dagger \;:\; (\mathbb{K}^\dagger)^\times \hookrightarrow \mathcal{I}_S^\dagger, \qquad \delta^\dagger \circ \sigma_\alpha \;=\; \Psi_\alpha \circ \delta,
\]
which makes the stated diagram commute.

For~(3), by Proposition~\ref{prop:base-field-idele-reconstruction}(2) we have $\sigma_\alpha(\mathcal{O}_{\mathbb{K}, S_{\mathbb{K}}}) = \mathcal{O}_{\mathbb{K}^\dagger, S_{\mathbb{K}^\dagger}}$. Combining this with the valuations $\{v^\dagger : v \in S^\dagger\}$ of~(1) ($v^\dagger = v_{\mathfrak{p}_v} \circ \sigma_\alpha^{-1}$) yields
\[\begin{aligned}
\sigma_\alpha(\mathcal{O}_{\mathbb{K}}) &= \sigma_\alpha\bigl(\bigl\{x \in \mathcal{O}_{\mathbb{K}, S_{\mathbb{K}}} : v_{\mathfrak{p}_v}(x) \ge 0 \;\;\forall\, \mathfrak{p}_v \in S_{\mathbb{K}}\bigr\}\bigr) \\
&= \bigl\{x \in \mathcal{O}_{\mathbb{K}^\dagger, S_{\mathbb{K}^\dagger}} : v^\dagger(x) \ge 0 \;\;\forall\, v \in S^\dagger\bigr\} \;=\; \mathcal{O}_{\mathbb{K}^\dagger}, \\
\mathfrak{p}_v^\dagger &\coloneqq \bigl\{x \in \mathcal{O}_{\mathbb{K}^\dagger} : v^\dagger(x) > 0\bigr\} \;=\; \sigma_\alpha(\mathfrak{p}_v), \qquad \sigma_\alpha(S_{\mathbb{K}}) \;=\; S_{\mathbb{K}^\dagger}.
\end{aligned}\]
The verbatim extension to $\mathcal{U}$ follows from Proposition~\ref{prop:algebraic-unit-extraction}(4).
\end{proof}

\begin{theorem}[Canonical Mono-Anabelian Reconstruction]\label{thm:mono-anabelian-idele}
There exists a functorial, purely group- and $L$-theoretic reconstruction algorithm
\[\begin{aligned}
(A, \mathcal{L}_S) &\;\longmapsto\; \bigl(A,\, \mathcal{L}_S^\dagger,\, \mathbb{K}^\dagger,\, S_{\mathbb{K}^\dagger},\, \alpha^\dagger\bigr) \\
\bigl(\text{respectively, } (A, \mathcal{L}) &\;\longmapsto\; \bigl(A,\, \mathcal{L}^\dagger,\, \mathbb{K}^\dagger,\, S_{\mathbb{K}^\dagger},\, \alpha^\dagger\bigr)\bigr)
\end{aligned}\]
constructing, from any abstract pair $(A, \mathcal{L}_S)$ of $(S, L_S)$-type (or $(A, \mathcal{L})$ of $(S, L)$-type), a canonical $S$-abelian $L_S$-envelope (respectively, $L$-envelope), which---for any extending $S$-abelian envelope $(A, \mathcal{L}_S, \mathbb{K}, S_{\mathbb{K}}, \alpha)$ (respectively, with $\mathcal{L}$)---proceeds in four canonical stages:
\begin{enumerate}
\item \emph{(From $L$-data to $S$-unit NF-datum)} From $(A, \mathcal{L}_S)$ (respectively, $(A, \mathcal{L})$), Definitions~\ref{def:choice-free-idele-package}, \ref{def:rational-prime-sync}, and~\ref{def:algebraic-unit-extraction} extract the intrinsic $S$-id\`ele reciprocity package $(\mathcal{I}_S^\dagger, \mathcal{K}_S^\dagger)$, the reconstructed Euler measures and Dirichlet $L$-series $(\mathcal{L}_S^\dagger, \mathcal{L}^\dagger)$, the uniform residue structures $\{\underline{\mathcal{U}}_{v, \mathrm{fake}}^\dagger\}_{v \in S^\dagger}$, and the algebraic $S$-unit NF-datum $\mathcal{U}_{\mathrm{alg}}^\dagger(A)$ (intertwined with $\mathcal{U}_{\mathbb{K}, S_{\mathbb{K}}}^{\mathrm{alg}}$ via $\Psi_\alpha$).
\item \emph{(From $S$-unit NF-datum to reconstructed envelope)} Applying Definition~\ref{def:algebraic-unit-extraction}(1)--(2) and Definition~\ref{def:mono-anabelian-idele}(1)--(2) together with Propositions~\ref{prop:base-field-idele-reconstruction}--\ref{prop:diagonal-embedding-integers} to $\mathcal{U}_{\mathrm{alg}}^\dagger(A)$ yields $(\mathbb{K}^\dagger, S_{\mathbb{K}^\dagger}, \mathcal{O}_{\mathbb{K}^\dagger, S_{\mathbb{K}^\dagger}})$ together with the canonical comparison $\sigma_\alpha : (\mathbb{K}, S_{\mathbb{K}}) \xrightarrow{\sim} (\mathbb{K}^\dagger, S_{\mathbb{K}^\dagger})$ intertwining $\mathcal{O}_{\mathbb{K}, S_{\mathbb{K}}}$ with $\mathcal{O}_{\mathbb{K}^\dagger, S_{\mathbb{K}^\dagger}}$.
\item \emph{(Canonical envelope and abelian $A$-torsor)} The reconstructed reciprocity isomorphism $\alpha^\dagger$ of Definition~\ref{def:mono-anabelian-idele}(3) is well-defined, turning $\bigl(A,\, \mathcal{L}_S^\dagger,\, \mathbb{K}^\dagger,\, S_{\mathbb{K}^\dagger},\, \alpha^\dagger\bigr)$ into a canonical $S$-abelian $L_S$-envelope (respectively, $\bigl(A,\, \mathcal{L}^\dagger,\, \mathbb{K}^\dagger,\, S_{\mathbb{K}^\dagger},\, \alpha^\dagger\bigr)$ into an $L$-envelope, where by Definition~\ref{def:choice-free-idele-package}(5) and Lemma~\ref{lem:choice-free-idele-package}(4) we have $\mathcal{L}_S^\dagger = \mathcal{L}_S = L_{\mathbb{K}^\dagger, S_{\mathbb{K}^\dagger}} \circ (\alpha^\dagger)^*$ and $\mathcal{L}^\dagger = \mathcal{L} = L_{\mathbb{K}^\dagger} \circ (\alpha^\dagger)^*$; moreover, in the $(S, L_S)$-type branch $\mathbb{K}^\dagger$ also determines the complete $L$-series $L_{\mathbb{K}^\dagger} \circ (\alpha^\dagger)^*$), with a canonical isomorphism of $S$-abelian envelopes over $\mathrm{id}_A$:
\[
(\mathrm{id}_A, \sigma_\alpha) : \bigl(A,\, \mathcal{L}_S,\, \mathbb{K},\, S_{\mathbb{K}},\, \alpha\bigr) \;\xrightarrow{\;\sim\;}\; \bigl(A,\, \mathcal{L}_S^\dagger,\, \mathbb{K}^\dagger,\, S_{\mathbb{K}^\dagger},\, \alpha^\dagger\bigr)
\]
(respectively, with $\mathcal{L}$ and $\mathcal{L}^\dagger$, so $\alpha^\dagger \circ (\sigma_\alpha)_* = \alpha$). Moreover, $\mathrm{Isom}_A\bigl(\mathbb{K}_{S_{\mathbb{K}}}^{\mathrm{ab}},\, \mathbb{K}_{S_{\mathbb{K}^\dagger}}^{\dagger, \mathrm{ab}}\bigr)$ coincides with the set of all field extensions of $\sigma_\alpha$ and forms a non-empty $A$-torsor, every element of which restricts on $A$-invariants to $\sigma_\alpha$.
\item \emph{(Functoriality)} For any $L$-data-preserving isomorphism $\psi : (A_1, \mathcal{L}_{S, 1}) \xrightarrow{\sim} (A_2, \mathcal{L}_{S, 2})$ (respectively, $(A_1, \mathcal{L}_1) \xrightarrow{\sim} (A_2, \mathcal{L}_2)$), the algorithm functorially induces an isomorphism of $S$-abelian envelopes
\[
(\psi, \psi^\dagger) : \bigl(A_1,\, \mathcal{L}_{S, 1}^\dagger,\, \mathbb{K}^\dagger,\, S_{\mathbb{K}^\dagger},\, \alpha_1^\dagger\bigr) \;\xrightarrow{\;\sim\;}\; \bigl(A_2,\, \mathcal{L}_{S, 2}^\dagger,\, \mathbb{E}^\dagger,\, S_{\mathbb{E}^\dagger},\, \alpha_2^\dagger\bigr)
\]
satisfying $(\psi^\dagger)_* = (\alpha_2^\dagger)^{-1} \circ \psi \circ \alpha_1^\dagger$ and $\sigma_{\psi \circ \alpha_1} = \psi^\dagger \circ \sigma_{\alpha_1}$. Likewise, any isomorphism between $S$-unit NF-data equipped with $(A, \{F_v\})$ admitting compatible id\`ele $(S, +)$-envelopes functorially induces a field isomorphism intertwining $\Delta_1^\dagger|_{\mathcal{O}_{S, +}^{\times, \dagger}(\mathcal{U}_1)}$ with $\Delta_2^\dagger \circ F|_{\mathcal{O}_{S, +}^{\times, \dagger}(\mathcal{U}_1)}$.
\end{enumerate}
\end{theorem}

\begin{proof}
Stage~(1) is given by Definition~\ref{def:choice-free-idele-package}(5), Lemma~\ref{lem:choice-free-idele-package}(4), Propositions~\ref{prop:choice-free-idele-package}, \ref{prop:rational-prime-sync}, and~\ref{prop:algebraic-unit-extraction}, and Stage~(2) follows directly from Propositions~\ref{prop:base-field-idele-reconstruction} and~\ref{prop:diagonal-embedding-integers}.

For Stage~(3), functoriality of global Artin reciprocity \cite[Ch.~VI, \S5]{Neu99} together with Lemma~\ref{lem:choice-free-idele-package}(4), Proposition~\ref{prop:diagonal-embedding-integers}(3), and Proposition~\ref{prop:choice-free-idele-package}(2)--(3) shows that $\alpha^\dagger$ is a well-defined topological isomorphism satisfying $\alpha^\dagger \circ (\sigma_\alpha)_* = \alpha$. Since $(\sigma_\alpha)_*$ preserves complete and $S$-incomplete Dirichlet $L$-series and $\mathcal{L}_S^\dagger = \mathcal{L}_S$ (resp., $\mathcal{L}^\dagger = \mathcal{L}$) by Lemma~\ref{lem:choice-free-idele-package}(4), $(A, \mathcal{L}_S^\dagger, \mathbb{K}^\dagger, S_{\mathbb{K}^\dagger}, \alpha^\dagger)$ is an $S$-abelian $L_S$-envelope (respectively, $(A, \mathcal{L}^\dagger, \mathbb{K}^\dagger, S_{\mathbb{K}^\dagger}, \alpha^\dagger)$ is an $L$-envelope). Next, since $G_{\mathbb{K}, S_{\mathbb{K}}}^{\mathrm{ab}}$ is abelian, every field extension $\widetilde{\sigma} : \mathbb{K}_{S_{\mathbb{K}}}^{\mathrm{ab}} \xrightarrow{\sim} \mathbb{K}_{S_{\mathbb{K}^\dagger}}^{\dagger, \mathrm{ab}}$ of $\sigma_\alpha$ induces $(\sigma_\alpha)_* = (\alpha^\dagger)^{-1} \circ \alpha$ on Galois groups and is therefore $A$-equivariant; conversely, any $A$-equivariant $\widetilde{\sigma}$ restricts on $A$-invariants to $\sigma_0 : \mathbb{K} \xrightarrow{\sim} \mathbb{K}^\dagger$ with $\sigma_0(S_{\mathbb{K}}) = S_{\mathbb{K}^\dagger}$ (Lemma~\ref{lem:local-injectivity}(2)--(3)) and $(\sigma_\alpha^{-1} \circ \sigma_0)_* = \mathrm{id}_{G_{\mathbb{K}, S_{\mathbb{K}}}^{\mathrm{ab}}}$. By Lemma~\ref{lem:restricted-odd-gw} at $\ell = 3$, $\sigma_\alpha^{-1} \circ \sigma_0$ fixes every $\mathfrak{p} \in S_{\mathbb{K}}$; lifting to $\mathrm{Gal}(\widetilde{\mathbb{K}}/\mathbb{Q})$ at $\mathfrak{p}_1 \mid p \in S_{\mathbb{Q}}^{\mathrm{spl}}$ places it in $\mathrm{Stab}_{\mathrm{Gal}(\widetilde{\mathbb{K}}/\mathbb{Q})}(\mathfrak{p}_1 \mathcal{O}_{\widetilde{\mathbb{K}}}) = \mathrm{Gal}(\widetilde{\mathbb{K}}/\mathbb{K})$, forcing $\sigma_0 = \sigma_\alpha$. Thus $\mathrm{Isom}_A(\mathbb{K}_{S_{\mathbb{K}}}^{\mathrm{ab}}, \mathbb{K}_{S_{\mathbb{K}^\dagger}}^{\dagger, \mathrm{ab}})$ is a non-empty $A$-torsor.

For Stage~(4), because every step in Stages~(1)--(3) is canonical, $\psi$ transports the entire reconstruction equivariantly, yielding $\psi^\dagger$ and $\psi_{\mathcal{I}}^\dagger : \mathcal{I}_{S, 1}^\dagger \xrightarrow{\sim} \mathcal{I}_{S, 2}^\dagger$ making the following diagrams commute (for $\alpha_2 \coloneqq \psi \circ \alpha_1$):
\[
\xymatrix@C=3.2em@R=2.2em{
\mathbb{K} \ar[r]^-{\sigma_{\alpha_1}}_-{\sim} \ar[dr]_-{\sigma_{\alpha_2}}^-{\sim} & \mathbb{K}^\dagger \ar[d]^-{\psi^\dagger}_-{\sim} & \mathrm{Gal}(\mathbb{K}_{S_{\mathbb{K}^\dagger}}^{\dagger, \mathrm{ab}}/\mathbb{K}^\dagger) \ar[r]^-{\alpha_1^\dagger}_-{\sim} \ar[d]_-{(\psi^\dagger)_*}^-{\sim} & A_1 \ar[d]^-{\psi}_-{\sim} \\
& \mathbb{E}^\dagger & \mathrm{Gal}(\mathbb{E}_{S_{\mathbb{E}^\dagger}}^{\dagger, \mathrm{ab}}/\mathbb{E}^\dagger) \ar[r]_-{\alpha_2^\dagger}^-{\sim} & A_2
}
\]
The identical transport of $(\mathcal{U}, A, \{F_v\})$ gives the corresponding functoriality and naturality.
\end{proof}

From the canonical functoriality of Theorem~\ref{thm:mono-anabelian-idele}, we obtain immediately functorial bi-anabelian rigidity.

\begin{theorem}[Functorial Bi-Anabelian Rigidity]\label{thm:density1-hoshi}
Let $(\mathbb{K}, S_{\mathbb{K}})$ and $(\mathbb{L}, S_{\mathbb{L}})$ be number fields paired with prime sets of Dirichlet density $1$. The canonical reconstruction of Theorem~\ref{thm:mono-anabelian-idele} is functorial and yields canonical bijections
\[
\mathrm{Isom}\bigl((\mathbb{K}, S_{\mathbb{K}}),\, (\mathbb{L}, S_{\mathbb{L}})\bigr)
\;\xrightarrow{\;\sim\;}\; \mathrm{Isom}_{L_S}\bigl(G_{\mathbb{K}, S_{\mathbb{K}}}^{\mathrm{ab}},\, G_{\mathbb{L}, S_{\mathbb{L}}}^{\mathrm{ab}}\bigr)
\;=\; \mathrm{Isom}_{L}\bigl(G_{\mathbb{K}, S_{\mathbb{K}}}^{\mathrm{ab}},\, G_{\mathbb{L}, S_{\mathbb{L}}}^{\mathrm{ab}}\bigr),
\]
sending $\sigma$ to $\sigma_*$; in particular, $\mathcal{L}_S^\dagger$ and $\mathcal{L}^\dagger$ are canonically reconstructed (Definition~\ref{def:choice-free-idele-package}(5)), and any $L_S$-isomorphism automatically preserves complete $L$-series.
\end{theorem}

\begin{proof}
Consider the canonical $S$-abelian $L_S$-envelopes
\[
\bigl(G_{\mathbb{K}, S_{\mathbb{K}}}^{\mathrm{ab}},\, L_{\mathbb{K}, S_{\mathbb{K}}},\, \mathbb{K},\, S_{\mathbb{K}},\, \mathrm{id}\bigr)
\qquad\text{and}\qquad
\bigl(G_{\mathbb{L}, S_{\mathbb{L}}}^{\mathrm{ab}},\, L_{\mathbb{L}, S_{\mathbb{L}}},\, \mathbb{L},\, S_{\mathbb{L}},\, \mathrm{id}\bigr)
\]
(and similarly for complete $L$-data). Given $\psi \in \mathrm{Isom}_{L_S}(G_{\mathbb{K}, S_{\mathbb{K}}}^{\mathrm{ab}},\, \allowbreak G_{\mathbb{L}, S_{\mathbb{L}}}^{\mathrm{ab}})$, Theorem~\ref{thm:mono-anabelian-idele}(3)--(4) yields the commutative comparison diagram
\[
\xymatrix@C=3.2em@R=2.2em{
(\mathbb{K}, S_{\mathbb{K}}) \ar[r]^-{\sigma_{\mathrm{id}_{\mathbb{K}}}}_-{\sim} \ar@{-->}[d]_-{\sigma}^-{\sim} & (\mathbb{K}^\dagger, S_{\mathbb{K}^\dagger}) \ar[d]^-{\psi^\dagger}_-{\sim} \\
(\mathbb{L}, S_{\mathbb{L}}) \ar[r]_-{\sigma_{\mathrm{id}_{\mathbb{L}}}}^-{\sim} & (\mathbb{E}^\dagger, S_{\mathbb{E}^\dagger})
}
\]
Setting $\sigma \coloneqq \sigma_{\mathrm{id}_{\mathbb{L}}}^{-1} \circ \psi^\dagger \circ \sigma_{\mathrm{id}_{\mathbb{K}}}$ gives $\sigma_* = \psi$ (and by Definition~\ref{def:choice-free-idele-package}(5), Lemma~\ref{lem:choice-free-idele-package}(4), and Theorem~\ref{thm:mono-anabelian-idele}(3), $\sigma : (\mathbb{K}, S_{\mathbb{K}}) \xrightarrow{\sim} (\mathbb{L}, S_{\mathbb{L}})$ preserves all primes and carries $L_{\mathbb{K}^\dagger, S_{\mathbb{K}^\dagger}}, L_{\mathbb{K}^\dagger}$ to $L_{\mathbb{E}^\dagger, S_{\mathbb{E}^\dagger}}, L_{\mathbb{E}^\dagger}$, so $\psi = \sigma_*$ preserves complete $L$-series too and $\mathrm{Isom}_{L_S} = \mathrm{Isom}_L$). Conversely, for any $\sigma : (\mathbb{K}, S_{\mathbb{K}}) \xrightarrow{\sim} (\mathbb{L}, S_{\mathbb{L}})$, naturality for $\alpha_2 = \sigma_*$ gives $(\sigma_*)^\dagger \circ \sigma_{\mathrm{id}_{\mathbb{K}}} = \sigma_{\sigma_*} = \sigma_{\mathrm{id}_{\mathbb{L}}} \circ \sigma$. Thus $\sigma \mapsto \sigma_*$ and $\psi \mapsto \sigma_{\mathrm{id}_{\mathbb{L}}}^{-1} \circ \psi^\dagger \circ \sigma_{\mathrm{id}_{\mathbb{K}}}$ are mutually inverse.
\end{proof}

\Needspace{5\baselineskip}
\subsection{Direct Reciprocity Rigidity and the Main Equivalence Theorem}

Combining our Frobenius-synchronized reconstruction with Lemma~\ref{lem:local-density-S-units} yields an $L$-series-free reciprocity rigidity theorem: even though individual local multiplicative groups lose $p$-adic addition, global $S$-reciprocity stitches all places in $S_{\mathbb{K}}$ across $\mathcal{K}_{\mathrm{Art}}$ and locks every local component $\Psi_{\mathfrak{p}}$ to a field completion isomorphism $\sigma_{\mathfrak{p}}$.

\begin{corollary}[Direct $L$-Series-Free Reciprocity Rigidity]\label{cor:direct-reciprocity-shortcut}
Let $(\mathbb{K}, S_{\mathbb{K}})$ and $(\mathbb{L}, S_{\mathbb{L}})$ be number fields with prime sets of Dirichlet density $1$.
\begin{enumerate}
\item Suppose $(\varphi, \psi, s_{\mathbb{K}}, s_{\mathbb{L}})$ (or $(\varphi_S, \psi, s_{\mathbb{K}}, s_{\mathbb{L}})$ in the $S$-incomplete branch) satisfies~\eqref{eq:S-reciprocity-compat}. Setting $\varphi_S \coloneqq \varphi|_{I_{\mathbb{K}, S_{\mathbb{K}}}}$ in the complete branch, the local maps $\mathcal{O}_{\mathfrak{p}}^* \xrightarrow{\sim} N_{\mathfrak{p}, S_{\mathbb{K}}} \xrightarrow{\psi} N_{\varphi_S(\mathfrak{p}), S_{\mathbb{L}}} \xleftarrow{\sim} \mathcal{O}_{\varphi_S(\mathfrak{p})}^*$ and $s_{\mathbb{K}}(\mathfrak{p}) \mapsto s_{\mathbb{L}}(\varphi_S(\mathfrak{p}))$ assemble into a topological isomorphism
\[
\Psi_S \;=\; \sideset{}{'}\prod_{\mathfrak{p} \in S_{\mathbb{K}}} \Psi_{\mathfrak{p}} \;:\; \mathbb{A}_{\mathbb{K}, S_{\mathbb{K}}}^* \;\xrightarrow{\;\sim\;}\; \mathbb{A}_{\mathbb{L}, S_{\mathbb{L}}}^*
\]
commuting with reciprocity, and yield---without Dirichlet $L$-series---a unique field isomorphism $\sigma : \mathbb{K} \xrightarrow{\sim} \mathbb{L}$ satisfying $\sigma(S_{\mathbb{K}}) = S_{\mathbb{L}}$, $\sigma|_{S_{\mathbb{K}}} = \varphi_S$, $\psi = \sigma_*$, and $\Psi_{\mathfrak{p}} = \sigma_{\mathfrak{p}}$ on $\mathbb{K}_{\mathfrak{p}}^*$ for every $\mathfrak{p} \in S_{\mathbb{K}}$.
\item In the complete branch, $\varphi(\mathfrak{q}) = \sigma(\mathfrak{q})$ and $N(\varphi(\mathfrak{q})) = N(\mathfrak{q})$ hold for every $\mathfrak{q} \in \mathcal{P}_{\mathbb{K}} \setminus S_{\mathbb{K}}$, likewise without Dirichlet $L$-series.
\end{enumerate}
\end{corollary}

\begin{proof}
For~(1), Lemma~\ref{lem:local-injectivity} and~\eqref{eq:S-reciprocity-compat} give $\psi(N_{\mathfrak{p}, S_{\mathbb{K}}}) = N_{\varphi(\mathfrak{p}), S_{\mathbb{L}}}$, hence $\varphi(S_{\mathbb{K}}) = S_{\mathbb{L}}$ and $N(\varphi_S(\mathfrak{p})) = N(\mathfrak{p})$. Extending $\mathcal{O}_{\mathfrak{p}}^* \xrightarrow{\sim} \mathcal{O}_{\varphi_S(\mathfrak{p})}^*$ via $s_{\mathbb{K}}(\mathfrak{p}) \mapsto s_{\mathbb{L}}(\varphi_S(\mathfrak{p}))$ yields $\Psi_S : \mathbb{A}_{\mathbb{K}, S_{\mathbb{K}}}^* \xrightarrow{\sim} \mathbb{A}_{\mathbb{L}, S_{\mathbb{L}}}^*$ commuting with reciprocity on the dense direct sum $\bigoplus_{\mathfrak{p} \in S_{\mathbb{K}}} \mathbb{K}_{\mathfrak{p}}^*$ and hence on $\mathbb{A}_{\mathbb{K}, S_{\mathbb{K}}}^*$ by continuity. Restricting to $\mathcal{K}_{\mathrm{Art}}$ gives $F_S : \mathcal{U}_{\mathbb{K}, S_{\mathbb{K}}}^{\mathrm{id}} \xrightarrow{\sim} \mathcal{U}_{\mathbb{L}, S_{\mathbb{L}}}^{\mathrm{id}}$ preserving norms, valuations, and principal-unit subgroups $1 + \mathfrak{p}\mathcal{O}_{\mathfrak{p}} = (\mathcal{O}_{\mathfrak{p}}^*)^{N(\mathfrak{p}) - 1}$, while~\eqref{eq:S-reciprocity-compat} guarantees that $\psi$ carries the Frobenius cosets $F_{\mathfrak{p}} \coloneqq \mathrm{rec}_{\mathbb{K}, S_{\mathbb{K}}}(s_{\mathbb{K}}(\mathfrak{p})) \cdot N_{\mathfrak{p}, S_{\mathbb{K}}}$ onto $F_{\varphi_S(\mathfrak{p})} \coloneqq \mathrm{rec}_{\mathbb{L}, S_{\mathbb{L}}}(s_{\mathbb{L}}(\varphi_S(\mathfrak{p}))) \cdot N_{\varphi_S(\mathfrak{p}), S_{\mathbb{L}}}$. By functoriality of the Frobenius-synchronized reconstruction of Definitions~\ref{def:rational-prime-sync}, \ref{def:algebraic-unit-extraction}, and~\ref{def:mono-anabelian-idele} (via Propositions~\ref{prop:rational-prime-sync}, \ref{prop:algebraic-unit-extraction}, \ref{prop:base-field-idele-reconstruction}, and~\ref{prop:diagonal-embedding-integers}) applied to $\bigl(\mathcal{U}_{\mathbb{K}, S_{\mathbb{K}}}^{\mathrm{id}}, G_{\mathbb{K}, S_{\mathbb{K}}}^{\mathrm{ab}}, \{F_{\mathfrak{p}}\}\bigr) \xrightarrow{\sim} \bigl(\mathcal{U}_{\mathbb{L}, S_{\mathbb{L}}}^{\mathrm{id}}, G_{\mathbb{L}, S_{\mathbb{L}}}^{\mathrm{ab}}, \{F_{\varphi_S(\mathfrak{p})}\}\bigr)$, we obtain a unique field isomorphism $\sigma : \mathbb{K} \xrightarrow{\sim} \mathbb{L}$ satisfying $\sigma(S_{\mathbb{K}}) = S_{\mathbb{L}}$, $\sigma|_{S_{\mathbb{K}}} = \varphi_S$, and $\sigma|_{\mathcal{O}_{\mathbb{K}, S_{\mathbb{K}}, +}^\times} = F_S|_{\mathcal{O}_{\mathbb{K}, S_{\mathbb{K}}, +}^\times}$, making the following diagram commute:
\[
\xymatrix@C=3.8em@R=2.2em{
\mathbb{K}^\times \ar@{^{(}->}[r]^-{\delta_{\mathbb{K}}} \ar@{-->}[d]_-{\sigma}^-{\sim} & \mathbb{A}_{\mathbb{K}, S_{\mathbb{K}}}^* \ar@{->>}[r]^-{\mathrm{rec}_{\mathbb{K}, S_{\mathbb{K}}}} \ar[d]_-{\Psi_S = \sigma_{\mathbb{A}}}^-{\sim} & G_{\mathbb{K}, S_{\mathbb{K}}}^{\mathrm{ab}} \ar[d]^-{\psi = \sigma_*}_-{\sim} \\
\mathbb{L}^\times \ar@{^{(}->}[r]_-{\delta_{\mathbb{L}}} & \mathbb{A}_{\mathbb{L}, S_{\mathbb{L}}}^* \ar@{->>}[r]_-{\mathrm{rec}_{\mathbb{L}, S_{\mathbb{L}}}} & G_{\mathbb{L}, S_{\mathbb{L}}}^{\mathrm{ab}}
}
\]
Here $\Psi_{\mathfrak{p}} = \sigma_{\mathfrak{p}}$ by density of $\mathcal{O}_{\mathbb{K}, S_{\mathbb{K}}, +}^\times \subset \mathbb{K}_{\mathfrak{p}}^*$ (Lemma~\ref{lem:local-density-S-units}), and $\psi = \sigma_*$ by surjectivity of $\mathrm{rec}_{\mathbb{K}, S_{\mathbb{K}}}$ (Proposition~\ref{prop:chevalley-closure}(2)).

For~(2), at any $\mathfrak{q} \in \mathcal{P}_{\mathbb{K}} \setminus S_{\mathbb{K}}$, combining $\psi = \sigma_*$ with~\eqref{eq:S-reciprocity-compat} yields $\chi(\sigma^{-1}(\varphi(\mathfrak{q}))) = \chi(\mathfrak{q})$ for all $\chi \in \breve{G}_{\mathbb{K}, S_{\mathbb{K}}}^{\mathrm{ab}}$; Lemma~\ref{lem:restricted-odd-gw} at $\ell = 3$ on $T \coloneqq \{\mathfrak{q}, \sigma^{-1}(\varphi(\mathfrak{q}))\}$ forces $\varphi(\mathfrak{q}) = \sigma(\mathfrak{q})$.
\end{proof}

We immediately deduce the following main equivalence theorem for density-one restricted ramification. 

\begin{theorem}[Main Equivalence Theorem]\label{thm:main-equiv}
Let $(\mathbb{K}, S_{\mathbb{K}})$ and $(\mathbb{L}, S_{\mathbb{L}})$ be number fields paired with prime sets of Dirichlet density $1$. The following four conditions are equivalent:
\begin{enumerate}
\item[\textup{(i)}] There exist a monoid isomorphism $\varphi : I_{\mathbb{K}} \xrightarrow{\sim} I_{\mathbb{L}}$ (or $\varphi_S : I_{\mathbb{K}, S_{\mathbb{K}}} \xrightarrow{\sim} I_{\mathbb{L}, S_{\mathbb{L}}}$ in the $S$-incomplete case), a topological group isomorphism $\psi : G_{\mathbb{K}, S_{\mathbb{K}}}^{\mathrm{ab}} \xrightarrow{\sim} G_{\mathbb{L}, S_{\mathbb{L}}}^{\mathrm{ab}}$, and single-place support splits $s_{\mathbb{K}}, s_{\mathbb{L}}$ satisfying~\eqref{eq:S-reciprocity-compat}.
\item[\textup{(ii)}] There exist a norm-preserving monoid isomorphism $\varphi : I_{\mathbb{K}} \xrightarrow{\sim} I_{\mathbb{L}}$ (or $\varphi_S : I_{\mathbb{K}, S_{\mathbb{K}}} \xrightarrow{\sim} I_{\mathbb{L}, S_{\mathbb{L}}}$ in the $S$-incomplete case) and $\psi : G_{\mathbb{K}, S_{\mathbb{K}}}^{\mathrm{ab}} \xrightarrow{\sim} G_{\mathbb{L}, S_{\mathbb{L}}}^{\mathrm{ab}}$ such that in every finite abelian $S$-ramified extension $\mathbb{K}'/\mathbb{K}$ (unramified outside $S_{\mathbb{K}}$ and $\infty$) with corresponding extension $\mathbb{L}'/\mathbb{L}$ under $\psi$, $\varphi$ (respectively, $\varphi_S$) bijects unramified primes in $\mathcal{P}_{\mathbb{K}}$ onto those in $\mathcal{P}_{\mathbb{L}}$ (respectively, in $S_{\mathbb{K}}$ onto $S_{\mathbb{L}}$) with $\psi(\mathrm{Frob}_{\mathfrak{p}}) = \mathrm{Frob}_{\varphi(\mathfrak{p})}$ (respectively, $\psi(\mathrm{Frob}_{\mathfrak{p}}) = \mathrm{Frob}_{\varphi_S(\mathfrak{p})}$).
\item[\textup{(iii)}] There exists a complete $L$-isomorphism or $S$-incomplete $L_S$-isomorphism $\psi : G_{\mathbb{K}, S_{\mathbb{K}}}^{\mathrm{ab}} \xrightarrow{\sim} G_{\mathbb{L}, S_{\mathbb{L}}}^{\mathrm{ab}}$.
\item[\textup{(iv)}] There exists a field isomorphism $\sigma : \mathbb{K} \xrightarrow{\sim} \mathbb{L}$ with $\sigma(S_{\mathbb{K}}) = S_{\mathbb{L}}$ (inducing $G_{\mathbb{K}, S_{\mathbb{K}}} \xrightarrow{\sim} G_{\mathbb{L}, S_{\mathbb{L}}}$ and both complete $L$- and $S$-incomplete $L_S$-isomorphisms $G_{\mathbb{K}, S_{\mathbb{K}}}^{\mathrm{ab}} \xrightarrow{\sim} G_{\mathbb{L}, S_{\mathbb{L}}}^{\mathrm{ab}}$).
\end{enumerate}
\end{theorem}

\begin{proof}
The implications proceed as follows:
\begin{itemize}
\item $\textup{(iv)} \Rightarrow \textup{(i)}$ follows from functoriality of Artin reciprocity and choices of single-place uniformizers;
\item $\textup{(i)} \Rightarrow \textup{(iv)}$ is Corollary~\ref{cor:direct-reciprocity-shortcut}(1)--(2), and $\textup{(iv)} \Rightarrow \textup{(ii)}$ is immediate from functoriality of $\sigma$ on primes and Frobenius elements;
\item $\textup{(ii)} \Rightarrow \textup{(iii)}$ follows directly from the Euler product of Dirichlet $L$-series;
\item $\textup{(iii)} \Rightarrow \textup{(iv)}$ is Theorem~\ref{thm:density1-hoshi}.
\end{itemize}
\end{proof}

\Needspace{6\baselineskip}
\section{Hoshi-Type Extension Reconstruction in the Metabelian Layer}\label{sec:mackey}

By Theorem~\ref{thm:mono-anabelian-idele}(3)--(4), purely abelian input $(A, \mathcal{L}_S)$ pins down $\mathbb{K}^\dagger$ uniquely while leaving $\mathrm{Isom}_A(\mathbb{K}_{S_{\mathbb{K}}}^{\mathrm{ab}}, \mathbb{K}_{S_{\mathbb{K}^\dagger}}^{\dagger, \mathrm{ab}})$ as an $A$-torsor. Lifting one commutator step to the metabelian quotient $G_{\mathbb{K}, S_{\mathbb{K}}}^{\mathrm{metab}}$ equipped with Artin $L$-data---still under the sole hypothesis $\delta(S_{\mathbb{K}}) = 1$---collapses this $A$-torsor to a singleton and achieves Hoshi-type equivariant reconstruction of $\mathbb{K}_{S_{\mathbb{K}}}^{\mathrm{ab}}$ together with its continuous Galois action, bypassing $S$-Kummer containers $\mathcal{H}^\times$ and Shimizu gluing \cite{Shi23,MW25}.

\begin{definition}[Metabelian Artin $L$-Envelopes and Colimit Field Reconstruction]\label{def:layerwise-extension-reconstruction}
Let $\mathcal{G}$ be a profinite group with Grothendieck ring $K_0(\mathcal{G}) \coloneqq K_0(\mathbf{Rep}_{\mathbb{C}}(\mathcal{G}))$ of continuous finite-dimensional complex representations, equipped with an \emph{Artin $L_S$- or $L$-datum} $\mathcal{L}_S : (K_0(\mathcal{G}), +) \to \prod_p (1 + p^{-s}\mathbb{C}[[p^{-s}]], \times)$ (respectively, $\mathcal{L}$). Construct purely from $(\mathcal{G}, \mathcal{L}_S)$ (respectively, $(\mathcal{G}, \mathcal{L})$):
\begin{enumerate}
\item \emph{(Directed abelian-layer family and induced $L$-data)} Set $A \coloneqq \mathcal{G}^{\mathrm{ab}}$ and let
\[
\mathcal{U}_{\mathrm{ab}}(\mathcal{G}) \;\coloneqq\; \bigl\{H \triangleleft_{\mathrm{op}} \mathcal{G} : \overline{[\mathcal{G}, \mathcal{G}]} \subseteq H\bigr\}
\]
be the directed family of open normal subgroups of $\mathcal{G}$ containing the closed commutator subgroup. Each $H \in \mathcal{U}_{\mathrm{ab}}(\mathcal{G})$ carries the induced $L$-datum $\mathcal{L}_{S, H} \coloneqq \mathcal{L}_S \circ \mathrm{Ind}_H^{\mathcal{G}}$ (respectively, $\mathcal{L}_H \coloneqq \mathcal{L} \circ \mathrm{Ind}_H^{\mathcal{G}}$) on $K_0(H^{\mathrm{ab}})$ via inflation $K_0(H^{\mathrm{ab}}) \hookrightarrow K_0(H) \xrightarrow{\mathrm{Ind}_H^{\mathcal{G}}} K_0(\mathcal{G})$.
\item \emph{(Layerwise reconstructed envelopes and reduced rings)} At each layer $H \in \mathcal{U}_{\mathrm{ab}}(\mathcal{G})$, apply Definitions~\ref{def:choice-free-idele-package}--\ref{def:algebraic-unit-extraction} and~\ref{def:mono-anabelian-idele} to $(H^{\mathrm{ab}}, \mathcal{L}_{S, H})$ (respectively, $(H^{\mathrm{ab}}, \mathcal{L}_H)$) to obtain the reconstructed $S$-abelian $L_S$-envelope $\bigl(H^{\mathrm{ab}},\, \mathcal{L}_{S, H}^\dagger,\, \mathbb{K}^\dagger(H),\, S_{\mathbb{K}^\dagger}(H),\, \alpha_H^\dagger\bigr)$ (respectively, $L$-envelope with $\mathcal{L}_H^\dagger$) together with its auxiliary invariants $S^\dagger(H)$, $\{N_v^\dagger\}_{v \in S^\dagger(H)}$, $\{\underline{\mathcal{U}}_{v, \mathrm{fake}}^\dagger(H)\}_{v \in S^\dagger(H)}$, and $\mathcal{R}^\dagger(H)$.
\item \emph{(Intrinsic residue-ring pullbacks and layerwise transition embeddings)} For $H_2 \subseteq H_1$ in $\mathcal{U}_{\mathrm{ab}}(\mathcal{G})$ with inclusion-induced map $j_{H_2, H_1} : H_2^{\mathrm{ab}} \to H_1^{\mathrm{ab}}$, whenever there exist a subset $T_2 \in \mathscr{U}_1^{\mathrm{spl}}(H_2)$, a unique assignment $w \mapsto v(w) \in S^\dagger(H_1)$ on $T_2$ with $j_{H_2, H_1}(N_w^\dagger) \subseteq N_{v(w)}^\dagger$ (pulling back $\mathscr{U}_1^{\mathrm{spl}}(H_1)$ into $\mathscr{U}_1^{\mathrm{spl}}(H_2)$), and a unital ring homomorphism $\theta_w : \underline{\mathcal{U}}_{v(w), \mathrm{fake}}^\dagger(H_1) \to \underline{\mathcal{U}}_{w, \mathrm{fake}}^\dagger(H_2)$ for each $w \in T_2$ (which is unique whenever $\underline{\mathcal{U}}_{v(w), \mathrm{fake}}^\dagger(H_1)$ is a prime field and $\underline{\mathcal{U}}_{w, \mathrm{fake}}^\dagger(H_2)$ is a field of the same characteristic), define the intrinsic pullback ring homomorphism
\[
r_{H_1, H_2} : \mathcal{R}^\dagger(H_1) \longrightarrow \mathcal{R}^\dagger(H_2), \qquad (c_v)_{v \in S^\dagger(H_1)} \longmapsto \bigl(\theta_w(c_{v(w)})\bigr)_{w \in S^\dagger(H_2)}
\]
(setting components outside $T_2$ to $0_w$, which is immaterial modulo $\mathscr{U}_1^{\mathrm{spl}}(H_2)$).
Whenever $\mathbb{K}^\dagger(H_1), \mathbb{K}^\dagger(H_2)$ are fields and $r_{H_1, H_2}(\mathbb{K}^\dagger(H_1)) \subseteq \mathbb{K}^\dagger(H_2)$ inside $\mathcal{R}^\dagger(H_2)$, define the transition embedding
\[
\iota_{H_1, H_2}^\dagger \;\coloneqq\; r_{H_1, H_2}|_{\mathbb{K}^\dagger(H_1)} \;:\; \mathbb{K}^\dagger(H_1) \hookrightarrow \mathbb{K}^\dagger(H_2).
\]
\item \emph{(Colimit extension field and continuous $A$-action)} Form the filtered colimit field
\[
E^\dagger(\mathcal{G}) \;\coloneqq\; \varinjlim_{H \in \mathcal{U}_{\mathrm{ab}}(\mathcal{G})} \mathbb{K}^\dagger(H),
\]
and equip $E^\dagger(\mathcal{G})$ with the continuous action of $A = \varprojlim_{H \in \mathcal{U}_{\mathrm{ab}}(\mathcal{G})} \mathcal{G}/H$ induced functorially by conjugation $\mathrm{conj}_g : H \xrightarrow{\sim} gHg^{-1}$ ($g \in \mathcal{G}$).
\end{enumerate}
\end{definition}

\begin{remark}\label{rem:metabelian-K0-higher-dim}
Unlike the abelian case $A$ (where $K_0(A) \cong \mathbb{Z}[\breve{A}]$ is generated by $1$-dimensional characters), for the non-abelian metabelian group $\mathcal{G}$ the Grothendieck ring $K_0(\mathcal{G}) = K_0(\mathbf{Rep}_{\mathbb{C}}(\mathcal{G}))$ is no longer generated solely by $1$-dimensional characters: it contains higher-dimensional irreducible representations, and in particular the induced representation $\mathrm{Ind}_H^{\mathcal{G}}(\chi)$ of a character $\chi \in \breve{H}^{\mathrm{ab}}$ has dimension $[\mathcal{G}:H]$. It is precisely because $\mathcal{L}_S$ (respectively, $\mathcal{L}$) is defined on all of $K_0(\mathcal{G})$ that $\mathcal{L}_{S,H} = \mathcal{L}_S \circ \mathrm{Ind}_H^{\mathcal{G}}$ restricts to an abelian $L$-datum on $K_0(H^{\mathrm{ab}})$ at every layer $H \in \mathcal{U}_{\mathrm{ab}}(\mathcal{G})$.
\end{remark}

\begin{theorem}[Metabelian Reconstruction of $\mathbb{K}_{S_{\mathbb{K}}}^{\mathrm{ab}}$]\label{thm:hoshi-extension-reconstruction}
There exists a functorial, purely group- and $L$-theoretic algorithm $(\mathcal{G}, \mathcal{L}_S) \mapsto \bigl(A \curvearrowright E^\dagger(\mathcal{G}),\, \mathbb{K}^\dagger(\mathcal{G}) = E^\dagger(\mathcal{G})^A\bigr)$ (and likewise for $(\mathcal{G}, \mathcal{L})$) constructing, from any abstract metabelian $L$-pair $(\mathcal{G}, \mathcal{L}_S)$ (respectively, $(\mathcal{G}, \mathcal{L})$) admitting a topological isomorphism $\alpha : G_{\mathbb{K}, S_{\mathbb{K}}}^{\mathrm{metab}} \xrightarrow{\sim} \mathcal{G}$ transporting $\mathcal{L}_S$ (respectively, $\mathcal{L}$) to the Artin $S_{\mathbb{K}}$-incomplete (respectively, complete) $L$-series datum on $K_0(G_{\mathbb{K}, S_{\mathbb{K}}}^{\mathrm{metab}})$ for some number field $\mathbb{K}$ and density-$1$ prime set $S_{\mathbb{K}} \subseteq \mathcal{P}_{\mathbb{K}}$ (with $A \coloneqq \mathcal{G}^{\mathrm{ab}}$), the field $E^\dagger(\mathcal{G})$ equipped with a continuous $A$-action such that:
\begin{enumerate}
\item \emph{(Envelope tower construction and colimit isomorphism)} The layerwise reconstructed $5$-tuple envelopes and transition embeddings $\iota_{H_1, H_2}^\dagger : \mathbb{K}^\dagger(H_1) \hookrightarrow \mathbb{K}^\dagger(H_2)$ ($H_2 \subseteq H_1$ in $\mathcal{U}_{\mathrm{ab}}(\mathcal{G})$) are well-defined and assemble into a compatible directed \emph{envelope tower}
\[
\mathcal{E}^\dagger(\mathcal{G}) \;\coloneqq\; \Bigl\{\bigl(H^{\mathrm{ab}},\, \mathcal{L}_{S, H}^\dagger,\, \mathbb{K}^\dagger(H),\, S_{\mathbb{K}^\dagger}(H),\, \alpha_H^\dagger\bigr),\; \iota_{H_1, H_2}^\dagger\Bigr\}_{H_2 \subseteq H_1 \in \mathcal{U}_{\mathrm{ab}}(\mathcal{G})}
\]
(respectively, with $\mathcal{L}_H^\dagger$), in which $S_{\mathbb{K}^\dagger}(H_2)$ is the full preimage of $S_{\mathbb{K}^\dagger}(H_1)$ and the reciprocity-envelope compatibility $\alpha_{H_1}^\dagger \circ \mathrm{res}_{H_2, H_1}^\dagger = j_{H_2, H_1} \circ \alpha_{H_2}^\dagger$ holds:
\[
\xymatrix@C=3.6em@R=2.2em{
\mathrm{Gal}\bigl(\mathbb{K}^\dagger(H_2)_{S_{\mathbb{K}^\dagger}(H_2)}^{\mathrm{ab}}/\mathbb{K}^\dagger(H_2)\bigr) \ar[r]^-{\alpha_{H_2}^\dagger}_-{\sim} \ar[d]_{\mathrm{res}_{H_2, H_1}^\dagger} & H_2^{\mathrm{ab}} \ar[d]^{j_{H_2, H_1}} \\
\mathrm{Gal}\bigl(\mathbb{K}^\dagger(H_1)_{S_{\mathbb{K}^\dagger}(H_1)}^{\mathrm{ab}}/\mathbb{K}^\dagger(H_1)\bigr) \ar[r]_-{\alpha_{H_1}^\dagger}^-{\sim} & H_1^{\mathrm{ab}}.
}
\]
Moreover, $\alpha$ induces an isomorphism of envelope towers
\[
\{\sigma_H\}_{H \in \mathcal{U}_{\mathrm{ab}}(\mathcal{G})} \;:\; \mathcal{E}(\mathbb{K}, S_{\mathbb{K}}, \alpha) \;\xrightarrow{\;\sim\;}\; \mathcal{E}^\dagger(\mathcal{G})
\]
from the arithmetic prototype envelope tower $\mathcal{E}(\mathbb{K}, S_{\mathbb{K}}, \alpha) \coloneqq \bigl\{(H^{\mathrm{ab}}, \mathcal{L}_{S, H}, L_{H_0}, S_{L_{H_0}}, \alpha_H),\, L_{H_{1,0}} \hookrightarrow L_{H_{2,0}}\bigr\}$ (where $H_0 \coloneqq \alpha^{-1}(H)$ and $H_{i,0} \coloneqq \alpha^{-1}(H_i)$), whose filtered colimit is a field isomorphism $\widetilde{\sigma}_\alpha : \mathbb{K}_{S_{\mathbb{K}}}^{\mathrm{ab}} \xrightarrow{\sim} E^\dagger(\mathcal{G})$.
\item \emph{(Equivariant Galois action and strict uniqueness)} $E^\dagger(\mathcal{G})$ carries a faithful continuous $A$-action whose fixed subfield $\mathbb{K}^\dagger(\mathcal{G}) \coloneqq E^\dagger(\mathcal{G})^A$ is a number field and determines a topological isomorphism:
\[
A \;\curvearrowright\; E^\dagger(\mathcal{G}),
\qquad
E^\dagger(\mathcal{G})^A \;=\; \mathbb{K}^\dagger(\mathcal{G}),
\qquad
A \;\xrightarrow{\;\sim\;}\; \mathrm{Gal}\bigl(E^\dagger(\mathcal{G})/\mathbb{K}^\dagger(\mathcal{G})\bigr).
\]
Moreover, writing $\mathcal{G}_H^\dagger \coloneqq \mathrm{Gal}\bigl(\mathbb{K}^\dagger(H)_{S_{\mathbb{K}^\dagger}(H)}^{\mathrm{ab}}/\mathbb{K}^\dagger(H)\bigr)$, $\widetilde{\sigma}_\alpha$ is the \textbf{unique} $A$-equivariant (and indeed unique among all) field isomorphism $\tau : \mathbb{K}_{S_{\mathbb{K}}}^{\mathrm{ab}} \xrightarrow{\sim} E^\dagger(\mathcal{G})$ preserving the layer subfields ($\tau(L_{H_0}) = \mathbb{K}^\dagger(H)$) and satisfying the \emph{layerwise envelope compatibility}: for every $H \in \mathcal{U}_{\mathrm{ab}}(\mathcal{G})$, the diagram
\[
\xymatrix@C=4.2em@R=2.8em{
G_{L_{H_0}, S_{L_{H_0}}}^{\mathrm{ab}} \ar[r]^-{(\tau|_{L_{H_0}})_*} \ar[dr]_-{\alpha_H} & \mathcal{G}_H^\dagger \ar[d]^-{\alpha_H^\dagger}_-{\wr} \\
& H^{\mathrm{ab}}
}
\]
commutes; and $\widetilde{\sigma}_\alpha$ restricts on $A$-invariants to the canonical isomorphism of $S$-abelian envelopes over $\mathrm{id}_A$:
\[
(\mathrm{id}_A, \sigma_\alpha) : \bigl(A,\, \mathcal{L}_S,\, \mathbb{K},\, S_{\mathbb{K}},\, \alpha_{\mathcal{G}}\bigr) \;\xrightarrow{\;\sim\;}\; \bigl(A,\, \mathcal{L}_S^\dagger,\, \mathbb{K}^\dagger(\mathcal{G}),\, S_{\mathbb{K}^\dagger}(\mathcal{G}),\, \alpha_{\mathcal{G}}^\dagger\bigr).
\]
\end{enumerate}
\end{theorem}

\begin{proof}
We construct the compatible directed \emph{envelope tower} $\mathcal{E}^\dagger(\mathcal{G})$ and compare it with the arithmetic prototype tower $\mathcal{E}(\mathbb{K}, S_{\mathbb{K}}, \alpha)$ indexed by $H_2 \subseteq H_1$ in $\mathcal{U}_{\mathrm{ab}}(\mathcal{G})$ (with $H_0 \coloneqq \alpha^{-1}(H)$ and $H_{i,0} \coloneqq \alpha^{-1}(H_i)$):
{\small
\[
\xymatrix@C=1.8em@R=2.0em{
\vdots & \vdots \\
\bigl(H_2^{\mathrm{ab}},\, \mathcal{L}_{S, H_2},\, L_{H_{2,0}},\, S_{L_{H_{2,0}}},\, \alpha_{H_2}\bigr) \ar[u] \ar[r]^-{(\mathrm{id},\,\sigma_{H_2})}_-{\sim} &
\bigl(H_2^{\mathrm{ab}},\, \mathcal{L}_{S, H_2}^\dagger,\, \mathbb{K}^\dagger(H_2),\, S_{\mathbb{K}^\dagger}(H_2),\, \alpha_{H_2}^\dagger\bigr) \ar[u] \\
\bigl(H_1^{\mathrm{ab}},\, \mathcal{L}_{S, H_1},\, L_{H_{1,0}},\, S_{L_{H_{1,0}}},\, \alpha_{H_1}\bigr) \ar[u] \ar[r]^-{(\mathrm{id},\,\sigma_{H_1})}_-{\sim} &
\bigl(H_1^{\mathrm{ab}},\, \mathcal{L}_{S, H_1}^\dagger,\, \mathbb{K}^\dagger(H_1),\, S_{\mathbb{K}^\dagger}(H_1),\, \alpha_{H_1}^\dagger\bigr) \ar[u]_-{\iota_{H_1, H_2}^\dagger} \\
\bigl(A,\, \mathcal{L}_S,\, \mathbb{K},\, S_{\mathbb{K}},\, \alpha_{\mathcal{G}}\bigr) \ar[u] \ar[r]^-{(\mathrm{id}_A,\,\sigma_{\alpha})}_-{\sim} &
\bigl(A,\, \mathcal{L}_S^\dagger,\, \mathbb{K}^\dagger(\mathcal{G}),\, S_{\mathbb{K}^\dagger}(\mathcal{G}),\, \alpha_{\mathcal{G}}^\dagger\bigr) \ar[u]_-{\iota_{\mathcal{G}, H_1}^\dagger}
}
\]
}

For~(1), purely from $(\mathcal{G}, \mathcal{L}_S)$ (respectively, $(\mathcal{G}, \mathcal{L})$), Definition~\ref{def:layerwise-extension-reconstruction}(1)--(2) assigns to every $H \in \mathcal{U}_{\mathrm{ab}}(\mathcal{G})$ the abelian $L$-datum $(H^{\mathrm{ab}}, \mathcal{L}_{S, H})$ (with $\mathcal{L}_{S, H} = \mathcal{L}_S \circ \mathrm{Ind}_H^{\mathcal{G}}$) and applies Definitions~\ref{def:choice-free-idele-package}--\ref{def:algebraic-unit-extraction} and~\ref{def:mono-anabelian-idele} to form the reconstructed $5$-tuple layer $\bigl(H^{\mathrm{ab}},\, \mathcal{L}_{S, H}^\dagger,\, \mathbb{K}^\dagger(H),\, S_{\mathbb{K}^\dagger}(H),\, \alpha_H^\dagger\bigr)$ (respectively, with $\mathcal{L}_H^\dagger$), $\{\underline{\mathcal{U}}_{v, \mathrm{fake}}^\dagger(H)\}_{v \in S^\dagger(H)}$, and $\mathcal{R}^\dagger(H)$. Since every step of this assignment (via Proposition~\ref{prop:rational-prime-sync}(3) and Theorem~\ref{thm:mono-anabelian-idele}(4)) is canonical, the resulting construction $(\mathcal{G}, \mathcal{L}_S) \mapsto \bigl(A \curvearrowright E^\dagger(\mathcal{G}),\, \mathbb{K}^\dagger(\mathcal{G}) = E^\dagger(\mathcal{G})^A\bigr)$ is a functorial, purely group- and $L$-theoretic algorithm.

On the prototype side, the topological isomorphism $\alpha : G_{\mathbb{K}, S_{\mathbb{K}}}^{\mathrm{metab}} \xrightarrow{\sim} \mathcal{G}$ bijects $H \in \mathcal{U}_{\mathrm{ab}}(\mathcal{G})$ onto open normal subgroups $H_0 \coloneqq \alpha^{-1}(H) \supseteq \overline{[G_{\mathbb{K}, S_{\mathbb{K}}}^{\mathrm{metab}}, G_{\mathbb{K}, S_{\mathbb{K}}}^{\mathrm{metab}}]}$, which correspond bijectively to finite abelian subextensions $L_{H_0}/\mathbb{K}$ in $\mathbb{K}_{S_{\mathbb{K}}}^{\mathrm{ab}}$. Let $S_{L_{H_0}} \coloneqq \{\mathfrak{Q} \in \mathcal{P}_{L_{H_0}} : \mathfrak{Q} \cap \mathcal{O}_{\mathbb{K}} \in S_{\mathbb{K}}\}$ be the full-preimage prime set; since each prime outside $S_{\mathbb{K}}$ has at most $[L_{H_0}:\mathbb{K}]$ primes above it of at least the same norm, $\delta_{L_{H_0}}(S_{L_{H_0}}) = 1$. Because $S_{L_{H_0}}$ is a full preimage, $(L_{H_0})_{S_{L_{H_0}}} = \mathbb{K}_{S_{\mathbb{K}}}$, so $G_{L_{H_0}, S_{L_{H_0}}} = \mathrm{Gal}(\mathbb{K}_{S_{\mathbb{K}}}/L_{H_0})$. Since $L_{H_0}/\mathbb{K}$ is abelian, $\mathrm{Gal}(\mathbb{K}_{S_{\mathbb{K}}}/\mathbb{K}_{S_{\mathbb{K}}}^{\mathrm{metab}}) \subseteq \overline{[G_{L_{H_0}, S_{L_{H_0}}}, G_{L_{H_0}, S_{L_{H_0}}}]}$, yielding the commutative diagram
\[
\xymatrix@C=3.0em@R=2.2em{
G_{L_{H_0}, S_{L_{H_0}}} = \mathrm{Gal}(\mathbb{K}_{S_{\mathbb{K}}}/L_{H_0}) \ar@{->>}[r] \ar@{->>}[d] & H_0 = \mathrm{Gal}(\mathbb{K}_{S_{\mathbb{K}}}^{\mathrm{metab}}/L_{H_0}) \ar[r]^-{\alpha|_{H_0}}_-{\sim} \ar@{->>}[d] & H \ar@{->>}[d] \\
G_{L_{H_0}, S_{L_{H_0}}}^{\mathrm{ab}} \ar@{=}[r] & H_0^{\mathrm{ab}} \ar[r]_-{\sim} & H^{\mathrm{ab}},
}
\]
whose bottom composite is $\alpha_H : G_{L_{H_0}, S_{L_{H_0}}}^{\mathrm{ab}} \xrightarrow{\sim} H^{\mathrm{ab}}$. By Artin induction invariance \cite[Ch.~VII, Prop.~10.4]{Neu99}, $L_{L_{H_0}, S_{L_{H_0}}}(\chi, s) = L_{\mathbb{K}, S_{\mathbb{K}}}(\mathrm{Ind}_{H_0}^{G_{\mathbb{K}, S_{\mathbb{K}}}^{\mathrm{metab}}}(\chi), s)$ (and likewise for complete $L$-series), so $\bigl(H^{\mathrm{ab}},\, \mathcal{L}_{S, H},\, L_{H_0},\, S_{L_{H_0}},\, \alpha_H\bigr)$ is an $S$-abelian $L_S$-envelope extending $(H^{\mathrm{ab}}, \mathcal{L}_{S, H})$. By Theorem~\ref{thm:mono-anabelian-idele}, every reconstructed layer $\bigl(H^{\mathrm{ab}},\, \mathcal{L}_{S, H}^\dagger,\, \mathbb{K}^\dagger(H),\, S_{\mathbb{K}^\dagger}(H),\, \alpha_H^\dagger\bigr)$ is well-defined and admits the canonical isomorphism of $S$-abelian envelopes over $\mathrm{id}_{H^{\mathrm{ab}}}$:
\[
(\mathrm{id}_{H^{\mathrm{ab}}}, \sigma_H) : \bigl(H^{\mathrm{ab}},\, \mathcal{L}_{S, H},\, L_{H_0},\, S_{L_{H_0}},\, \alpha_H\bigr) \;\xrightarrow{\;\sim\;}\; \bigl(H^{\mathrm{ab}},\, \mathcal{L}_{S, H}^\dagger,\, \mathbb{K}^\dagger(H),\, S_{\mathbb{K}^\dagger}(H),\, \alpha_H^\dagger\bigr).
\]

Next, fix $H_2 \subseteq H_1$ in $\mathcal{U}_{\mathrm{ab}}(\mathcal{G})$ and write $L_1 \coloneqq L_{H_{1,0}} \subseteq L_2 \coloneqq L_{H_{2,0}}$. By Lemma~\ref{lem:local-injectivity}(3), distinct places $v \neq v' \in S^\dagger(H_1)$ satisfy $N_v^\dagger \cap N_{v'}^\dagger = \{1\}$, so every $w \in S^\dagger(H_2)$ (corresponding to $\mathfrak{Q}_w \mid \mathfrak{P}$ in $L_2/L_1$) satisfies $j_{H_2, H_1}(N_w^\dagger) \subseteq N_{v(w)}^\dagger$ for a unique $v(w) \in S^\dagger(H_1)$ (namely $\mathfrak{P}$). For any $w \in T_2 \coloneqq S^{\dagger, \mathrm{spl}}(H_2) \in \mathscr{U}_1^{\mathrm{spl}}(H_2)$, the rational prime $p \coloneqq N(w) \in S_{\mathbb{Q}}^{\mathrm{spl}}(H_2)$ splits completely into $[L_2 : \mathbb{Q}]$ degree-$1$ primes of $L_2$ all lying in $S_{L_2}$, hence also splits completely into $[L_1 : \mathbb{Q}]$ degree-$1$ primes of $L_1$ all lying in $S_{L_1}$ (as $S_{L_2}$ is the full preimage of $S_{L_1}$); therefore $v(w) \in S^{\dagger, \mathrm{spl}}(H_1)$ with $N(v(w)) = p = N(w)$. Since $w \mapsto v(w)$ is at most $[H_1 : H_2]$-to-$1$ and preserves norms on $T_2$, the preimage of any density-$0$ subset of $S^{\dagger, \mathrm{spl}}(H_1)$ has density $0$ in $S^{\dagger, \mathrm{spl}}(H_2)$, so $w \mapsto v(w)$ pulls back $\mathscr{U}_1^{\mathrm{spl}}(H_1)$ into $\mathscr{U}_1^{\mathrm{spl}}(H_2)$.

By Proposition~\ref{prop:rational-prime-sync}(3), Frobenius synchronization succeeds on both $S^{\dagger, \mathrm{spl}}(H_1)$ and $S^{\dagger, \mathrm{spl}}(H_2)$, so for every $w \in T_2$ both $w$ and $v(w)$ succeed with the same prime norm $N(v(w)) = N(w)$; hence $\underline{\mathcal{U}}_{v(w), \mathrm{fake}}^\dagger(H_1)$ and $\underline{\mathcal{U}}_{w, \mathrm{fake}}^\dagger(H_2)$ are abstract prime fields of the same prime cardinality and admit a unique unital ring homomorphism $\theta_w : \underline{\mathcal{U}}_{v(w), \mathrm{fake}}^\dagger(H_1) \to \underline{\mathcal{U}}_{w, \mathrm{fake}}^\dagger(H_2)$ (setting $\theta_w \equiv 0_w$ outside $T_2$ is immaterial modulo $\mathscr{U}_1^{\mathrm{spl}}(H_2)$). This yields the intrinsic pullback ring homomorphism $r_{H_1, H_2} : \mathcal{R}^\dagger(H_1) \to \mathcal{R}^\dagger(H_2)$.

On $\mathcal{O}_{L_1, S_{L_1}, +}^\times$, for all $w \in T_2$ outside the finitely many places dividing poles or zeros of $x$ we have
\[
\theta_w\bigl(\Psi_{\alpha_{H_1}}(x) \bmod v(w)\bigr) \;=\; \Psi_{\alpha_{H_2}}(x) \bmod w \qquad \bigl(x \in \mathcal{O}_{L_1, S_{L_1}, +}^\times\bigr),
\]
which extends to $r_{H_1, H_2} \circ \sigma_{H_1} = \sigma_{H_2}|_{L_1}$ in the commutative diagram
\[
\xymatrix@C=4.4em@R=2.8em{
L_2 \ar[r]^-{\sigma_{H_2}}_-{\sim} & \mathbb{K}^\dagger(H_2) \ar@{^{(}->}[r] & \mathcal{R}^\dagger(H_2) \\
L_1 \ar@{^{(}->}[u] \ar[r]^-{\sigma_{H_1}}_-{\sim} & \mathbb{K}^\dagger(H_1) \ar@{^{(}-->}[u]^-{\iota_{H_1, H_2}^\dagger} \ar@{^{(}->}[r] & \mathcal{R}^\dagger(H_1) \ar[u]_-{r_{H_1, H_2}}.
}
\]
Hence $\iota_{H_1, H_2}^\dagger$ is well-defined and satisfies $\iota_{H_1, H_2}^\dagger \circ \sigma_{H_1} = \sigma_{H_2}|_{L_1}$, yielding all three tower compatibilities:
\begin{enumerate}
\item[\textup{(a)}] \emph{(Cocycle functoriality)} $r_{H_2, H_3} \circ r_{H_1, H_2} = r_{H_1, H_3}$ gives $\iota_{H, H}^\dagger = \mathrm{id}_{\mathbb{K}^\dagger(H)}$ and
\[
\xymatrix@C=3.6em@R=2.2em{
\mathbb{K}^\dagger(H_1) \ar@{^{(}->}[r]^-{\iota_{H_1, H_2}^\dagger} \ar@{^{(}->}[dr]_-{\iota_{H_1, H_3}^\dagger} & \mathbb{K}^\dagger(H_2) \ar@{^{(}->}[d]^-{\iota_{H_2, H_3}^\dagger} \\
& \mathbb{K}^\dagger(H_3);
}
\]
\item[\textup{(b)}] \emph{(Reciprocity-envelope compatibility)} the outer rectangle ($\alpha_{H_1} \circ \mathrm{res}_{L_2, L_1} = j_{H_2, H_1} \circ \alpha_{H_2}$) and left square commute, giving $\alpha_{H_1}^\dagger \circ \mathrm{res}_{H_2, H_1}^\dagger = j_{H_2, H_1} \circ \alpha_{H_2}^\dagger$:
\[
\xymatrix@C=3.6em@R=2.2em{
G_{L_2, S_{L_2}}^{\mathrm{ab}} \ar[r]^-{(\sigma_{H_2})_*}_-{\sim} \ar[d]_{\mathrm{res}_{L_2, L_1}} & \mathcal{G}_{H_2}^\dagger \ar[r]^-{\alpha_{H_2}^\dagger}_-{\sim} \ar[d]_{\mathrm{res}_{H_2, H_1}^\dagger} & H_2^{\mathrm{ab}} \ar[d]^{j_{H_2, H_1}} \\
G_{L_1, S_{L_1}}^{\mathrm{ab}} \ar[r]_-{(\sigma_{H_1})_*}^-{\sim} & \mathcal{G}_{H_1}^\dagger \ar[r]_-{\alpha_{H_1}^\dagger}^-{\sim} & H_1^{\mathrm{ab}};
}
\]
\item[\textup{(c)}] \emph{(Prime-set compatibility)} $S_{\mathbb{K}^\dagger}(H_2) = \sigma_{H_2}(S_{L_2})$ is the full preimage of $S_{\mathbb{K}^\dagger}(H_1) = \sigma_{H_1}(S_{L_1})$ under $\iota_{H_1, H_2}^\dagger$.
\end{enumerate}
Passing to the filtered colimit of $\mathcal{E}(\mathbb{K}, S_{\mathbb{K}}, \alpha) \xrightarrow{\sim} \mathcal{E}^\dagger(\mathcal{G})$ yields $\widetilde{\sigma}_\alpha : \mathbb{K}_{S_{\mathbb{K}}}^{\mathrm{ab}} = \varinjlim L_{H_0} \xrightarrow{\sim} \varinjlim \mathbb{K}^\dagger(H) = E^\dagger(\mathcal{G})$.

For~(2), on the reconstructed side, for each $g \in \mathcal{G}$ and $H \in \mathcal{U}_{\mathrm{ab}}(\mathcal{G})$, normality of $H \triangleleft_{\mathrm{op}} \mathcal{G}$ makes $\mathrm{conj}_g : H^{\mathrm{ab}} \xrightarrow{\sim} H^{\mathrm{ab}}$ an automorphism trivial for $g \in H$ and preserving $\mathcal{L}_{S, H}$ (since $\mathrm{Ind}_H^{\mathcal{G}}(\chi \circ \mathrm{conj}_g^{-1}) \cong \mathrm{Ind}_H^{\mathcal{G}}(\chi)$ in $K_0(\mathcal{G})$). Functoriality in Theorem~\ref{thm:mono-anabelian-idele}(4) induces $c_{g, H} \in \mathrm{Aut}(\mathbb{K}^\dagger(H))$ factoring through $\mathcal{G}/H$. On the prototype side, $\alpha^{-1}(g)|_{L_{H_0}} \in \mathrm{Gal}(L_{H_0}/\mathbb{K})$ induces $\mathrm{conj}_g$ on $H^{\mathrm{ab}}$ under $\alpha_H$, so naturality gives the commutative square
\[
\xymatrix@C=3.6em@R=2.2em{
L_{H_0} \ar[r]^-{\sigma_H}_-{\sim} \ar[d]_{\alpha^{-1}(g)|_{L_{H_0}}}^-{\wr} & \mathbb{K}^\dagger(H) \ar[d]^{c_{g, H}}_-{\wr} \\
L_{H_0} \ar[r]_-{\sigma_H}^-{\sim} & \mathbb{K}^\dagger(H).
}
\]
Since $\alpha^{-1}(g)$ commutes with prototype inclusions, $\{c_{g, H}\}_H$ commutes with all $\iota_{H_1, H_2}^\dagger$ and passes to the colimit, yielding the faithful continuous Galois action
\[
A \;=\; \mathcal{G}^{\mathrm{ab}} \;\curvearrowright\; E^\dagger(\mathcal{G}), \qquad E^\dagger(\mathcal{G})^A \;=\; \mathbb{K}^\dagger(\mathcal{G}), \qquad A \;\xrightarrow{\;\sim\;}\; \mathrm{Gal}\bigl(E^\dagger(\mathcal{G})/\mathbb{K}^\dagger(\mathcal{G})\bigr),
\]
and $A$-equivariance of $\widetilde{\sigma}_\alpha$ (so $\widetilde{\sigma}_\alpha$ restricts on $A$-invariants to $\sigma_\alpha : \mathbb{K} \xrightarrow{\sim} \mathbb{K}^\dagger(\mathcal{G})$, inducing $(\mathrm{id}_A, \sigma_\alpha)$).

Finally, for rigidity, let $\tau$ be as in~(2) and put $\tau_H \coloneqq \tau|_{L_{H_0}}$ (by Lemma~\ref{lem:local-injectivity}(2)--(3), $\tau_H$ preserves the ramified prime sets $S_{L_{H_0}} \mapsto S_{\mathbb{K}^\dagger}(H)$, so $(\tau_H)_*$ is defined). Comparing the layerwise envelope diagrams of $\tau$ and $\widetilde{\sigma}_\alpha$ gives
\[
\xymatrix@C=4.2em@R=3.0em{
G_{L_{H_0}, S_{L_{H_0}}}^{\mathrm{ab}} \ar[r]^-{(\tau_H)_*} \ar[dr]_-{\alpha_H} & \mathcal{G}_H^\dagger \ar[d]^-{\alpha_H^\dagger}_-{\wr} & G_{L_{H_0}, S_{L_{H_0}}}^{\mathrm{ab}} \ar[l]_-{(\sigma_H)_*} \ar[dl]^-{\alpha_H} \\
& H^{\mathrm{ab}}. &
}
\]
Thus $(\tau_H)_* = (\sigma_H)_*$, so Theorem~\ref{thm:density1-hoshi} forces $\tau_H = \sigma_H$ on every layer, hence $\tau = \widetilde{\sigma}_\alpha$ on $\mathbb{K}_{S_{\mathbb{K}}}^{\mathrm{ab}} = \bigcup_H L_{H_0}$ (and $\tau$ is automatically $A$-equivariant).
\end{proof}

\section*{Acknowledgments}

The author is grateful to Gemini for its invaluable assistance throughout the preparation of this work; without its help, the results of this paper could not have been obtained in such a short time.

\end{document}